\documentclass[mnsc,nonblindrev,copyedit]{informs3a}

\usepackage[utf8]{inputenc}
\usepackage[letterpaper,margin=1in]{geometry}
\let\OriginalManuscriptNormalSize\normalsizeXIyesCE
\renewcommand\normalsizeXIyesCE{\OriginalManuscriptNormalSize\fontsize{11}{19.71}\selectfont\abovedisplayskip=5pt plus 2pt minus 1pt\belowdisplayskip=5pt plus 2pt minus 1pt\abovedisplayshortskip=2pt plus 1pt minus 1pt\belowdisplayshortskip=4pt plus 1pt minus 1pt}
\let\OriginalManuscriptSmallSize\smallXyesCE
\renewcommand\smallXyesCE{\OriginalManuscriptSmallSize\fontsize{10}{15}\selectfont}
\let\OriginalManuscriptFootnoteSize\footnotesizeIXyesCE
\renewcommand\footnotesizeIXyesCE{\OriginalManuscriptFootnoteSize\fontsize{9}{13.5}\selectfont}
\renewcommand\ABSfont{\fontsize{9}{18.75}\selectfont}
\AtBeginDocument{\newgeometry{margin=1in,hoffset=0pt,voffset=0pt}\normalsize\raggedbottom\predisplaypenalty=10000}

\usepackage{amsmath,amssymb,mathtools}
\DeclareMathSizes{8.8}{8.8}{6.16}{5}
\usepackage{booktabs}
\usepackage{textcomp}
\usepackage{array}
\usepackage{enumerate}
\usepackage[dvipsnames]{xcolor}
\usepackage{graphicx}
\usepackage{placeins}
\usepackage{tikz}
\usetikzlibrary{arrows.meta,shapes.geometric,decorations.pathreplacing}
\usepackage{pgfplots}
\pgfplotsset{compat=1.13}
\usepackage{natbib}
\usepackage[backref=false,bookmarks,breaklinks=true,colorlinks=true,hypertexnames=false,plainpages=false,citecolor=DarkBlue,urlcolor=DarkBlue,filecolor=DarkBlue,linkcolor=DarkBlue,pdftitle={An e/(e-1) Guarantee for Capped Base-Surge or Dual-Index Policies in Periodic-Review Dual-Sourcing},pdfauthor={Ming Hu},pdfkeywords={inventory; dual sourcing; expediting; capped base-surge policies; dual-index policies; approximation guarantees; optimal stopping}]{hyperref}
\definecolor{DarkBlue}{rgb}{0,0.08,0.45}
\definecolor{lsTeal}{rgb}{0.1567,0.4717,0.4234}
\definecolor{lsOrng}{rgb}{0.8436,0.4582,0.1704}
\definecolor{lsPale}{rgb}{0.9470,0.7987,0.6011}
\definecolor{lsBand}{rgb}{0.9550,0.8924,0.7724}

\bibpunct[, ]{(}{)}{,}{a}{}{,}
\def\bibfont{\fontsize{11}{18}\selectfont}

\TheoremsNumberedThrough
\EquationsNumberedThrough
\MANUSCRIPTNO{}
\renewcommand{\Halmos}{\unskip\nobreak\mbox{\quad$\square$}}

\newcommand{\E}{\mathbb E}
\newcommand{\Prb}{\mathbb P}
\newcommand{\OPT}{\mathrm{OPT}}
\newcommand{\DI}{\mathrm{DI}}
\newcommand{\CBS}{\mathrm{CBS}}
\newcommand{\RO}{\mathrm{RO}}
\newcommand{\av}[1]{\langle #1\rangle}
\newcommand{\rme}{\mathrm{e}}
\newcommand{\zl}{\underline z}
\newcommand{\zu}{\overline z}

\newcommand{\ind}{\mathbf 1}
\usepackage{mathrsfs}

\allowdisplaybreaks

\newcommand{\RR}{\mathcal R}
\newcommand{\hd}[1]{\par\noindent\emph{#1}\enspace}
\begin{document}
\RUNAUTHOR{Hu} \RUNTITLE{Capped Base-Surge or Dual-Index Policies in Dual-Sourcing} \TITLE{\Large An $\rme/(\rme-1)$ Guarantee for\\Capped Base-Surge or Dual-Index Policies\\in Periodic-Review Dual-Sourcing}
\ARTICLEAUTHORS{\AUTHOR{Ming Hu$^{*}$} \AFF{Rotman School of Management, University of Toronto, Toronto, Ontario M5S 3E6, Canada\\\EMAIL{ming.hu@rotman.utoronto.ca}}}
\ABSTRACT{A firm orders from a regular supplier and an express supplier that delivers sooner at a premium. The firm minimizes the long-run average cost of holding inventory, backlogging demand, and expediting orders. A capped base-surge policy limits each regular order. A dual-index policy limits the total regular supply due after the express lead time. We show that the infimum cost over the two families is at most $\rme/(\rme-1)\approx1.582$ times the optimal cost over all nonanticipative policies. This guarantee holds for every pair of fixed lead times, all positive costs, and any nonnegative i.i.d.\ demand with finite positive mean. The capped base-surge family alone has a tight uniform factor of $2$, and the dual-index family alone has no uniform performance guarantee. The proof bounds the cost of each family relative to that of an arbitrary policy. The bound for the dual-index family is stronger when express premiums account for a small share of the arbitrary policy's cost, and the bound for the capped base-surge family when this share is large. The distributions of demand over the two lead times provide bounds on the potential savings from a better policy and on the value of express access. We evaluate 139 numerical instances with known demand distributions: thirteen calibrated to the case of a U.S.\ manufacturer with a plant in China and a closer but costlier plant in Mexico, six from a published test bed, and 120 on a grid of costs, lead times, and demand patterns. Across these instances, the better of two heuristics based on demand quantiles, one from each family, costs at most $1.390$ times the optimum. After a search for the best parameters within each family, the better policy found costs on average $0.56\%$ and at most $3.88\%$ more than a dynamic programming benchmark. In the calibrated instances, the dual-index policies from this search cost $0.2\%$ to $7.2\%$ less than their capped base-surge counterparts.} \maketitle
\begingroup
\renewcommand{\thefootnote}{\fnsymbol{footnote}}%
\footnotetext[1]{The author used AI tools, including ChatGPT and Claude, to assist with derivations, numerical verification, the Lean formalization, and editing. The author takes sole responsibility for the paper's content. Lean~4 proofs of Theorem~\ref{thm:main}, parts (i) and (ii) of Theorem~\ref{thm:single}, the propositions, and the corollary are available on \href{https://prove2.me/missions/An_\%24e\%2F(e-1)\%24_Guarantee_for_Capped_Base-Surge_or_Dual-Index_Policies_in_Periodic-Review_Dual-Sourcing}{Prove2Me}.}%
\endgroup
\setlength{\abovedisplayskip}{5pt plus 2pt minus 1pt}
\setlength{\belowdisplayskip}{5pt plus 2pt minus 1pt}
\setlength{\abovedisplayshortskip}{2pt plus 1pt minus 1pt}
\setlength{\belowdisplayshortskip}{4pt plus 1pt minus 1pt}

\section{Introduction}\label{sec:introduction}

Many firms replenish a product from two suppliers, a low-cost regular supplier with a long lead time and an express supplier that delivers sooner but charges a premium for each unit. For example, a manufacturer may supply its home market from a plant overseas and from a closer but costlier plant \citep{AllonVanMieghem2010}. Such a firm commits to its regular orders long before these orders arrive and can respond to the demands in between only by express orders, so it needs a simple rule for dividing the replenishment of each period between the two suppliers.

We study the standard periodic-review model of a product with two suppliers. In every period, the firm places a regular order and an express order and then observes the demand of that period. Each order arrives after a fixed lead time, and we call the difference between the regular lead time and the shorter express lead time the \emph{lead-time gap}. Demands are independent and identically distributed (i.i.d.) across periods, and unmet demand is backlogged. The firm pays a holding cost for each unit in stock, a backlog cost for each unit of unmet demand, and the premium for each express unit, and it minimizes its long-run average cost. An optimal policy is simple when the lead-time gap is one period \citep{Fukuda1964}, but, for longer gaps, it depends on all the orders in transit \citep{WhittemoreSaunders1977}, so firms rely on simpler policies in practice.

We adopt two types of such policies, both stated in terms of inventory positions. The \emph{regular inventory position}, or regular position for short, is the net inventory, that is, the stock on hand minus the backlog, plus all orders in transit. The \emph{express inventory position}, or express position, leaves out the regular orders of the most recent periods, as many periods as the lead-time gap, because they arrive later than an express order placed now. A \emph{dual-index} policy \citep{VeeraraghavanSchellerWolf2008} has one level for each position. In every period, it raises the express position to its level by an express order and then the regular position to its level by a regular order, so the two orders together replace the preceding demand. The regular orders that the express position leaves out, therefore, sum to at most the difference between the two levels, and the policy orders from the express supplier, that is, expedites, whatever part of the replacement would exceed this limit. A \emph{capped base-surge} policy uses only the regular position. In every period, it orders from the regular supplier up to an upper level, but never more than a cap, and it expedites only the amount by which the regular position would otherwise remain below a lower level. Without an upper level, the regular order equals the cap in every period, and the policy is the tailored base-surge policy of \citet{AllonVanMieghem2010}. The two types differ in what they limit: a dual-index policy limits the sum of recent regular orders, and a capped base-surge policy limits each order.

The two limits make the policies respond differently to past demands. Under a dual-index policy, a small regular order after a period of low demand allows larger regular orders later, but only for as many periods as the lead-time gap, while the small order counts toward the limit. Under a capped base-surge policy, the regular order after a period of low demand may exceed that demand, up to the cap, so the regular position rises and stays higher through any number of periods in which demand equals the cap. Each response suits a different demand pattern. If demand is occasionally far above its usual level, a dual-index policy orders such a demand from the regular supplier as far as earlier low demands have left room under its limit and expedites only the rest, whereas a capped base-surge policy, which does not track the regular orders in transit, must expedite more or hold more stock. If demand is occasionally far below its usual level, a capped base-surge policy keeps the unsold units until later demands use them, whereas a dual-index policy, whose regular position returns to one level in every period, can use the room left by a low demand only during the next lead-time gap, after which the small order no longer counts toward the limit.

Thus, the better of the two policies depends on the demand pattern as well as on the costs and lead times. Each type includes a policy that is known to be optimal in one regime: a dual-index policy if the lead-time gap is one period \citep{Fukuda1964}, and a tailored base-surge policy, asymptotically, as the gap grows \citep{XinGoldberg2018}. Since an optimal policy is impractical to compute when the gap is long, the firm needs to know how much it can lose with the better of the two simple policies and how to choose between them. Existing results do not answer these questions for given lead times and costs: a numerical study finds that a constant regular order sometimes costs less than a dual-index policy \citep{KlosterhalfenEtAl2011}, and the known worst-case guarantees are asymptotic and assume continuous review and Poisson demand \citep{Xin2022,TongXu2026}. We, therefore, ask three questions. How far from optimal is the better of the two policies at every pair of lead times, every cost, and every demand distribution? Which costs and demand patterns favor one policy over the other? If the firm must pay a fee in each period to keep the express supplier available, how much is that access worth to the firm?

Our main result answers the first question. We group the policies of each type into the capped base-surge family and the dual-index family. The cost of a family is the infimum of the long-run average costs of its policies. We show that the smaller of the two family costs is at most $\rme/(\rme-1)\approx1.582$ times the optimal cost over all nonanticipative policies, including those that use the entire history or randomize. The guarantee holds for every pair of lead times, all positive costs, and every nonnegative demand distribution with a finite positive mean. The firm chooses one family and fixes its parameters before operations begin. Neither family alone achieves this factor. The capped base-surge family costs at most twice the optimal cost. This factor is tight because, along a sequence of instances, the ratio of this family's cost to the optimal cost approaches $2$ while the corresponding ratio of the dual-index family approaches $1$. The dual-index family alone has no performance guarantee of a constant factor, because, even with the premium, the backlog cost, and the express lead time fixed, varying the regular lead time and the demand distribution can make the ratio of the dual-index family's cost to the capped base-surge family's cost arbitrarily large.

For the second question, the costs and lead times alone sometimes identify a family that achieves the guarantee. An express unit replaces a regular unit ordered one lead-time gap earlier, so we compare the premium with the cost of holding a unit over the gap. If the premium is at most twice this holding cost, the capped base-surge family alone costs at most $11/7\approx1.571$ times the optimal cost. At a higher premium, the cost of backlogging a unit over the gap matters as well. For example, if the premium is eight times the holding cost over the gap, the dual-index family alone achieves $\rme/(\rme-1)$ whenever the backlog cost over the gap is at most three times the premium. These conditions provide a guarantee for a family but leave the cost ranking open, because the ranking can change with the demand distribution, even at the same costs and lead times.

Our guarantees hold for every demand distribution, so, under the firm's own distribution, a policy can be much closer to optimal than they indicate. To learn how close without computing the optimal cost, the firm can compare the policy's cost with a lower bound on the optimal cost. We derive this bound from the timing of orders. Every policy places the regular orders that arrive during a lead-time gap before it observes the demands during that gap, and only its express orders respond to these demands, one period at a time. We relax this timing in the firm's favor: the firm observes the entire demand over the gap and then buys a single express quantity. Two newsvendor quantiles determine the lowest cost under the relaxed timing, which is at most the cost of every policy. The same quantiles define a dual-index policy, a similar calculation defines a capped base-surge policy, and we call the two the quantile heuristic policies. Neither policy needs to be the best in its family, but the firm can bound their costs and the optimal cost from the distributions of demand over the express lead time and over the lead-time gap alone, without simulation or dynamic programming. The difference between the upper bound on a policy's cost and the lower bound on the optimal cost is the most that a better policy could save. For the third question, the highest fee per period that the firm should pay for express access is the cost of using the regular supplier alone less the optimal cost with both suppliers. Since we have a lower and an upper bound on the optimal cost, we also have an upper and a lower bound on this fee.

The proof compares both families with an arbitrary nonanticipative policy of finite cost. Since such a policy need not reach a steady state, we replace its positions and orders by a stationary sequence that costs no more, which we call the policy's stationary counterpart. When the counterpart has positive cost, we call the fraction spent on express premiums its express share. If this share is small, a higher premium raises the counterpart's cost only slightly. We choose both dual-index levels from the relaxed problem at a higher premium and bound the resulting policy's cost at the actual premium. If the share is large, the counterpart spends little on holding and backlog. We use an optimal stopping problem to show that the cost of the capped base-surge family is at most the counterpart's total cost plus its holding and backlog cost. A refinement shows that, at every express share, at least one of the two bounds is at most $\rme/(\rme-1)$ times the counterpart's cost.

We illustrate these results with the sourcing decision of a U.S.\ manufacturer of wireless transmission components, which has one plant in China and a closer but costlier plant in Mexico \citep{AllonVanMieghem2010}. We evaluate 139 instances: thirteen calibrated to this manufacturer, six from a published test bed, and 120 on a grid of parameters. On every instance, the better of the two quantile heuristic policies costs at most $1.390$ times the lower bound. We also search for parameters within each family. The lower of the two costs found is less than $3.88\%$ above the dynamic programming benchmark on every instance. In the thirteen calibrated instances, the dual-index policy found by the search costs $0.2\%$ to $7.2\%$ less than the capped base-surge policy and up to $16.0\%$ less than sourcing from China alone. In theory, however, regular sourcing alone has no performance guarantee of a constant factor, because, with the costs and the express lead time fixed, its cost relative to the optimal cost can grow without limit in the regular lead time.

\section{Literature Review}\label{sec:literature}

Dual-sourcing policies range from optimal ones, which depend on every order in transit, to simple ones that track one or two inventory positions. We review when these policies use each supplier and how much regular supply they commit, together with their optimality or performance guarantees.

On the timing of regular and express orders, \citet{Fukuda1964} shows that a dual base-stock policy, which has one base-stock level for each supplier, is optimal when the two lead times differ by one period. For longer gaps, the optimal orders depend on the ages of all orders in transit \citep{WhittemoreSaunders1977,HuaEtAl2015}. Early work studies standing orders with emergency purchases \citep{RosenshineObee1976} and the timing of emergency replenishment within a regular review cycle \citep{TagarasVlachos2001,TeunterVlachos2001}. In our model, in contrast, both suppliers are available in every period. \citet{SvobodaEtAl2021} review models with multiple suppliers.

On how much regular supply to commit, \citet{AllonVanMieghem2010} propose the tailored base-surge policy, which places the same regular order in every period and uses the express supplier to keep the express position at a base-stock level. \citet{JanakiramanEtAl2015} study the performance of this policy and identify settings in which it is optimal, \citet{DevalkarEtAl2023} derive its limiting cost as the holding cost approaches zero and the premium grows, and \citet{BouteVanMieghem2015} examine the tradeoff between smoothing orders and holding inventory. Under a constant order, regular supply keeps arriving when demand is low. The capped base-surge policy that we adopt, therefore, reduces the regular order when the regular position would otherwise exceed an upper level. Both this reduction and the express order depend on the same position, so the firm tracks only one inventory position and need not record when each order in transit was placed.

\citet{SchellerWolfEtAl2007} study single-index policies, which also observe only the regular position but return it to one level in every period, whereas the capped base-surge policy lets this position vary between two levels. \citet{VeeraraghavanSchellerWolf2008} propose the dual-index policy, which tracks the express position as well. \citet{SheopuriEtAl2010} study related policies and their connection to lost-sales systems. \citet{KlosterhalfenEtAl2011} compare constant regular orders and dual-index policies numerically, and \citet{GijsbrechtsEtAl2022} evaluate replenishment heuristics alongside reinforcement learning. \citet{SunVanMieghem2019} obtain a capped dual-index policy from a robust rolling-horizon formulation. That policy keeps both positions and adds a cap on the regular order, whereas the capped base-surge policy keeps only the regular position. This position varies between two levels, so it retains information about past demands that a position returned to one level in every period loses. The capped base-surge policy that we adopt thus combines elements of three policies in the literature: the steady regular orders of the tailored base-surge policy \citep{AllonVanMieghem2010}, the single position of the single-index policy \citep{SchellerWolfEtAl2007}, and the cap of the capped dual-index policy \citep{SunVanMieghem2019,Xin2022}.

As for performance guarantees under periodic review, \citet{XinGoldberg2018} establish that tailored base-surge policies are asymptotically optimal as the regular lead time grows with the other parameters fixed, and \citet{ChenLiXie2026} show that the optimality gap decays exponentially. \citet{MoradiEtAl2026} analyze inventory projection both as the regular lead time grows and as the backlog and expediting costs grow together. For continuous review with Poisson demand, \citet{Xin2022} gives a factor of $1.79$ for capped dual-index policies in a regime of proportional growth. \citet{TongXu2026} obtain $1.599528$ for the better of tailored base-surge and dual-index policies in that regime, with a further improvement for sufficiently large fixed backlog penalties, and leave explicit finite-parameter guarantees to future work. In contrast, our factor $\rme/(\rme-1)\approx1.582$ holds in periodic review for every finite pair of lead times, general i.i.d.\ demand, and all positive costs. The two settings differ in their review conventions and in their classes of policies, so the constants are not directly comparable. Finite guarantees are also known for the lost-sales model. In periodic review, \citet{LeviEtAl2008} obtain $2$, and \citet{Xin2026} proves $7/3$ for capped base-stock policies. Under continuous review with Poisson demand, \citet{Hu2026} proves a tight $\sqrt2$ for base-stock policies.

\section{Model and Policies}\label{sec:model}

\subsection{System and Admissible Policies}\label{sec:system}

A firm manages the inventory of one product over periods $t=1,2,\ldots$. The demands $D_1,D_2,\ldots$ are independent, identically distributed, and nonnegative, with mean $\mu\in(0,\infty)$, and the uniform guarantee requires no further assumption on their distribution. Unmet demand is backlogged. The firm orders from a regular supplier with lead time $L_R$ and from an express supplier with lead time $L_E$, where $0\le L_E<L_R$ are integers, and we call $L:=L_R-L_E\ge1$ the \emph{lead-time gap}. In period $t$, the firm first places a regular order $q_t^R\ge0$ and an express order $q_t^E\ge0$, and the demand $D_t$ then occurs. We say that the firm \emph{expedites} the units that it orders from the express supplier. An express order placed in period $t$ is available to serve the demand of period $t+L_E$, and a regular order placed in period $t$ is available to serve the demand of period $t+L_R$. Thus, an express order with $L_E=0$ serves the demand of its own period. Orders and inventories take arbitrary real values.

A policy chooses the orders of period $t$ from the initial state, the demands $D_1,\ldots,D_{t-1}$, and an independent randomization, so it does not anticipate demand. The initial state, that is, the net inventory and the orders in transit before period 1, is finite, chosen with the policy, and independent of demand. We do not charge for it, as a finite charge would not change a long-run average cost.

Let $I_t$ denote the net inventory at the end of period $t$, that is, the stock on hand minus the backlog. In every period, a unit in stock costs $h>0$ and a backlogged unit costs $p>0$. An express unit costs $c>0$ more than a regular unit, and we call $c$ the \emph{express premium}. We set the price of a regular unit to zero, because a policy with finite average cost orders $\mu$ units per period in the long run, so this price would add the same constant to the cost of every such policy and would only bring the cost ratios in our results closer to one. The long-run average cost of a policy $\pi$ and the optimal system cost are
\begin{equation}\label{eq:objective}
C(\pi):=\limsup_{n\to\infty}\frac1n\,\E_\pi\sum_{t=1}^{n}\bigl[hI_t^++pI_t^-+cq_t^E\bigr],
\qquad \OPT:=\inf_{\pi}C(\pi),
\end{equation}
where $x^+:=\max\{x,0\}$, $x^-:=\max\{-x,0\}$, and the infimum is over all admissible policies. The benchmark $\OPT$ is not restricted to stationary policies or to Markov policies.

The two policy families use two inventory positions. The \emph{express inventory position}, or express position, $J_t$ is the net inventory at the end of period $t-1$ plus all orders, including those of period $t$, that become available in periods $t,\ldots,t+L_E$. These are the express orders of periods $t-L_E,\ldots,t$ and the regular orders of periods $t-L_R,\ldots,t-L$, because a regular order of period $t-L$ becomes available in period $t-L+L_R=t+L_E$. The \emph{regular inventory position}, or regular position, adds the regular orders that become available later, which are those of the last $L$ periods. From one period to the next, the express position falls by the demand $D_{t-1}$ and rises by the express order $q_t^E$ and by the regular order $q_{t-L}^R$, which enters the express position in period $t$. No order placed after period $t$ is available by period $t+L_E$, so the net inventory at the end of period $t+L_E$ is the express position $J_t$ less the demands of the $\ell:=L_E+1$ periods $t,\ldots,t+L_E$. Hence,
\begin{equation}\label{eq:balance}
J_t=J_{t-1}-D_{t-1}+q_t^E+q_{t-L}^R,\qquad I_{t+L_E}=J_t-\sum_{j=t}^{t+L_E}D_j ,
\end{equation}
where the first identity holds for $t\ge2$ and the second for $t\ge1$, and, for $t\le L$, $q_{t-L}^R$ denotes the part of the initial orders in transit that becomes available in period $t+L_E$. The regular position after ordering in period $t$ adds the regular orders of the last $L$ periods, so it equals $J_t+\sum_{j=t-L+1}^{t}q_j^R$.

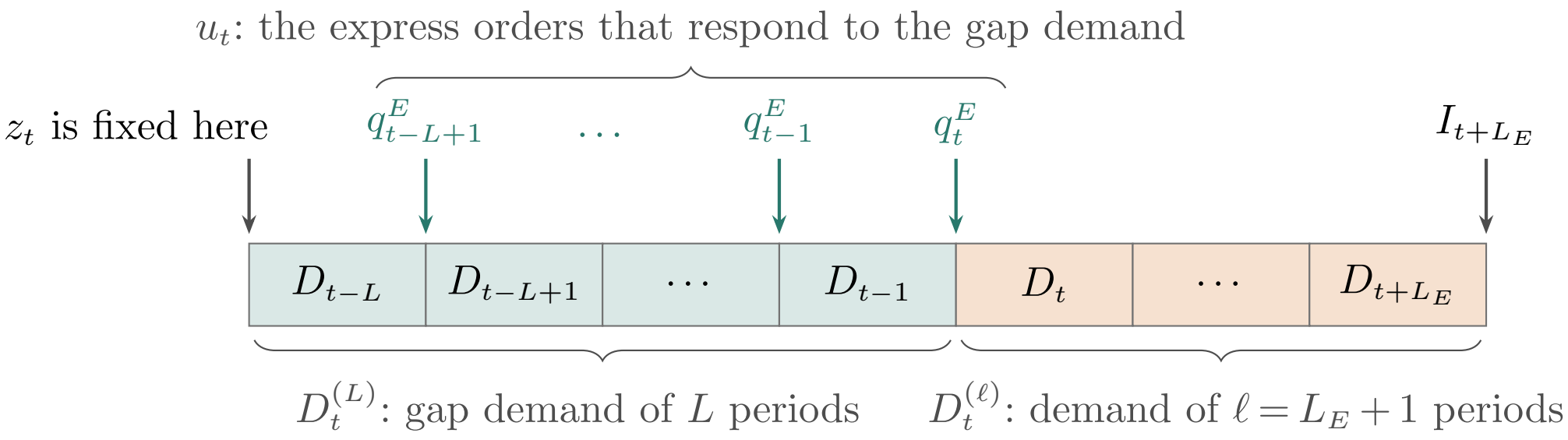
\begin{figure}[htbp]
\centering\SingleSpaced
\begin{tikzpicture}[x=1.5cm,y=1cm,every node/.style={font=\small}]
\foreach \i/\lab in {0/{D_{t-L}},1/{D_{t-L+1}},2/{\cdots},3/{D_{t-1}}}{
 \draw[black!55,fill=lsTeal!17] (\i,0) rectangle (\i+1,.7); \node at (\i+.5,.35) {$\lab$};}
\foreach \i/\lab in {4/{D_{t}},5/{\cdots},6/{D_{t+L_E}}}{
 \draw[black!55,fill=lsOrng!22] (\i,0) rectangle (\i+1,.7); \node at (\i+.5,.35) {$\lab$};}
\foreach \i/\lab in {1/{q_{t-L+1}^E},3/{q_{t-1}^E},4/{q_t^E}}{
 \draw[-{Stealth[length=1.6mm]},lsTeal,thick] (\i,1.42)--(\i,.78); \node[text=lsTeal,anchor=south] at (\i,1.4) {$\lab$};}
\node[text=lsTeal,anchor=south] at (2,1.4) {$\cdots$};
\draw[-{Stealth[length=1.6mm]},black!70,thick] (0,1.42)--(0,.78);
\node[anchor=south east] at (.2,1.4) {$z_t$ is fixed here};
\draw[-{Stealth[length=1.6mm]},black!70,thick] (7,1.42)--(7,.78);
\node[anchor=south] at (7,1.4) {$I_{t+L_E}$};
\draw[black!70,decorate,decoration={brace,amplitude=5pt}] (.72,2.02)--(4.28,2.02) node[midway,above=6pt] {$u_t$: the express orders that respond to the gap demand};
\draw[black!70,decorate,decoration={brace,mirror,amplitude=5pt}] (.03,-.12)--(3.97,-.12) node[midway,below=6pt,xshift=-6pt] {$D_t^{(L)}$: gap demand of $L$ periods};
\draw[black!70,decorate,decoration={brace,mirror,amplitude=5pt}] (4.03,-.12)--(6.97,-.12) node[midway,below=6pt,xshift=6pt] {$D_t^{(\ell)}$: demand of $\ell=L_E+1$ periods};
\end{tikzpicture}
\par\vspace{2pt}
\caption{Commitment and Response over the Lead-Time Gap}\label{fig:timeline}
\end{figure}

To analyze both families, we use the \emph{commitment constraint}, a decomposition of the net inventory that separates what the firm decides before a lead-time gap from what it decides during the gap. Applying the first identity in \eqref{eq:balance} over the $L$ periods $t-L+1,\ldots,t$ and substituting the result into the second identity gives, for $t>L$,
\begin{equation}\label{eq:commit}
\begin{aligned}
 I_{t+L_E}&=z_t-D_t^{(L)}+u_t-D_t^{(\ell)},\qquad\text{where}\\
 z_t&:=J_{t-L}+\sum_{i=t-L+1}^{t}q_{i-L}^R,\quad
 D_t^{(L)}:=\sum_{i=t-L}^{t-1}D_i,\quad
 u_t:=\sum_{i=t-L+1}^{t}q_i^E,\quad
 D_t^{(\ell)}:=\sum_{i=t}^{t+L_E}D_i .
\end{aligned}
\end{equation}
The \emph{committed level} $z_t$ is the regular position after ordering in period $t-L$, that is, the express position of that period plus the regular orders of periods $t-2L+1,\ldots,t-L$, which enter the express position during the next $L$ periods. The firm chooses it before it observes the demand $D_{t-L}$, so $z_t$ is independent of the demands from period $t-L$ on. The \emph{gap demand} $D_t^{(L)}$ is the demand of the $L$ periods $t-L,\ldots,t-1$. The \emph{express volume} $u_t$ is the sum of the express orders of periods $t-L+1,\ldots,t$, which are the only orders in \eqref{eq:commit} that respond to the gap demand, and they do so one period at a time. Finally, $D_t^{(\ell)}$ is the demand of the $\ell$ periods $t,\ldots,t+L_E$, to which no order in \eqref{eq:commit} responds, because the last express order that arrives in time is placed before $D_t$ is observed (Figure~\ref{fig:timeline}). The superscripts $L$ and $\ell$ distinguish the window ending in period $t-1$ from the one starting in period $t$. The windows are disjoint and the sums independent even when $L=\ell$. Every admissible policy satisfies the commitment constraint \eqref{eq:commit} in every period $t>L$.

From here on, we measure costs in units of the holding cost, so that $h=1$, unless we state the original prices explicitly. Then, $p$ is the backlog cost and $c$ is the express premium, each relative to the cost of holding a unit for one period. The \emph{expediting cost ratio} $\beta:=c/L$ is the express premium divided by the cost of holding a unit over the lead-time gap. This ratio stays fixed in the regime of \citet{Xin2022} and \citet{TongXu2026}, in which $L$ and $c$ grow in proportion. Let $g_p(x):=x^++px^-$ denote the holding and backlog cost of a net inventory $x$. For an integrable random variable $Z$ and $\alpha\in(0,1)$, let $F_Z^{-1}(\alpha):=\inf\{z:\Prb(Z\le z)\ge\alpha\}$ denote the lower $\alpha$-quantile of $Z$. The newsvendor cost of $Z$ is $\min_y\E g_p(y-Z)$, which is attained at $y=F_Z^{-1}(p/(1+p))$. We write $D^{(n)}$, without a subscript, for a sum of $n$ independent demands, which is independent of every other demand or sum of demands that appears with it. A \emph{regular-only base-stock policy} never orders from the express supplier and raises the regular position to a level $z$ in every period. Its net inventory $L_R$ periods later is, therefore, $z$ minus the demand of $L_R+1$ periods, so its lowest cost is the newsvendor cost
\begin{equation}\label{eq:ro}
C_\RO:=\min_y\E g_p\bigl(y-D^{(L_R+1)}\bigr).
\end{equation}

\subsection{Capped Base-Surge Policies}\label{sec:cbs-def}

A capped base-surge policy places both orders according to the regular position. Its three parameters are a cap $r$ on the regular order and two levels $\zl\le\zu$ for the regular position.

\begin{definition}[{\sc Capped Base-Surge Policy}]\label{def:cbs}
Let $0\le r\le\infty$, $\zl\in\mathbb R$, and $\zl\le\zu\le\infty$, with at least one of $r$ and $\zu$ finite. In each period, the policy $\pi_\CBS(r,\zl,\zu)$ observes the regular position $x$ before ordering and places the following two orders, which depend on the history only through $x$.

(i) \emph{Regular rule.} It orders $\min\{r,(\zu-x)^+\}$ units from the regular supplier.

(ii) \emph{Express rule.} It orders $(\zl-x-r)^+$ units from the express supplier, which is zero if $r=\infty$.\Halmos
\end{definition}

For finite parameters, the two rules distinguish three ranges of the regular position $x$ before ordering. If $x<\zl-r$, the policy orders the cap $r$ and expedites the remaining difference, so the position after ordering is $\zl$. If $\zl-r\le x\le\zu-r$, the policy orders the cap and does not expedite. If $x>\zu-r$, the policy cuts the regular order to $(\zu-x)^+$, so the position becomes $\max\{x,\zu\}$. Once the regular position after ordering is in the band $[\zl,\zu]$, it remains there, because a demand only lowers it, the express rule raises it back to at least $\zl$, and the regular rule never raises it above $\zu$.

Three special cases are familiar. With $\zu=\infty$, the policy orders $r$ regular units in every period and is a tailored base-surge policy \citep{AllonVanMieghem2010}, which keeps the express position at or above $\zl-Lr$ from period $L$ on. With $\zl=\zu$, the regular position returns to the same level in every period, and the policy is a single-index policy \citep{SchellerWolfEtAl2007}. With $r=\infty$, the policy never expedites and is the regular-only base-stock policy with level $\zu$. We write $C^\star_\CBS$ for the infimum of $C(\pi_\CBS(r,\zl,\zu))$ over the three parameters and call it the cost of the capped base-surge family, so taking $r=\infty$ shows that this cost is at most the regular-only cost, that is, $C^\star_\CBS\le C_\RO$.

\subsection{Dual-Index Policies}\label{sec:di-def}

A dual-index policy \citep{VeeraraghavanSchellerWolf2008} controls the two positions separately through an express level $z_E$ and a regular level $z_R$. In every period, it first raises the express position to its level by an express order and then the regular position to its level by a regular order.

\begin{definition}[{\sc Dual-Index Policy}]\label{def:di}
Let $-\infty\le z_E\le z_R<\infty$. In each period, the policy $\pi_\DI(z_E,z_R)$ places the following two orders, of which the express order comes first.

(i) \emph{Express rule.} It orders from the express supplier the smallest quantity that brings the express position to at least $z_E$, which is zero if the express position already exceeds $z_E$.

(ii) \emph{Regular rule.} It then orders from the regular supplier the smallest quantity that brings the regular position, which includes the express order just placed, to at least $z_R$.\Halmos
\end{definition}

We start a dual-index policy with net inventory $z_R$ and no orders in transit, so that both positions equal $z_R$ before the first order. The regular position after ordering then equals $z_R$ in every period, because each demand lowers this position and the two orders of the next period raise it back. Hence, for $t\ge2$, the two orders of period $t$ sum to the preceding demand $D_{t-1}$. To cover the first periods in the equations below, we set $D_0:=0$ and $q_j^R:=0$ for $j\le0$. Following \citet{VeeraraghavanSchellerWolf2008}, we write $\Delta:=z_R-z_E$ for the \emph{spread} between the two levels and call the amount by which the express position after ordering exceeds its level the \emph{overshoot}. Since the express position leaves out the last $L$ regular orders, which are still in transit, the overshoot is
\begin{equation}\label{eq:overshoot}
O_t(\Delta):=J_t-z_E=\Delta-\sum_{j=t-L+1}^{t}q_j^R .
\end{equation}
The express rule keeps the overshoot nonnegative, so the regular orders of any $L$ consecutive periods sum to at most the spread. The policy orders the preceding demand from the regular supplier as far as this limit allows and expedites the rest, so
\begin{equation}\label{eq:di-orders}
q_t^R=\min\Bigl\{D_{t-1},\;\Delta-\sum_{j=t-L+1}^{t-1}q_j^R\Bigr\},\qquad q_t^E=D_{t-1}-q_t^R .
\end{equation}
With $z_E=-\infty$, the spread is infinite, so the policy never expedites and is the regular-only base-stock policy with level $z_R$, and, with $z_E=z_R$, the spread is zero, so the policy orders only from the express supplier. We write $C^\star_\DI$ for the infimum of $C(\pi_\DI(z_E,z_R))$ over the two levels and call it the cost of the dual-index family, so $C^\star_\DI\le C_\RO$ as well. The recursion \eqref{eq:di-orders} makes dual-index policies hard to analyze, because each regular order depends on the preceding $L-1$ regular orders, which depend on earlier orders in turn. Section~\ref{sec:second} avoids the recursion by comparing the policy with a sequence of regular orders that obeys the same limit and has a known distribution.

\section{The Policy Choice}\label{sec:results}

\subsection{A Uniform Guarantee and Sufficient Conditions}\label{sec:uniform}

The next theorem bounds the cost of the less costly family on every instance and gives conditions under which one family alone suffices. The conditions involve only two cost ratios. In holding-cost units, $\beta=c/L$ is the express premium divided by the cost of holding a unit over the lead-time gap, and $p/\beta=pL/c$ is the cost of backlogging a unit over the entire gap divided by the premium. The firm can, therefore, check the conditions from its costs and lead times, before it estimates demand.

\begin{theorem}[{\sc A Uniform Guarantee}]\label{thm:main}
For all lead times, costs, and demand distributions,
\begin{equation}\label{eq:main}
 \min\{C^\star_\CBS,C^\star_\DI\}\le\frac{\rme}{\rme-1}\,\OPT .
\end{equation}
The following conditions suffice for one family alone.
\begin{alignat*}{2}
 C^\star_\CBS &\le \frac{11}{7}\,\OPT &\qquad&\text{if }\ \beta\le2\ \text{or}\ p\le 2(1+\beta),\\
 C^\star_\DI &\le \frac{\rme}{\rme-1}\,\OPT &&\text{if }\ p\le \beta\sqrt{1+\beta}.
\end{alignat*}
If $p\le\beta$, a regular-only base-stock policy is optimal among all admissible policies.
\end{theorem}

\begin{figure}[htbp]
\centering\SingleSpaced
\begin{tikzpicture}
\begin{axis}[width=.88\linewidth,height=.365\linewidth,xmode=log,log basis x=2,xmin=.5,xmax=64,ymin=0,ymax=7,xtick={.5,1,2,4,8,16,32,64},xticklabels={$1/2$,$1$,$2$,$4$,$8$,$16$,$32$,$64$},ytick={0,1,2,3,4,5,6,7},tick label style={font=\footnotesize},label style={font=\small},ylabel={Gap backlog cost / premium $p/\beta$},xlabel={Expediting cost ratio $\beta$ (log scale)},axis on top,clip=true]
\path[fill=lsOrng!22] (axis cs:4.828427,1)--plot[domain=4.828427:64,samples=100] (axis cs:\x,{sqrt(1+\x)})--(axis cs:64,1)--cycle;
\path[fill=lsTeal!17] (axis cs:.5,1)--(axis cs:.5,7)--(axis cs:2,7)--(axis cs:2,3)--plot[domain=2:64,samples=140] (axis cs:\x,{2+2/\x})--(axis cs:64,1)--cycle;
\path[fill=black!10] (axis cs:.5,0) rectangle (axis cs:64,1);
\draw[lsTeal,thick] (axis cs:2,3)--(axis cs:2,7);
\addplot[domain=2:64,samples=160,lsTeal,thick,no marks]{2+2/x};
\addplot[domain=4.828427:64,samples=100,lsOrng,thick,no marks]{sqrt(1+x)};
\draw[black!65,thick] (axis cs:.5,1)--(axis cs:64,1);
\node[align=center,font=\small] at (axis cs:1,4.35) {Capped\\base-surge};
\node[align=center,font=\small] at (axis cs:5.45,5.35) {Compare both families\\using demand};
\node[font=\footnotesize] at (axis cs:6,1.63) {Capped base-surge};
\node[font=\small] at (axis cs:30,3.62) {Dual-index};
\node[font=\footnotesize] at (axis cs:5.66,.5) {Regular only};
\end{axis}
\end{tikzpicture}
\par\vspace{2pt}
\caption{Identifying a Family That Achieves the Guarantee from Costs and Lead Times Alone}\label{fig:map}
\par\vspace{4pt}
\begin{minipage}{.96\linewidth}
\SingleSpaced\footnotesize\emph{Notes.} The shaded regions use the sufficient conditions in Theorem~\ref{thm:main}. Where several conditions hold, the figure shows regular-only replenishment for $p/\beta\le1$ and otherwise the capped base-surge family. The curves $2+2/\beta$ and $\sqrt{1+\beta}$ meet at $\beta=2+2\sqrt2$. A boundary between two regions does not indicate that the less costly family changes there.
\end{minipage}
\end{figure}
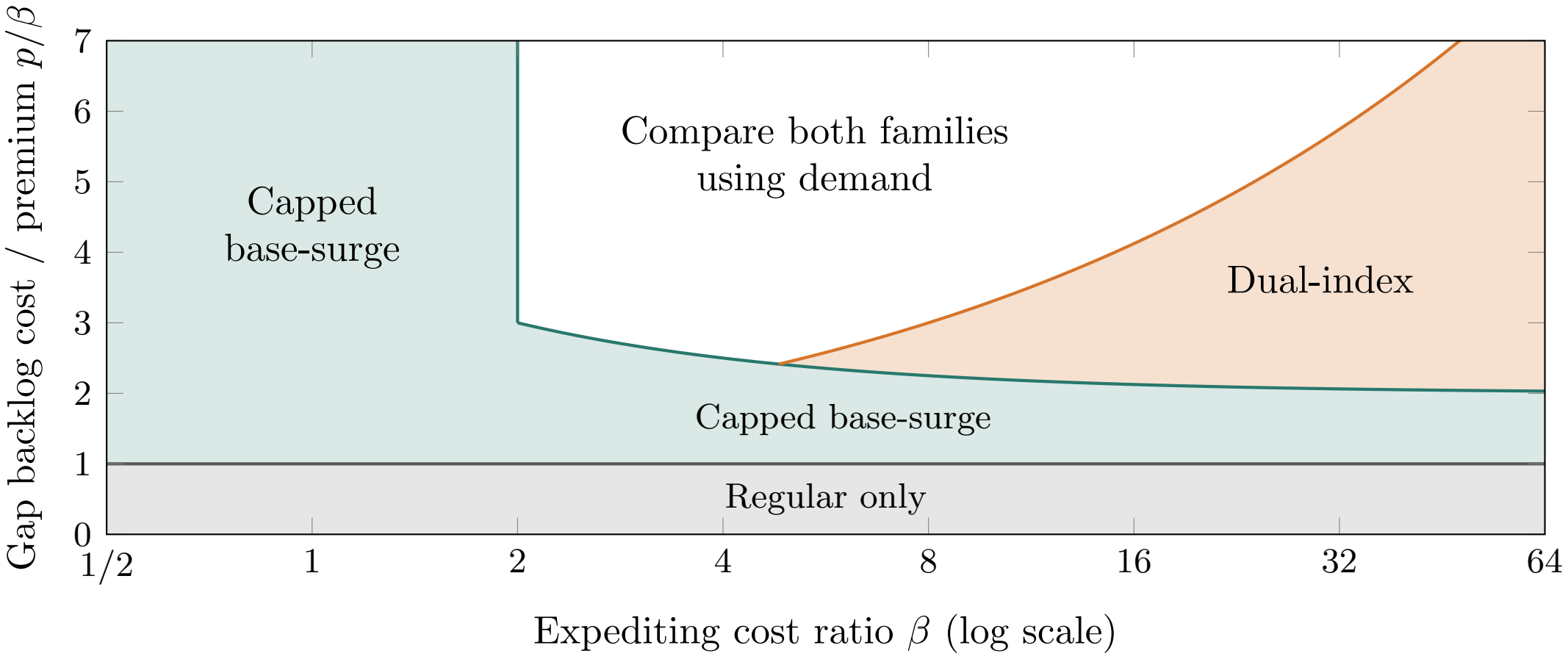

To illustrate the conditions, take a period of one week and a lead-time gap of six weeks. If the premium is at most twelve weeks of holding cost, then $\beta\le2$, and the capped base-surge family alone achieves $11/7$. Now, suppose that the premium equals 48 weeks of holding cost, so that $\beta=8$, $2(1+\beta)=18$, and $\beta\sqrt{1+\beta}=24$. If a week of backlog costs 18 times a week of holding, both conditions hold, and either family achieves the guarantee. At 24 times, only the condition for the dual-index family holds. At 50 times, neither condition holds, and the theorem ensures only that at least one of the two families achieves $\rme/(\rme-1)$, so the firm compares the two families using the demand distribution, as Section~\ref{sec:inputs} describes. Figure~\ref{fig:map} shows where each condition holds.

\subsection{Individual Families}\label{sec:alone}

If the conditions for a family fail, the bound \eqref{eq:main} still holds for the less costly family, which may be the other one. The next theorem bounds the cost of each family on every instance and shows that the factor $2$ is tight for the capped base-surge family and that the dual-index family, which can be nearly optimal when the capped base-surge family is not, has no performance guarantee of a constant factor. Hence, the factor $\rme/(\rme-1)$ in Theorem~\ref{thm:main} requires both families.

\begin{theorem}[{\sc Individual Families}]\label{thm:single}

(i) For all lead times, costs, and demand distributions,
\[
 C^\star_\CBS\le[1+(1-\beta/p)^+]\,\OPT\le 2\,\OPT
 \qquad\text{and}\qquad
 C^\star_\DI\le\bigl[1-(1+1/\beta)^{-\beta}\bigr]^{-1}\,\OPT .
\]

(ii) Along a sequence of instances with $\OPT>0$, $C^\star_\CBS/\OPT\to2$ and $C^\star_\DI/\OPT\to1$.

(iii) For every express premium $c$, backlog cost $p$, express lead time $L_E$, and integer $m\ge1$, there is an instance in which demand takes $m+1$ values and $C^\star_\DI\ge(1/5)m^{1/4}C^\star_\CBS>0$.
\end{theorem}

In part (i), the bound for the capped base-surge family improves on the factor $2$ when the premium is not small relative to the cost of backlogging a unit over the gap, and it equals $3/2$ if $p=2\beta$. The bound for the dual-index family depends only on the expediting cost ratio: it equals $2$ at $\beta=1$ and decreases to $\rme/(\rme-1)$ as $\beta$ grows, but it grows without limit as $\beta$ decreases to zero, where the capped base-surge family achieves $11/7$. This family, however, needs both its cap and its upper level for a performance guarantee of a constant factor, because the better of tailored base-surge policies, which have no upper level, and regular-only policies, which have no cap, can cost nearly $(L_R+1)/(L_E+1+c/p)$ times the optimal cost, a ratio that grows without limit in the regular lead time at a fixed express lead time and cost ratio $c/p$ (Appendix~\ref{app:two}).

Parts (ii) and (iii) show that neither family dominates, because the two keep different records of past demands. The orders of a dual-index policy depend only on the preceding demand and the last $L-1$ regular orders, by \eqref{eq:di-orders}, whereas a capped base-surge policy lets the regular position vary between two levels and record how far past demands have fallen short of the cap. For part (ii), we construct instances in which demand equals the same small amount in most periods, is zero in a few periods, and, rarely, is a spike that exceeds the usual amount by one unit (Appendix~\ref{app:two}). Over a lead-time gap, the periods without demand raise the overshoot of a dual-index policy to about one unit, so the policy orders almost an entire spike from the regular supplier. Under a capped base-surge policy, the regular orders must nearly cover the usual demand in every period, so a spike requires either one more unit of stock in every period or one more express unit after each spike, and either choice adds about as much per period as the optimal cost.

For part (iii), we construct instances in which demand equals its largest value in most periods and occasionally falls short of this value by one of $m$ amounts of very different sizes (Appendix~\ref{app:none}). A tailored base-surge policy keeps the units that a shortfall leaves until later demands use them, and its cost is at most a multiple of $m^{1/2}$, which bounds the standard deviation of demand. A dual-index policy reduces its regular order after a shortfall, which leaves room under the spread for larger regular orders, but only during the next lead-time gap. The policy, therefore, expedites whenever the demands during a gap exceed its spread, and a larger spread avoids these express orders only by holding the shortfalls of an entire gap in stock. We show that every dual-index policy, in contrast, costs at least a multiple of $m^{3/4}$. In these instances, the lead-time gap is long relative to the premium, so the expediting cost ratio is small, as the bound in part (i) requires.

\section{Bounds from Lead-Time Demand}\label{sec:inputs}

The factors in Theorems~\ref{thm:main} and~\ref{thm:single} do not use the demand distribution, so a policy can be much closer to optimal than they indicate. This section gives a lower bound on the optimal cost and upper bounds on the costs of one policy from each family, all computed from the distributions of lead-time demand, namely, the demand over the lead-time gap and the demand over the express lead time, including the period of the order. If an upper bound is close to the lower bound, its policy is close to optimal, and the firm can stop searching. The bounds also limit the fee that the firm should pay for access to the express supplier (Section~\ref{sec:access}), and the lower bound is the first step in the proof of Theorem~\ref{thm:main}. Throughout, $D^{(L)}$ and $D^{(\ell)}$ denote independent copies of these two demands, which are $D_t^{(L)}$ and $D_t^{(\ell)}$ in \eqref{eq:commit}, even when $L=\ell$. We assume $\beta<p$, because a regular-only base-stock policy is otherwise optimal among all policies (Theorem~\ref{thm:main}; \citealt{SheopuriEtAl2010}).

\subsection{The Pooled Relaxation}\label{sec:pool}

By the commitment constraint \eqref{eq:commit}, every policy fixes the committed level $z_t$ before it observes the gap demand $D_t^{(L)}$ of the next $L$ periods, and its express orders respond to that demand one period at a time. We relax this timing in the firm's favor. Suppose that the firm chooses a level $z$, observes the entire gap demand $D^{(L)}$, and then buys a single quantity $q\ge0$ of express supply, which we call the \emph{pooled quantity}, at a price of $\eta\ge0$ per unit. The net inventory is then $z-D^{(L)}+q-D^{(\ell)}$, as in \eqref{eq:commit}, and the lowest expected cost of this \emph{pooled relaxation} is
\begin{equation}\label{eq:pool}
 \mathcal L(\eta):=\inf_z\,\E\min_{q\ge0}\bigl\{\eta q+\E[g_p(z-D^{(L)}+q-D^{(\ell)})\mid D^{(L)}]\bigr\}.
\end{equation}
At the price $\beta=c/L$, the relaxation gives a lower bound on the optimal cost, as we prove below, and we write $\mathcal L:=\mathcal L(\beta)$ for this bound. The price is $c/L$ instead of $c$, because each express order $q_i^E$ is part of the express volume $u_t$ in $L$ consecutive periods $t$, so charging $\beta$ per unit of $u_t$ in every period recovers the premium $c$ of each express unit. We solve the relaxation at a general price $\eta$, because Section~\ref{sec:second} uses prices above $\beta$ to choose the levels of a dual-index policy.

For $0<\eta<p$, the relaxation consists of two newsvendor decisions, first for the pooled quantity and then for the level. Fix $z$ and $D^{(L)}$, and call $y:=z-D^{(L)}+q$ the position after the purchase. At $y$, the right derivative of the inventory cost is one if $D^{(\ell)}\le y$ and $-p$ otherwise. Including the price of express supply, the right marginal cost at $y$ is $\eta+\Prb(D^{(\ell)}\le y)-p\,\Prb(D^{(\ell)}>y)$, which is negative as long as $\Prb(D^{(\ell)}\le y)<(p-\eta)/(1+p)$. The firm, therefore, raises the position $z-D^{(L)}$ to at least the express level
\begin{equation}\label{eq:zE}
 z_E(\eta):=F_{D^{(\ell)}}^{-1}\Bigl(\frac{p-\eta}{1+p}\Bigr),
\end{equation}
which is the newsvendor level for the demand $D^{(\ell)}$ with the underage cost $p-\eta$ and the overage cost $1+\eta$. Thus, the firm buys the pooled quantity $q=(D^{(L)}+z_E(\eta)-z)^+$. Since the position after this purchase is at least $z_E(\eta)$, a backlog occurs only in the event $D^{(\ell)}>z_E(\eta)$, which has the probability $(1+\eta)/(1+p)$.\footnote{For example, this probability is 20\% if $p=9$ and $\eta=1$. If $D^{(\ell)}=z_E(\eta)$ has a positive probability, an independent random draw decides whether it counts in the event, so that the event has exactly the stated probability.} The choice of the level $z$, therefore, depends on the total demand $D^{(L)}+D^{(\ell)}$ conditional on this event. Let $\tilde D_\eta$ be a random variable with this conditional distribution, that is, $\Prb(\tilde D_\eta\le x)=\Prb(D^{(L)}+D^{(\ell)}\le x\mid D^{(\ell)}>z_E(\eta))$ for all $x$. The condition excludes the realizations of $D^{(\ell)}$ below $z_E(\eta)$ and does not change the distribution of the gap demand $D^{(L)}$, which is independent of $D^{(\ell)}$. A realization of $D^{(\ell)}$ above $z_E(\eta)$ enters $\tilde D_\eta$ in full, not only by its excess over $z_E(\eta)$.

We show below that the relaxation at a level $z$ costs $z-(L+\ell)\mu+(1+\eta)\,\E(\tilde D_\eta-z)^+$, where $(L+\ell)\mu$ is the mean total demand. Up to a constant, this cost is the newsvendor cost for the demand $\tilde D_\eta$ with underage cost $\eta$ and overage cost one. Hence, the firm chooses the regular level
\begin{equation}\label{eq:zR}
 z_R(\eta):=F_{\tilde D_\eta}^{-1}\Bigl(\frac{\eta}{1+\eta}\Bigr).
\end{equation}
The next proposition evaluates the relaxation at this level and proves the lower bound $\mathcal L\le\OPT$.

\begin{proposition}[{\sc A Bound from Lead-Time Demand}]\label{prop:pool}
Suppose $\beta<p$. Then, $\mathcal L(\beta)\le\OPT$, where, for every price $\eta\in(0,p)$,
\begin{equation}\label{eq:lower}
 \mathcal L(\eta)=z_R(\eta)-(L+\ell)\mu+(1+\eta)\,\E(\tilde D_\eta-z_R(\eta))^+ .
\end{equation}
If, in addition, $z_R(\beta)\ge D^{(L)}+z_E(\beta)$ almost surely, a regular-only base-stock policy is optimal.
\end{proposition}

At the price $\beta$, the expression \eqref{eq:lower} equals $\E(\tilde D_\beta\mid\tilde D_\beta>z_R(\beta))-(L+\ell)\mu$, the mean of $\tilde D_\beta$ conditional on an event of probability $1/(1+\beta)$, less the mean total demand.\footnote{Since $\tilde D_\beta\ge z_R(\beta)$ in this event of probability $1/(1+\beta)$, the conditional mean of $\tilde D_\beta-z_R(\beta)$ is $(1+\beta)\,\E(\tilde D_\beta-z_R(\beta))^+$. If $\tilde D_\beta=z_R(\beta)$ has a positive probability, an independent random draw again decides whether it counts in the event.} The two conditions, $D^{(\ell)}>z_E(\beta)$ in the definition of $\tilde D_\beta$ and $\tilde D_\beta>z_R(\beta)$, correspond to the two decisions. The pooled quantity prevents a backlog as long as the demand $D^{(\ell)}$ is at most $z_E(\beta)$, and the level $z_R(\beta)$, which the firm commits in advance, prevents a backlog as long as the total demand $D^{(L)}+D^{(\ell)}$ is at most $z_R(\beta)$. If $z_R(\beta)\ge D^{(L)}+z_E(\beta)$ almost surely, the firm never buys a pooled quantity, so $\mathcal L$ is the cost of the regular-only base-stock policy with the level $z_R(\beta)$, which is, therefore, optimal.

The next lemma evaluates the expected cost of a level $z$ with any express quantity $q$ that is at least the best pooled quantity. We apply the lemma in the proof of Proposition~\ref{prop:pool} and, with the express volume of a dual-index policy as $q$, in Section~\ref{sec:simple} and Appendix~\ref{app:pool}.

\begin{lemma}[{\sc Cost of an Express Volume}]\label{lem:adjust}
Suppose $0<\eta<p$ and $z$ is a real number. Let $q$ be an integrable random variable with $q\ge(D^{(L)}+z_E(\eta)-z)^+$ such that $D^{(\ell)}$ is independent of $(D^{(L)},q)$, and let $y:=z-D^{(L)}+q$ denote the position after the purchase. Then,
\begin{equation}\label{eq:adjust-d}
 \E[g_p(y-D^{(\ell)})+\eta q]=z-(L+\ell)\mu+(1+\eta)\,\E\bigl[\max\{q,\,D^{(L)}+D^{(\ell)}-z\}\bigm|D^{(\ell)}>z_E(\eta)\bigr].
\end{equation}
\end{lemma}

\proof{Proof.} Since $q\ge D^{(L)}+z_E(\eta)-z$, we have $y\ge z_E(\eta)$, so $D^{(\ell)}$ exceeds $y$ only if it exceeds $z_E(\eta)$. This event has the probability $(1+\eta)/(1+p)$, and $y$ is independent of $D^{(\ell)}$, so $(1+p)\,\E(D^{(\ell)}-y)^+=(1+\eta)\,\E[(D^{(\ell)}-y)^+\mid D^{(\ell)}>z_E(\eta)]$. Since $g_p(x)=x+(1+p)x^-$, $\E y-\ell\mu=z-(L+\ell)\mu+\E q$, and $q$ is independent of $D^{(\ell)}$, we obtain
\[
 \E[g_p(y-D^{(\ell)})+\eta q]=z-(L+\ell)\mu+(1+\eta)\,\E\bigl[q+(D^{(\ell)}-y)^+\bigm|D^{(\ell)}>z_E(\eta)\bigr],
\]
which is \eqref{eq:adjust-d}, because $q+(D^{(\ell)}-y)^+=\max\{q,\,q+D^{(\ell)}-y\}$ and $q-y=D^{(L)}-z$.\Halmos
\endproof

\proof{Proof of Proposition~\ref{prop:pool}.} The proof has five steps. The first three prove \eqref{eq:lower} by finding the best pooled quantity for a level, evaluating its cost, and minimizing over the level. The last two take the price $\beta$ and compare the relaxation with an arbitrary policy and with regular-only replenishment.

\hd{Step 1: The pooled quantity.}Fix a level $z$ and a value of $D^{(L)}$, and let $y:=z-D^{(L)}+q$ denote the position after the purchase of $q$ units. The cost $\eta q+\E g_p(y-D^{(\ell)})$ is convex in $q$, and its right derivative is the right marginal cost at $y$, which, as computed before \eqref{eq:zE}, is negative if $\Prb(D^{(\ell)}\le y)<(p-\eta)/(1+p)$ and nonnegative otherwise. By the definition of $z_E(\eta)$ as a quantile, this derivative is negative for $y<z_E(\eta)$ and nonnegative for $y\ge z_E(\eta)$. The best purchase, therefore, raises the position to $\max\{z-D^{(L)},z_E(\eta)\}$, so the best pooled quantity is $q=(D^{(L)}+z_E(\eta)-z)^+$.

\hd{Step 2: The cost at a level.}Apply Lemma~\ref{lem:adjust} to this quantity $q$. Given $D^{(\ell)}>z_E(\eta)$, we have $D^{(L)}+D^{(\ell)}-z\ge D^{(L)}+z_E(\eta)-z$, so $\max\{q,\,D^{(L)}+D^{(\ell)}-z\}=(D^{(L)}+D^{(\ell)}-z)^+$, whose conditional mean is $\E(\tilde D_\eta-z)^+$. Hence, the relaxation at level $z$ and price $\eta$ costs $z-(L+\ell)\mu+(1+\eta)\,\E(\tilde D_\eta-z)^+$.

\hd{Step 3: The best level.}This cost is convex in $z$, and its right derivative is $1-(1+\eta)\,\Prb(\tilde D_\eta>z)$, which is negative if $\Prb(\tilde D_\eta\le z)<\eta/(1+\eta)$ and nonnegative otherwise. The cost is, therefore, lowest at the quantile $z_R(\eta)$, which proves the formula \eqref{eq:lower} at every price $\eta\in(0,p)$.

\hd{Step 4: Comparison with an arbitrary policy.}Consider a policy $\pi$ of finite cost. By \eqref{eq:commit}, its net inventory is $I_{t+L_E}=z_t-D_t^{(L)}+u_t-D_t^{(\ell)}$ for $t>L$, where $z_t$ is independent of $(D_t^{(L)},D_t^{(\ell)})$ and $D_t^{(\ell)}$ is independent of $(z_t,D_t^{(L)},u_t)$. Given $(z_t,D_t^{(L)},u_t)$, the mean of $g_p(I_{t+L_E})+\beta u_t$ is at least the minimum of $\beta q+\E g_p(z_t-D_t^{(L)}+q-D^{(\ell)})$ over $q\ge0$, because $u_t\ge0$. Since $D_t^{(L)}$ is independent of $z_t$ and distributed as $D^{(L)}$, averaging over $D_t^{(L)}$ and then over $z_t$ shows that $\E[g_p(I_{t+L_E})+\beta u_t]\ge\mathcal L$. Each express order $q_i^E$ enters $u_t$ in at most the $L$ periods $t=i,\ldots,i+L-1$, and $\beta L=c$, so
\[
 (n-L)\mathcal L\le\sum_{t=L+1}^{n}\E\bigl[g_p(I_{t+L_E})+\beta u_t\bigr]\le\E\sum_{t=1}^{n+L_E}\bigl[g_p(I_t)+cq_t^E\bigr].
\]
Dividing by $n$ and letting $n$ grow gives $\mathcal L\le C(\pi)$, and, since $\pi$ is arbitrary, $\mathcal L\le\OPT$.

\hd{Step 5: Regular-only replenishment.}Suppose $z_R(\beta)\ge D^{(L)}+z_E(\beta)$ almost surely. Then, the pooled quantity at the level $z_R(\beta)$ is zero, so $\mathcal L=\E g_p(z_R(\beta)-D^{(L)}-D^{(\ell)})$. Since $D^{(L)}+D^{(\ell)}$ is a sum of $L+\ell=L_R+1$ independent demands, it has the distribution of $D^{(L_R+1)}$, and this cost is at least $C_\RO$ by \eqref{eq:ro}. Together with $\mathcal L\le\OPT\le C_\RO$, this shows that $\mathcal L=\OPT=C_\RO$, and the regular-only base-stock policy with the level $z_R(\beta)$ is optimal, which proves the last statement.\Halmos
\endproof

\subsection{Two Quantile Heuristic Policies}\label{sec:simple}

The relaxation suggests one policy in each family whose parameters are quantiles, which we call the \emph{quantile heuristic policies}. For the dual-index family, we use the express level $z_E(\beta)$ of the relaxation and choose a regular level $z$. For the capped base-surge family, we use equal levels, which gives a single-index policy. Its regular position after ordering is constant, so the policy replaces each demand $D$ by $\min\{D,r\}$ regular units and $(D-r)^+$ express units, independently across periods.

\begin{proposition}[{\sc Two Quantile Heuristic Policies}]\label{prop:bounds}

(i) For $r\ge0$, let $D,D_1,\ldots,D_L$ be independent demands that are independent of $D^{(\ell)}$, and let $Z_r:=D^{(\ell)}+\sum_{i=1}^L\min\{D_i,r\}$. The capped base-surge policy with cap $r$ and both levels equal to $F_{Z_r}^{-1}(p/(1+p))$ has cost
\begin{equation}\label{eq:A}
 \overline C_\CBS(r):=\min_y\E g_p(y-Z_r)+c\,\E(D-r)^+ .
\end{equation}

(ii) For $z$ with $\Prb(\tilde D_\beta\le z)>0$, the dual-index policy with levels $(z_E(\beta),z)$ costs at most
\begin{equation}\label{eq:J}
 \overline C_\DI(z):=z-(L+\ell)\mu+(1+\beta)\bigl[\E \tilde D_\beta-\E(\tilde D_\beta\mid \tilde D_\beta\le z)\bigr].
\end{equation}
\end{proposition}

For part (i), the express position is the common level less the regular orders of the last $L$ periods, each of which is $\min\{D_i,r\}$ for an independent demand $D_i$. Hence, the net inventory equals the common level less $Z_r$ in distribution, and the best common level is a newsvendor quantile of $Z_r$. For part (ii), the express position of the dual-index policy is $J_t=z_E(\beta)+O_t$, the express level plus the overshoot. By \eqref{eq:commit}, the policy buys the express volume $u_t=D_t^{(L)}+z_E(\beta)-z+O_t$, which is at least the pooled quantity $(D_t^{(L)}+z_E(\beta)-z)^+$, because $O_t\ge0$ and $u_t\ge0$. Thus, Lemma~\ref{lem:adjust} at $\eta=\beta$ gives an expected cost per period of $z-(L+\ell)\mu+(1+\beta)\{\E \tilde D_\beta-z+\E[(J_t-D_t^{(\ell)})^+\mid D_t^{(\ell)}>z_E(\beta)]\}$, whose last term is the mean stock that remains if the demand $D_t^{(\ell)}$ exceeds $z_E(\beta)$. Appendix~\ref{app:pool} bounds the long-run average of this term by $z-\E(\tilde D_\beta\mid \tilde D_\beta\le z)$, which gives part (ii).

At the level $z_R(\beta)$ of the relaxation, the lower bound $\mathcal L$ and the upper bound \eqref{eq:J} differ by\footnote{The difference is $(1+\beta)[\E \tilde D_\beta-\E(\tilde D_\beta\mid \tilde D_\beta\le z_R(\beta))-\E(\tilde D_\beta-z_R(\beta))^+]$. Splitting $\E \tilde D_\beta$ and $\E(\tilde D_\beta-z_R(\beta))^+$ at $z_R(\beta)$ gives \eqref{eq:slack}.}
\begin{equation}\label{eq:slack}
 \overline C_\DI(z_R(\beta))-\mathcal L
 = (1+\beta)\,\Prb(\tilde D_\beta>z_R(\beta))\,\E[z_R(\beta)-\tilde D_\beta\mid \tilde D_\beta\le z_R(\beta)] .
\end{equation}
The right side is $1+\beta$ times the probability that $\tilde D_\beta$ exceeds the level $z_R(\beta)$ times the mean amount by which $\tilde D_\beta$ falls short of this level otherwise, so the difference is small if $\tilde D_\beta$ seldom exceeds the level or is close to it otherwise. If the right side of \eqref{eq:slack} is at most $\mathcal L/(\rme-1)$, the dual-index policy with the levels $z_E(\beta)$ and $z_R(\beta)$ costs at most $\rme/(\rme-1)$ times $\mathcal L\le\OPT$ and achieves the guarantee.

The lower bound $\mathcal L$ and the two quantile heuristic policies give a decision procedure if demand has finite support. The firm computes $\mathcal L$ and the regular-only cost $C_\RO$, evaluates $\overline C_\CBS(r)$ at candidate caps, and evaluates $\overline C_\DI(z)$ at the support points of $\tilde D_\beta$, which suffices because $\overline C_\DI$ increases with slope one between them. If the smallest of these costs is at most $\rme/(\rme-1)$ times $\mathcal L$, the corresponding policy achieves the guarantee on this instance, without a dynamic program or a search over either family. A firm that already uses a capped base-surge policy inserts the cost of that policy in the same comparison: if that cost is within $3\%$ of $\mathcal L$, no redesign saves more than $3\%$ of $\mathcal L$ per period. If neither policy meets this bound, one of the two families still achieves the guarantee by Theorem~\ref{thm:main}, and Section~\ref{sec:proof} shows how to choose a policy and its parameters.

\subsection{The Value of Express Access}\label{sec:access}

Suppose that the express supplier offers to remain available for a fee per period, which the firm pays in addition to the premium $c$ for each unit expedited, and the firm decides once, before operations begin, whether to accept. Without the contract, the lowest cost is $C_\RO$ in \eqref{eq:ro}, because a base-stock policy is optimal with a single supplier, and, with the contract, the lowest cost before the fee is $\OPT$. The fee at which the firm is indifferent, which we call the break-even fee, is, therefore, $f^\star:=C_\RO-\OPT$. The next corollary bounds this fee without computing $\OPT$.

\begin{corollary}[{\sc Value of Express Access}]\label{cor:fee}
Suppose $\overline C$ is the cost of a feasible policy with access to both suppliers. Then, the break-even fee satisfies
\begin{equation}\label{eq:fee}
 (C_\RO-\overline C)^+\le f^\star\le C_\RO-\mathcal L .
\end{equation}
Moreover, for every fee $f\ge0$, choosing regular-only replenishment or a family with access gives $\min\{C_\RO,f+C^\star_\CBS,f+C^\star_\DI\}\le[\rme/(\rme-1)]\min\{C_\RO,f+\OPT\}$.
\end{corollary}

The bounds in \eqref{eq:fee} follow from $\mathcal L\le\OPT\le\overline C$, where the first inequality is Proposition~\ref{prop:pool}. The last bound follows from Theorem~\ref{thm:main}, because $f\ge0$ and $\rme/(\rme-1)\ge1$ give $\min\{C_\RO,f+[\rme/(\rme-1)]\OPT\}\le[\rme/(\rme-1)]\min\{C_\RO,f+\OPT\}$. A fee below the lower bound in \eqref{eq:fee} justifies the contract, and a fee above the upper bound rules it out, whichever policy the firm would use.

\section{Proof of the Uniform Guarantee}\label{sec:proof}

The proof has four parts. Section~\ref{sec:common} replaces an arbitrary policy by a stationary sequence of positions and orders that costs no more, which we call the policy's stationary counterpart, and defines its express share, the fraction of cost spent on express premiums. Section~\ref{sec:capcost} bounds the cost of the capped base-surge family by the value of an optimal stopping problem, and Section~\ref{sec:second} bounds the cost of the dual-index family by taking both levels from the pooled relaxation at a price above $\beta$. The first bound is strongest at a large express share, and the second at a small one. Section~\ref{sec:selection} shows that, at every express share, one of the two bounds is at most $\rme/(\rme-1)$ times the counterpart's cost. Appendices~\ref{app:stationary} and~\ref{app:cbs}--\ref{app:price} give the proofs that this section omits or sketches.

\subsection{The Stationary Counterpart}\label{sec:common}

An arbitrary policy need not reach a steady state, so its long-run averages are awkward to compare with the costs of the two families. The next lemma replaces the policy by a stationary sequence of positions, orders, and demands that satisfies the same inventory identities and costs no more.

\begin{lemma}[{\sc Stationary Counterpart}]\label{lem:stationary}
Suppose a policy has finite cost. Then, there is a stationary sequence $(J_t,q_t^R,q_t^E,D_t)_{t\in\mathbb Z}$ with integrable components that satisfies \eqref{eq:balance} and whose expected cost per period, $\E[g_p(I_{t+L_E})+cq_t^E]$, is at most the policy's cost. The demands from period $t$ on are i.i.d.\ and independent of the earlier demands and of the orders and positions through period $t$.
\end{lemma}

Appendix~\ref{app:stationary} gives the proof. We call this sequence a \emph{stationary counterpart} of the policy. A stationary counterpart need not come from a policy, but it has the two properties of a policy that our bounds use: the identities \eqref{eq:balance}, and hence the commitment constraint \eqref{eq:commit}, and the independence of future demands from past orders. By stationarity, the counterpart's mean regular order $\E q_t^R$, mean express order $\E q_t^E$, and mean express volume $\E u_t$ do not depend on the period $t$. By \eqref{eq:balance}, these means and the counterpart's cost $C_0$ satisfy
\begin{equation}\label{eq:c0}
 \E q_t^R+\E q_t^E=\mu,\qquad \E u_t=L\,\E q_t^E,\qquad C_0:=\E g_p(I_{t+L_E})+c\,\E q_t^E=\E g_p(I_{t+L_E})+\beta\,\E u_t .
\end{equation}
By the lemma, the committed level $z_t$ in \eqref{eq:commit} is independent of $(D_t^{(L)},D_t^{(\ell)})$, and the demand $D_t^{(\ell)}$ is independent of $(z_t,D_t^{(L)},u_t)$. The level $z_t$ and the express volume $u_t$ are, therefore, feasible choices in the pooled relaxation \eqref{eq:pool} at every price $\eta\ge0$ of the pooled quantity, although $u_t$ need not be the best quantity. Hence, the cost $\mathcal L(\eta)$ of the relaxation at the price $\eta$ is at most the counterpart's inventory cost plus $\eta$ times its mean express volume,
\begin{equation}\label{ro}
 \mathcal L(\eta)\le\E g_p(I_{t+L_E})+\eta\,\E u_t=C_0+(\eta-\beta)\,\E u_t,\qquad \eta\ge0 .
\end{equation}
At $\eta=p$, a pooled unit costs at least as much as the backlog that it removes, so buying none is optimal, and $\mathcal L(p)=C_\RO$. Hence, $C_\RO\le C_0$ in two cases: if $\beta\ge p$, by \eqref{ro} at $\eta=p$, and if $C_0=0$, because then $\E g_p(I_{t+L_E})=\E u_t=0$. In both cases, a regular-only base-stock policy costs no more than the counterpart. For the rest of the proof, we take $\beta<p$ and $C_0>0$. We call $c\,\E q_t^E/C_0=\beta\,\E u_t/C_0$, the fraction of the counterpart's cost that is spent on express premiums, the \emph{express share}. By \eqref{ro}, the cost of the relaxation at a price $\eta>\beta$ exceeds $C_0$ by at most $(\eta-\beta)\,\E u_t=(\eta/\beta-1)\,\beta\,\E u_t$, which is a small fraction of $C_0$ if the express share is small.

\subsection{The Cost of the Capped Base-Surge Family}\label{sec:capcost}

\begin{figure}[htbp]
\centering\SingleSpaced
\begin{tikzpicture}[baseline]
\begin{axis}[width=.56\linewidth,height=.30\linewidth,title={(a) Regular position under a cap},title style={font=\small},xmin=-.6,xmax=18.6,ymin=-2.9,ymax=6.9,xtick={0,3,6,9,12,15,18},ytick={0,4},yticklabels={$\zl$,$\zu$},tick label style={font=\footnotesize},label style={font=\small},xlabel={Period},axis line style={black!55},tick style={black!55},axis on top,clip=true]
\path[fill=lsBand] (axis cs:-.6,0) rectangle (axis cs:18.6,4);
\draw[black!45] (axis cs:-.6,0)--(axis cs:18.6,0);
\draw[black!45] (axis cs:-.6,4)--(axis cs:18.6,4);
\addplot[black!80,thick,mark=*,mark size=1.3pt] coordinates {(0,2) (1,3) (2,4) (3,4) (4,2) (5,1) (6,0) (7,0) (8,0) (9,1) (10,3) (11,4) (12,4) (13,3) (14,3) (15,1) (16,0) (17,0) (18,1)};
\addplot[only marks,mark=o,mark size=1.7pt,lsOrng,thick] coordinates {(2,5) (12,6)};
\addplot[only marks,mark=o,mark size=1.7pt,lsTeal,thick] coordinates {(6,-1) (8,-2) (17,-1)};
\draw[-{Stealth[length=1.5mm]},lsOrng,thick] (axis cs:2,4.82)--(axis cs:2,4.2);
\draw[-{Stealth[length=1.5mm]},lsOrng,thick] (axis cs:12,5.82)--(axis cs:12,4.2);
\draw[-{Stealth[length=1.5mm]},lsTeal,thick] (axis cs:6,-.82)--(axis cs:6,-.2);
\draw[-{Stealth[length=1.5mm]},lsTeal,thick] (axis cs:8,-1.82)--(axis cs:8,-.2);
\draw[-{Stealth[length=1.5mm]},lsTeal,thick] (axis cs:17,-.82)--(axis cs:17,-.2);
\node[font=\footnotesize,anchor=west] at (axis cs:12.4,5.9) {Cut};
\node[font=\footnotesize,anchor=west] at (axis cs:8.4,-1.9) {Express order};
\end{axis}
\end{tikzpicture}\hfill
\begin{tikzpicture}[baseline]
\begin{axis}[width=.44\linewidth,height=.30\linewidth,title={(b) Stopping test},title style={font=\small},xmin=-4.4,xmax=4.4,ymin=-.3,ymax=4.4,xtick={-4,-2,0,2,4},ytick={0,1,2,3,4},tick label style={font=\footnotesize},label style={font=\small},xlabel={Starting value $y$},axis line style={black!55},tick style={black!55},axis on top,clip=true]
\path[fill=lsBand] (axis cs:-2,0)--(axis cs:-1,.25)--(axis cs:0,.65)--(axis cs:1,1.25)--(axis cs:2,2)--(axis cs:0,0)--cycle;
\addplot[black!70,thick,dashed,no marks] coordinates {(-4.4,0) (0,0) (4.4,4.4)};
\addplot[lsTeal,very thick,no marks] coordinates {(-4.4,0) (-2,0) (-1,.25) (0,.65) (1,1.25) (2,2) (4.4,4.4)};
\draw[black!45,densely dotted] (axis cs:-2,-.3)--(axis cs:-2,4.4);
\draw[black!45,densely dotted] (axis cs:2,-.3)--(axis cs:2,4.4);
\node[font=\footnotesize] at (axis cs:-3.2,3.7) {Shortage};
\node[font=\footnotesize] at (axis cs:0,3.7) {Continue};
\node[font=\footnotesize] at (axis cs:3.2,.75) {Surplus};
\node[font=\footnotesize,anchor=west] at (axis cs:-1.9,1.15) {$\phi(y)$};
\draw[black!60,thin] (axis cs:-.95,1.02)--(axis cs:-.3,.56);
\node[font=\footnotesize,anchor=west] at (axis cs:.55,.2) {$y^+$};
\end{axis}
\end{tikzpicture}
\par\vspace{2pt}
\caption{A Capped Base-Surge Policy and Its Stopping Test}\label{fig:band}
\par\vspace{4pt}
\begin{minipage}{.97\linewidth}
\SingleSpaced\footnotesize\emph{Notes.} Demand is uniform on $\{0,\ldots,4\}$, the cap is $r=2$, and the band has width four. In (a), the line is the regular position after ordering. An open circle is the position that an order of $r$ alone would give, an upward arrow is an express order, and a downward arrow is a cut. In (b), the solid curve is $\phi(y)=\E(y+Z)^+$ for the stationary deviation $Z$ of the regular position from its mean, which lies in $[-2,2]$, and the dashed curve is the value $y^+$ of stopping at once. The observer continues for $-2<y<2$, where the solid curve lies above the dashed curve.
\end{minipage}
\end{figure}
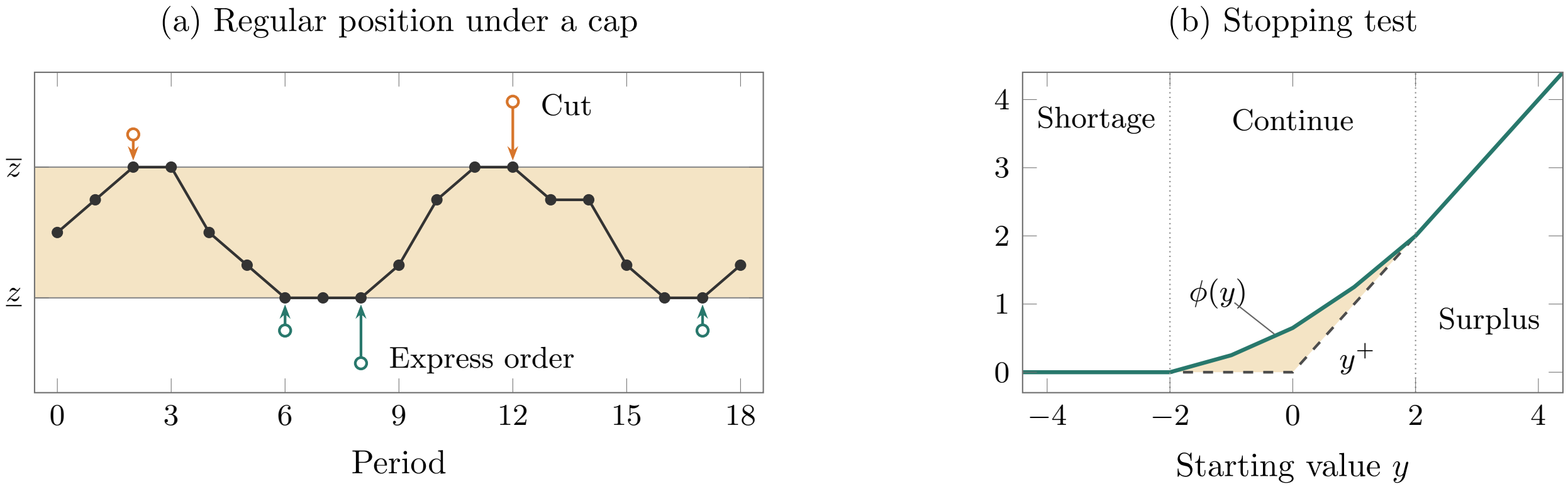

A capped base-surge policy with cap $r$ orders $r$ regular units in every period, with two adjustments, and we first bound the cost of these adjustments. The policy cuts the regular order when the regular position would otherwise exceed the upper level, and it places an express order when the position would otherwise remain below the lower level. Let $q_{\rm e}$ and $q_{\rm c}$ denote the mean express order and the mean cut per period. In the long run, the orders of a period replace the mean demand, so $r-q_{\rm c}+q_{\rm e}=\mu$. Write $a+Lr$ for the mean of the regular position after ordering and $Z_t$ for the deviation of this position from its mean. Apart from the two adjustments, the deviation changes by $r-D$ in each period, and the adjustments keep it within a band that contains zero, as in Figure~\ref{fig:band}(a). The express position is the regular position less the regular orders of the last $L$ periods. If no order were cut, these orders would sum to $Lr$, and the net inventory would be $a+Z_t-D_t^{(\ell)}$. Each unit cut is missing from this sum for $L$ periods, so it raises the net inventory by one unit in each of these periods, which adds at most $L$ to the holding cost. Each unit expedited costs $c$, so
\begin{equation}\label{eq:capcost}
 C(\pi_\CBS)\le c q_{\rm e}+L q_{\rm c}+\E g_p(a+Z_t-D_t^{(\ell)}).
\end{equation}

We now choose the band, a choice that leads to a stopping test whose largest payoff bounds the cost of the capped base-surge family from above. Since $g_p(x)=(1+p)x^+-px$ and $\E Z_t=0$, the inventory cost in \eqref{eq:capcost} equals $(1+p)\,\E(a-D_t^{(\ell)}+Z_t)^+-p(a-\ell\mu)$, so it depends on the distribution of the deviation only through the function $\E(y+Z_t)^+$ of $y$. A wider band reduces the express orders and the cuts but increases the variation of the deviation, and an optimal stopping problem describes this tradeoff exactly. Take positive numbers $q_{\rm e}$ and $q_{\rm c}$ for which the cap $r=\mu-q_{\rm e}+q_{\rm c}$ is nonnegative. An observer starts from a value $y$ and, in each period, either stops and collects the positive part of the current value, or pays $q_{\rm c}$, observes one more demand $D$, and adds $r-D$ to the value. Let $\phi(y)$ denote the largest expected payoff, as in Figure~\ref{fig:band}(b). If $\phi$ is finite, Appendix~\ref{app:cbs} constructs a band under which $\E(y+Z_t)^+=\phi(y)$ for every $y$ and under which the mean express order and the mean cut are at most $q_{\rm e}$ and $q_{\rm c}$, so \eqref{eq:capcost} holds with these numbers. The construction works because a cut at the upper level lowers the positive part by exactly the amount cut, as the payment $q_{\rm c}$ does on average, and an express order at the lower level, where the positive part is zero, leaves it unchanged. Minimizing the resulting bound over $a$, $q_{\rm e}$, and $q_{\rm c}$ is a convex problem, whose dual is the following stopping test. An observer sees $D^{(\ell)}$ and then independent demands $D_1,D_2,\ldots$, one at a time. At a bounded, possibly randomized stopping time $\tau$, the observer stops and decides between a surplus ($\chi=1$) and a shortage ($\chi=0$). We write $\av{\,\cdot\,}:=(1+p)\E[\,\cdot\,]$.

\begin{lemma}[{\sc The Stopping Test}]\label{stop}
Suppose $\mathcal P$ is the supremum of
\begin{equation}\label{eq:test}
 \Bigl\langle\chi\Bigl(\ell\mu-D^{(\ell)}+\sum_{i\le\tau}(\mu-D_i)\Bigr)\Bigr\rangle
 \quad\text{subject to}\quad
 \av\chi=p,\quad \av{\chi\tau}\le c,\quad \av{(1-\chi)\tau}\le L
\end{equation}
over all such tests $(\tau,\chi)$. Then, the cost of the capped base-surge family satisfies $C^\star_{\CBS}\le\mathcal P$.
\end{lemma}

In the test, the quantity in parentheses is the amount by which the demand of the $\ell+\tau$ periods that the observer has seen falls short of its mean, and the payoff counts this amount on the paths on which the observer decides on a surplus. The first constraint fixes the probability of a surplus at the newsvendor ratio $p/(1+p)$. The other two constraints, whose multipliers are $q_{\rm e}$ and $q_{\rm c}$ (Appendix~\ref{app:cbs}), limit the mean time that the observer spends on paths that end in a surplus and on paths that end in a shortage. Hence, the premium $c$ limits how long the observer waits before deciding on a surplus, and the lead-time gap $L$ limits how long the observer waits before deciding on a shortage. The next lemma bounds the smaller of $\mathcal P$ and the cost of regular-only replenishment.

\begin{lemma}[{\sc Cost Bounds for the Capped Base-Surge Family}]\label{lem:volume}
Suppose $\beta<p$, and let $B_\CBS:=\min\{C_\RO,\mathcal P\}$. Then, for every stationary counterpart,
\[
 B_\CBS\le(2-\beta/p)\,C_0,\qquad\text{and}\qquad
 B_\CBS\le\frac{11}{7}\,C_0\quad\text{if }\beta\le2\ \text{or}\ p\le2(1+\beta).
\]
\end{lemma}

The first bound holds for all costs with $\beta<p$ and yields the factor $2$ of Theorem~\ref{thm:single}(i), and the second bound, whose factor is below $\rme/(\rme-1)$, yields the conditions for the capped base-surge family in Theorem~\ref{thm:main}. We prove the first bound here, because its proof introduces two devices that Appendix~\ref{app:volume} uses again for the second bound: a comparison of the observer's partial sums with the counterpart's express position, and blocks of at most $L$ observed demands.

\proof{Proof of the first bound of Lemma~\ref{lem:volume}.} If $C_0=0$, then $B_\CBS\le C_\RO\le C_0$ by Section~\ref{sec:common}. Suppose $C_0>0$. Let $I:=J_t-D_t^{(\ell)}$ denote the counterpart's net inventory in period $t+L_E$, so that $\E I=\E I^+-\E I^-=\E J_t-\ell\mu$ and $\E g_p(I)=\E I^++p\,\E I^-$. For a test $(\tau,\chi)$ as in Lemma~\ref{stop}, let
\begin{equation}\label{eq:walk}
 S_i:=\E J_t-D^{(\ell)}+\sum_{j=1}^{i\wedge\tau}(\E q_t^R-D_j),\qquad i\ge0,
\end{equation}
denote the observer's partial sum after the first $i$ demands. The partial sums form a walk that starts at $\E J_t-D^{(\ell)}$, which is the counterpart's net inventory with the express position replaced by its mean. With each observed demand $D_j$, the walk moves by the mean regular order less the demand, $\E q_t^R-D_j$, and it stops at $\tau$, so that $S_i=S_\tau$ for every $i\ge\tau$. We call the number of demands observed so far the \emph{date}, so that the walk is at $S_i$ at the date $i$. The proof has four steps. We show that the expected positive part of the walk is at most $\E I^+$ after at most $L$ observed demands, express the payoff of a test through the walk \eqref{eq:walk}, divide the observed demands into blocks of at most $L$ demands, and add the gains of the blocks to bound the payoff of the test.

\hd{Step 1: Observing demands backward.}The counterpart's express position $J_t$ reflects the last $L$ demands, because they have been subtracted from it and only the express orders, which raise it, have responded to them. We show that, from every starting value, the expected positive part of a sum over at most $L$ of these demands, such as the observer's, is no larger than that of the deviation of $J_t$ from its mean. To make this precise, let the observer see these demands backward from period $t$, so that the $i$th observed demand is $D_{t-i}$, let $\sigma\le L$ be a stopping time of this backward sequence, possibly randomized, and let $X:=\sum_{i=1}^{\sigma}(\E q_t^R-D_{t-i})$. We show that, for every real number $y$,
\begin{equation}\label{eq:reverse}
 \E(y+X)^+\le\E(y+J_t-\E J_t)^+ .
\end{equation}
On a path that stops after $j\le L$ demands, the first identity in \eqref{eq:balance} over the last $j$ periods gives
\[
 J_t=J_{t-j}+\sum_{i=t-j+1}^{t}(q_i^E+q_{i-L}^R)-\sum_{i=1}^{j}D_{t-i}
 \ge J_{t-j}+\sum_{i=t-j+1}^{t}q_{i-L}^R-\sum_{i=1}^{j}D_{t-i},
\]
where the inequality drops the nonnegative express orders. The position $J_{t-j}$ and the regular orders $q_{t-j+1-L}^R,\ldots,q_{t-L}^R$ were fixed before the demand $D_{t-j}$ was realized, because $j\le L$. By Lemma~\ref{lem:stationary}, they are, therefore, independent of the $j$ observed demands, and their means are $\E J_t$ and $\E q_t^R$ per order by stationarity. The decision to stop after $j$ demands depends only on these demands and on a randomization that is independent of the counterpart. Given the observed demands and the decision to stop, the conditional mean of the right side of the display, less $\E J_t$, is, therefore, $j\,\E q_t^R-\sum_{i=1}^jD_{t-i}=X$. Thus, $\E[J_t-\E J_t\mid\text{observed demands}]\ge X$, and \eqref{eq:reverse} follows by the conditional Jensen inequality, because the positive part is a nondecreasing convex function. The same argument applies if the observer interleaves independent simulated demands with the real ones, provided that only the increments of the real demands enter $X$ and the observer sees at most $L$ real demands.

We use \eqref{eq:reverse} in the following form. Suppose a stopping rule observes at most $L$ real demands, possibly interleaved with independent simulated demands, and $X$ is the sum of the increments $\E q_t^R-D_j$ of the real demands. We show that
\begin{equation}\label{eq:revM}
 \E(\E J_t-D^{(\ell)}+X)^+\le\E I^+\qquad\text{and}\qquad\E(\E I+X)^+\le\E I^+ .
\end{equation}
For the first inequality, the rule may also use $D^{(\ell)}$. Identify $D^{(\ell)}$ with $D_t^{(\ell)}$, which is independent of $J_t$ and of the demands before period $t$, condition on $D_t^{(\ell)}$, and use \eqref{eq:reverse} at $y=\E J_t-D_t^{(\ell)}$. The right side of \eqref{eq:reverse} is then $\E[(J_t-D_t^{(\ell)})^+\mid D_t^{(\ell)}]$, whose mean is $\E I^+$. For the second inequality, use \eqref{eq:reverse} at $y=\E I=\E J_t-\ell\mu$, which gives $\E(\E I+X)^+\le\E(J_t-\ell\mu)^+$, and $\E(J_t-\ell\mu)^+\le\E(J_t-D_t^{(\ell)})^+=\E I^+$ by the Jensen inequality, because $D_t^{(\ell)}$ is independent of $J_t$ and has mean $\ell\mu$. In this second form, the rule may use any information independent of the counterpart, such as a test's history.

\hd{Step 2: The payoff of a test.}By \eqref{eq:walk}, the quantity in parentheses in \eqref{eq:test} equals $S_\tau-\E I+\tau\,\E q_t^E$, because $\mu-\E q_t^R=\E q_t^E$. Since $\av\chi=p$ and $\av{\chi\tau}\le c$, the payoff of a test, therefore, satisfies
\begin{equation}\label{eq:testgain}
 \av{\chi S_\tau}-p\,\E I+\E q_t^E\av{\chi\tau}
 \le\av{\chi S_\tau}-p\,\E I+c\,\E q_t^E=C_0+\av{\chi S_\tau}-(1+p)\,\E I^+ ,
\end{equation}
where the equality holds because $g_p(x)=(1+p)x^+-px$ gives $C_0=(1+p)\,\E I^+-p\,\E I+c\,\E q_t^E$. For $i\le L$, the rule that stops at $i\wedge\tau$ observes at most $L$ demands, so the first inequality in \eqref{eq:revM} gives
\begin{equation}\label{eq:slackpos}
 \av{\chi S_i}\le\av{S_i^+}\le(1+p)\,\E I^+,\qquad 0\le i\le L .
\end{equation}
In particular, a test that stops within $L$ demands has $S_\tau=S_L$, so its payoff is at most $C_0$ by \eqref{eq:testgain}.

\hd{Step 3: Counting blocks.}To apply \eqref{eq:revM} to a test that runs beyond $L$ demands, we divide its observed demands into blocks of at most $L$ demands. Draw an offset $U$ uniformly from $\{0,\ldots,L-1\}$, independently of the test, set aside the first $U$ demands, and start a block at each of the dates $U,U+L,U+2L,\ldots$ that precede $\tau$. The block that starts at the date $U+iL$ consists of the demands $U+iL+1,\ldots,\min\{U+(i+1)L,\tau\}$. Let $N_U$ count all the blocks started, including an incomplete last one. Across the $L$ offsets, each date $0,\ldots,\tau-1$ starts exactly one block, and exactly $\min\{\tau,L\}$ offsets start at least one block. Thus, on every path of the test,
\begin{equation}\label{eq:blocks}
 \E[N_U\mid\text{test path}]=\tau/L,\qquad
 \Prb(N_U>0\mid\text{test path})=\min\{\tau,L\}/L .
\end{equation}
Multiplying the first identity by $\chi$ or $1-\chi$, averaging, and using the two time constraints gives
\begin{equation}\label{eq:blockcount}
 \av{\chi N_U}=\av{\chi\tau}/L\le\beta,\qquad\av{(1-\chi)N_U}=\av{(1-\chi)\tau}/L\le1 .
\end{equation}
Without a random offset, a test that stops after one demand would use a whole block.

\hd{Step 4: The gains of the blocks.}Let $X_i$ denote the increment of the walk \eqref{eq:walk} during block $i$, counting only demands through $\tau$, and write $\E_i$ for the conditional expectation given $U$ and the history of the test at the start of block $i$. Given this history, block $i$ contains at most $L$ new demands, and its length is a stopping time of these demands, so the second inequality in \eqref{eq:revM} gives $\E_i(\E I+X_i)^+\le\E I^+$. Since $\E I=\E I^+-\E I^-$ and $\chi(\E I+X_i)\le(\E I+X_i)^+$, we obtain
\begin{equation}\label{eq:blockgain}
 \E_i[\chi(X_i-\E I^-)]=\E_i[\chi(\E I+X_i)]-\E I^+\,\E_i\chi\le\E I^+\,\E_i(1-\chi).
\end{equation}
Thus, after a deduction of the mean backlog $\E I^-$ for each block of a surplus path, only the probability of a shortage appears on the right side. Whether block $i$ starts is known from the history at its start, so summing \eqref{eq:blockgain} over the blocks and using \eqref{eq:blockcount} gives
\begin{equation}\label{eq:gainsum}
 \Bigl\langle\chi\sum_{i=1}^{N_U}X_i\Bigr\rangle\le\E I^-\av{\chi N_U}+\E I^+\av{(1-\chi)N_U}\le\beta\,\E I^-+\E I^+ .
\end{equation}
The blocks move the walk from $S_U$ to $S_\tau$, that is, $S_\tau=S_U+\sum_{i=1}^{N_U}X_i$, where $N_U=0$ and $S_U=S_\tau$ on the paths with $\tau\le U$. Substituting this identity into \eqref{eq:testgain} and using \eqref{eq:gainsum} and $\av{\chi S_U}\le(1+p)\,\E I^+$, which holds by \eqref{eq:slackpos} because $U<L$, bounds the payoff of every test by $C_0+\E I^++\beta\,\E I^-\le C_0+\E g_p(I)=2C_0-\beta\,\E u_t$, where the inequality uses $\beta<p$ and the equality uses $\E g_p(I)=C_0-\beta\,\E u_t$. Taking the supremum over tests gives $\mathcal P\le2C_0-\beta\,\E u_t$, and \eqref{ro} at $\eta=p$ gives $C_\RO=\mathcal L(p)\le C_0+(p-\beta)\,\E u_t$. Hence, $B_\CBS\le\min\{2C_0-\beta\,\E u_t,\,C_0+(p-\beta)\,\E u_t\}\le(2-\beta/p)\,C_0$, where the last inequality holds because the first term of the minimum decreases in $\E u_t$, the second increases, and the two are equal at $\E u_t=C_0/p$, which proves the first bound of the lemma.\Halmos
\endproof

The proof above bounds the gain of each block separately, as if the observer could decide on a surplus for one block and a shortage for the next. The observer, however, makes a single decision for the entire path, and the proofs of the second bound of Lemma~\ref{lem:volume} in Appendix~\ref{app:volume} and of the joint guarantee at higher premiums in Appendix~\ref{app:price} both rely on this restriction.

\subsection{The Cost of the Dual-Index Family}\label{sec:second}

We first compare the regular orders of a dual-index policy with those of other sequences under the same spread $\Delta$. Write $q_{\le t}^R:=\sum_{j=1}^tq_j^R$ for the cumulative regular orders of the policy, with $q_{\le j}^R:=0$ for $j\le0$. We say that a sequence of regular orders \emph{respects the spread} if each order is at most the preceding demand and any $L$ consecutive orders sum to at most $\Delta$. The cumulative orders of every such sequence through period $t$ are at most its cumulative orders through period $t-1$ plus $D_{t-1}$, and at most its cumulative orders through period $t-L$ plus $\Delta$. By \eqref{eq:di-orders}, the dual-index policy attains the smaller of these two bounds,
\begin{equation}\label{list}
 q_{\le t}^R=\min\{q_{\le t-1}^R+D_{t-1},\,q_{\le t-L}^R+\Delta\}.
\end{equation}
Both bounds are nondecreasing in the earlier cumulative orders, so, by induction over periods, the dual-index policy has the largest cumulative regular orders in every period among all sequences that respect the spread, even among those chosen with knowledge of future demands. Appendix~\ref{app:di} uses this property to bound the regular orders of the dual-index policy from below by a sequence whose distribution is known. This sequence comes from a list of $L$ demands conditioned on their sum being at most the spread, which is the source of the conditional mean in the bound \eqref{eq:J}.

We next choose both levels of the dual-index policy with one price. For $\beta<p$, we take the two levels from the pooled relaxation at a price $\eta\in(0,p)$, that is, the levels $z_E(\eta)$ and $z_R(\eta)$ in \eqref{eq:zE} and \eqref{eq:zR}. Since $\tilde D_\eta\ge z_E(\eta)$, we have $z_R(\eta)\ge z_E(\eta)$, so the two levels define a dual-index policy. We call $\eta$ the \emph{trial price}, because it only selects the levels, and the policy still pays the premium $c$ for each express unit. A higher trial price raises the cost $\mathcal L(\eta)$ of the relaxation, but it leads to levels under which the policy orders less from the express supplier. We balance the two effects by minimizing the ratio of $\mathcal L(\eta)$ to a weight $G_p(\eta)$, which we define as the solution of
\begin{equation}\label{eq:weightode}
 \Bigl(1+\frac{1+\beta}\eta\Bigr)G_p(\eta)-(1+\eta)\,G_p'(\eta)=1,\qquad G_p(p)=1 .
\end{equation}
We choose this differential equation so that, at a minimizing price, the bound on the policy's cost in the proof of the next lemma reduces to the smallest ratio, and the boundary condition makes the ratio at $\eta=p$ equal to the cost of regular-only replenishment. The solution is
\begin{equation}\label{eq:weight}
 G_p(\eta)=\frac \eta\beta\left[1-A_p\left(\frac \eta{1+\eta}\right)^\beta\right],
 \qquad\text{where}\quad A_p:=\left(1-\frac\beta p\right)\left(1+\frac1p\right)^\beta ,
\end{equation}
as substitution confirms.\footnote{Both $[1+(1+\beta)/\eta]G_p(\eta)$ and $(1+\eta)G_p'(\eta)$ contain the term $-A_p(1+\beta+\eta)[\eta/(1+\eta)]^\beta/\beta$, and their other terms, $(1+\beta+\eta)/\beta$ and $(1+\eta)/\beta$, differ by one. At $\eta=p$, the brackets in \eqref{eq:weight} equal $\beta/p$.} Here, $0<A_p<1$, because $\log A_p<-\beta/p+\beta/p=0$, so $G_p(\eta)>0$.

\begin{lemma}[{\sc One Price for Both Levels}]\label{lem:curve}
Suppose $\beta<p$. Then,
\begin{equation}\label{eq:volumeDI}
 C^\star_\DI\le B_\DI:=\min_{\beta\le \eta\le p}\frac{\mathcal L(\eta)}{G_p(\eta)} .
\end{equation}
At every minimizing price $\eta<p$, the dual-index policy with the levels \eqref{eq:zE} and \eqref{eq:zR} costs at most $B_\DI$. If the price $p$ minimizes the ratio, then $B_\DI=C_\RO$, the lowest cost of regular-only replenishment.
\end{lemma}

\proof{Proof of Lemma~\ref{lem:curve}.} Fix a price $\eta$ with $\beta\le \eta<p$, and write $z_E$ and $z_R$ for the two levels $z_E(\eta)$ and $z_R(\eta)$, so that $\Prb(\tilde D_\eta\le z_R)\ge \eta/(1+\eta)>0$ by \eqref{eq:zR}. The proof has three steps. We bound the express volume of the dual-index policy with these levels, bound its cost through the pooled cost and the pooled quantity, and then choose the price $\eta$ that minimizes the ratio in \eqref{eq:volumeDI} over $[\beta,p]$.

\hd{Step 1: The express volume.}We show that the long-run average of the mean express volume $\E u_t$ is at most $\mathcal L(\eta)/\eta$. By \eqref{eq:di-quantity} in Appendix~\ref{app:pool}, this average is at most the difference $\E \tilde D_\eta-\E(\tilde D_\eta\mid \tilde D_\eta\le z_R)$. The conditional mean equals $z_R-\E(z_R-\tilde D_\eta)^+/\Prb(\tilde D_\eta\le z_R)$, which is at least $z_R-(1+1/\eta)\,\E(z_R-\tilde D_\eta)^+$, because $\Prb(\tilde D_\eta\le z_R)\ge \eta/(1+\eta)$. Hence, $\eta$ times this difference is at most
\[
 \eta(\E \tilde D_\eta-z_R)+(1+\eta)\,\E(z_R-\tilde D_\eta)^+=z_R-\E \tilde D_\eta+(1+\eta)\,\E(\tilde D_\eta-z_R)^+\le\mathcal L(\eta),
\]
where the equality uses $(z_R-x)^+=z_R-x+(x-z_R)^+$, and the inequality holds by \eqref{eq:lower}, because $\E \tilde D_\eta\ge(L+\ell)\mu$, as the condition $D^{(\ell)}>z_E$ cannot lower the mean demand.

\hd{Step 2: The policy cost.}For $t>L$, let $q_t^\star:=(D_t^{(L)}+z_E-z_R)^+$ denote the pooled quantity for the gap demand $D_t^{(L)}$, whose mean $\E q_t^\star$ does not depend on $t$. We call the level $z_R$ together with these quantities the pooled plan. By \eqref{eq:di-volume}, the dual-index policy buys the express volume $u_t=D_t^{(L)}+z_E-z_R+O_t\ge q_t^\star$. Under both the policy and the pooled plan, the net inventory equals $z_R-D_t^{(L)}-D_t^{(\ell)}$ plus the express quantity, and each additional express unit raises the inventory cost by at most one, because the upper slope of $g_p$ is one. Hence, the mean inventory cost of the policy plus $\beta\,\E u_t$ exceeds the mean inventory cost of the pooled plan plus $\eta\,\E q_t^\star$ by at most $\E(u_t-q_t^\star)+\beta\,\E u_t-\eta\,\E q_t^\star=(1+\beta)\,\E u_t-(1+\eta)\,\E q_t^\star$. The pooled plan costs $\mathcal L(\eta)$ at the price $\eta$, by Steps 2 and 3 of the proof of Proposition~\ref{prop:pool}. Averaging over $t$, relating $\beta u_t$ to the express cost as in the proof of Proposition~\ref{prop:bounds}, and using the bound of Step 1 on the average of $\E u_t$ gives
\begin{equation}\label{eq:credit}
 C(\pi_\DI(z_E,z_R))\le\Bigl(1+\frac{1+\beta}\eta\Bigr)\mathcal L(\eta)-(1+\eta)\,\E q_t^\star .
\end{equation}

\hd{Step 3: The price.}The pooled cost $\mathcal L(\eta)$ is the infimum of the costs of fixed pooled plans, which are affine in $\eta$, so $\mathcal L$ is concave, and, since $\mathcal L$ is finite on $(0,\infty)$, it is continuous there. Since $G_p$ is continuous and positive on $[\beta,p]$, the ratio in \eqref{eq:volumeDI} attains its minimum. At $\eta=p$, the ratio equals $C_\RO$, since $\mathcal L(p)=C_\RO$ and $G_p(p)=1$, and $C^\star_\DI\le C_\RO$, which proves the lemma if $p$ minimizes the ratio. At a minimizing price $\eta<p$, keep the pooled plan fixed and raise the price to $\eta'\in(\eta,p]$. This adds $(\eta'-\eta)\,\E q_t^\star$ to the cost of that plan, so $B_\DI G_p(\eta')\le\mathcal L(\eta')\le\mathcal L(\eta)+(\eta'-\eta)\,\E q_t^\star=B_\DI G_p(\eta)+(\eta'-\eta)\,\E q_t^\star$, where the first inequality holds because $B_\DI$ is the minimum of the ratio, and the equality because $\eta$ attains it. Subtracting $B_\DI G_p(\eta)$, dividing by $\eta'-\eta$, and letting $\eta'$ decrease to $\eta$ gives $\E q_t^\star\ge B_\DI G_p'(\eta)$, even at a tie in either quantile. By \eqref{eq:credit} and $\mathcal L(\eta)=B_\DI G_p(\eta)$,
\[
 C(\pi_\DI(z_E,z_R))\le B_\DI\Bigl[\Bigl(1+\frac{1+\beta}\eta\Bigr)G_p(\eta)-(1+\eta)\,G_p'(\eta)\Bigr]=B_\DI ,
\]
where the equality is the identity \eqref{eq:weightode} that defines $G_p$. This proves the lemma.\Halmos
\endproof

\subsection{Completing the Proof and Selecting Parameters}\label{sec:selection}

We now combine the bounds for the two families. By Lemma~\ref{lem:curve} and \eqref{ro},
\begin{equation}\label{eq:envelope}
 \frac{B_\DI}{C_0}\le\min_{\beta\le \eta\le p}\frac{1+(\eta-\beta)\,\E u_t/C_0}{G_p(\eta)} .
\end{equation}
For every $\eta\ge\beta$, the ratio in \eqref{eq:envelope} is nondecreasing in the express share $\beta\,\E u_t/C_0$, so the bound on the dual-index family is strongest when this share is small. At $\eta=\beta$, the numerator of the ratio is one at every share, so $B_\DI\le C_0/G_p(\beta)$ whatever the counterpart's express purchases. Since $A_p<1$, $G_p(\beta)>1-(1+1/\beta)^{-\beta}$, which gives the bound on the dual-index family in Theorem~\ref{thm:single}(i). This family alone achieves the factor $\rme/(\rme-1)$ whenever $G_p(\beta)\ge1-1/\rme$, and Appendix~\ref{app:original} shows that this inequality holds if $p\le\beta\sqrt{1+\beta}$, which is the condition for the dual-index family in Theorem~\ref{thm:main}. As the ratio $p/\beta$ grows, however, $G_p(\beta)$ decreases to $1-(1+1/\beta)^{-\beta}<1-1/\rme$, so the trial price $\beta$ alone is not enough, and we distinguish two cases. If the minimum in \eqref{eq:envelope} is at most $\rme/(\rme-1)$, the dual-index family achieves this factor at a trial price above $\beta$. If the minimum exceeds $\rme/(\rme-1)$, which happens only if the express share is large, \eqref{eq:envelope} does not give this factor for the dual-index family. The next lemma shows that the capped base-surge family then achieves the factor instead.

\begin{lemma}[{\sc A Large Express Share}]\label{lem:joint}
If $2<\beta<p$, $C_0>0$, and the minimum in \eqref{eq:envelope} exceeds $\rme/(\rme-1)$, then the bound on the capped base-surge family satisfies $B_\CBS\le[\rme/(\rme-1)]C_0$.
\end{lemma}

Appendix~\ref{app:price} proves the lemma by contradiction. Suppose that $B_\CBS$ exceeded $[\rme/(\rme-1)]C_0$ as well. By the condition of the lemma, the ratio in \eqref{eq:envelope} exceeds $\rme/(\rme-1)$ at every trial price. We use this inequality at the price $\eta=(\rme-1)(1+\beta)(1-\beta\,\E u_t/C_0)$, at which it is most restrictive, to bound the counterpart's express volume from below. A test with a payoff above $[\rme/(\rme-1)]C_0$ would then have to run through more consecutive blocks than the two time constraints in \eqref{eq:test} allow.

\proof{Proof of Theorem~\ref{thm:main}.} Take the stationary counterpart of any policy with finite cost. If $\beta\ge p$ or $C_0=0$, then $C_\RO\le C_0$ by Section~\ref{sec:common}, and both families cost at most $C_\RO$. Otherwise, Lemmas~\ref{stop} and~\ref{lem:volume} give $C^\star_\CBS\le B_\CBS\le(11/7)C_0$ if $\beta\le2$ or $p\le2(1+\beta)$, and Lemma~\ref{lem:curve} and \eqref{eq:envelope} give $C^\star_\DI\le B_\DI\le C_0/G_p(\beta)\le[\rme/(\rme-1)]C_0$ if $p\le\beta\sqrt{1+\beta}$, because $G_p(\beta)\ge1-1/\rme$ in this case. Jointly, $B_\CBS\le(11/7)C_0<[\rme/(\rme-1)]C_0$ if $\beta\le2$. If $\beta>2$, then $B_\DI\le[\rme/(\rme-1)]C_0$ by \eqref{eq:envelope} if the minimum in \eqref{eq:envelope} is at most $\rme/(\rme-1)$, and $B_\CBS\le[\rme/(\rme-1)]C_0$ by Lemma~\ref{lem:joint} otherwise. Hence,
\begin{equation}\label{eq:choice}
 \min\{C^\star_\CBS,C^\star_\DI\}\le\min\{B_\CBS,B_\DI\}\le\frac{\rme}{\rme-1}\,C_0 .
\end{equation}
Since $C_0$ is at most the policy's cost by Lemma~\ref{lem:stationary}, taking the infimum over policies proves the three bounds, and, if $p\le\beta$, it gives $C_\RO\le\OPT$, so a regular-only base-stock policy is optimal.\Halmos
\endproof

The proof also shows how to choose a policy and its parameters. The bounds $B_\CBS$ and $B_\DI$ do not involve the counterpart, so the firm computes both without estimating the express share and uses the family with the smaller bound, which is at most $[\rme/(\rme-1)]\OPT$ by \eqref{eq:choice}. For $B_\DI$, the firm minimizes the ratio in \eqref{eq:volumeDI} and uses the levels \eqref{eq:zE} and \eqref{eq:zR} at a minimizing price below $p$, or regular-only replenishment if $p$ minimizes it. For $B_\CBS$, the firm uses regular-only replenishment if $C_\RO\le\mathcal P$. Otherwise, for every $\varepsilon>0$, Appendix~\ref{app:cbs} gives a capped base-surge policy $\pi$ with $C(\pi)\le\mathcal P+\varepsilon$, so the cost of this policy exceeds the bound $B_\CBS$ by at most $\varepsilon$.

\section{Numerical Study}\label{sec:numerics}

The numerical study uses 139 instances with known demand distributions. We ask how close to optimal the quantile heuristic policies of Section~\ref{sec:simple} are, how close the best policies found by a search within each family are, and how much more the firm pays if it uses the expediting cost ratio alone, and not the demand distribution, to choose between the two policies found.

\subsection{Settings and Comparisons}\label{sec:calibrated}

\citet{AllonVanMieghem2010} describe the sourcing decision of a U.S.\ manufacturer of wireless transmission components that had an offshore assembly plant in China and a nearshore assembly plant in Mexico. Because of ocean transportation, an order from China took $5$ to $10$ times as long as an order from Mexico, and the authors treat a transportation lead time from Mexico of up to about a week as the practical case. For two representative products, they report costs of \$910 from Mexico and \$606 from China, and of \$445 and \$344. In their study, the annual holding cost is about $60\%$ of the Chinese unit cost, the backlog cost is set to $50$ times the holding cost, and the coefficient of variation of monthly demand ranges from $0.05$ to $1.25$ across products.

We calibrate our model to these data. The regular supplier is the plant in China, the express supplier is the plant in Mexico, and the express premium $c$ is the difference between the two reported costs, which we interpret as costs per unit. With the reported holding cost, the premium equals the cost of holding a unit for $43.5$ weeks for the first product and for $25.4$ weeks for the second. As in their study, we set the backlog cost to $50$ times the holding cost, so that $p=50$. We use two configurations consistent with the reported range of delivery times. In the weekly configuration, a period is one week, and the lead times are one week from Mexico and five weeks from China, so $(L_E,L_R)=(1,5)$, and $\beta=10.9$ and $\beta=6.4$ for the two products. In the biweekly configuration, a period is two weeks, an order from Mexico arrives within its period, and the lead time from China is eight weeks, so $(L_E,L_R)=(0,4)$, and $\beta=5.4$ and $\beta=3.2$.

The third configuration takes the parameters of the classroom game that the same authors built on this case \citep{AllonVanMieghem2010b}. As Appendix~\ref{app:computation} derives, $(L_E,L_R)=(1,4)$, $\beta=4.8$, and $p\approx286$, and demand is gamma with mean $10$ and standard deviation $15$.

The comparisons below include a dynamic program, whose state space grows with the size of the demands, so we measure quantities in lots and let weekly demand average about four lots. In the weekly configuration, we use a Poisson distribution with mean $4$ truncated at $12$, a geometric distribution on the nonnegative integers with mean $4$ truncated at $30$, and an intermittent demand of $32$ with probability $1/8$ and zero otherwise. With $52/12$ weeks per month, the coefficients of variation of monthly demand are $0.24$, $0.53$, and $1.27$, so the three distributions span most of the reported range. Appendix~\ref{app:computation} gives the corresponding distributions for the biweekly configuration and for the game. The two products, the two configurations, and the three distributions give twelve instances, and the game gives a thirteenth. We call these thirteen instances the calibrated instances.

We add two sets of instances from outside this case, a published test bed and a parameter grid. The first set consists of six instances of \citet{GijsbrechtsEtAl2022}, following \citet{VeeraraghavanSchellerWolf2008}, in which demand is uniform on $\{0,1,2,3,4\}$, $L_E=0$, $L_R\in\{2,3,4\}$, $p=99$, and $c\in\{1,2\}$. The second set is a grid that combines two demand distributions, three lead-time pairs $(0,2)$, $(0,4)$, and $(2,6)$, three backlog costs $4$, $9$, and $19$, and eight values of $\beta$ that double from $1/8$ to $16$. Demand is either Poisson with mean four conditioned to be at most twelve, or sixteen with probability $1/4$ and zero otherwise. We retain the 120 combinations with $\beta<p$, because a regular-only base-stock policy is optimal in the others (Theorem~\ref{thm:main}), for 139 instances in total.

On each instance, we compute and compare three sets of numbers. The first set uses only the distributions of sums of independent demands, as in Section~\ref{sec:inputs}. We compute the lower bound $\mathcal L$, and we minimize the cost $\overline C_\CBS(r)$ of the capped base-surge quantile heuristic policy over integer caps up to the largest demand and the bound $\overline C_\DI(z)$ on the cost of the dual-index quantile heuristic policy over the support of $\tilde D_\beta$. Write $\overline C_\CBS^{\,\min}$ and $\overline C_\DI^{\,\min}$ for the two minima. Since $\mathcal L\le\OPT$, the policy with the smaller minimum costs at most $\min\{\overline C_\CBS^{\,\min},\overline C_\DI^{\,\min}\}/\mathcal L$ times the optimal cost. These calculations require no simulation, no record of the orders in transit, and no dynamic programming.

The second set comes from a search within each family, over the cap and the two levels for the capped base-surge family and over both levels for the dual-index family. We compute the cost of each candidate policy from the stationary distribution of a finite Markov chain. We write $\widehat C_\CBS$ and $\widehat C_\DI$ for the lowest costs found by these searches and $\widehat C$ for the smaller of the two. Since the search over the capped base-surge family uses a finite grid, the ranking of the two policies found need not coincide with that of the family infima. The third calculation gives a reference value $C_{\rm DP}$ for the optimal cost by relative value iteration on a bounded state space (Appendix~\ref{app:computation}). We use $C_{\rm DP}$ as a numerical benchmark and $\mathcal L$ as the proven lower bound on the optimal cost.

\subsection{Sufficiency of the Quantile Heuristic Policies}\label{sec:sufficiency}

We first ask what the firm learns from its costs and lead times alone. The cost conditions of Theorem~\ref{thm:main} name a family that achieves the factor of the theorem in 120 of the 139 instances: only the capped base-surge family in 102, only the dual-index family in six, and both in twelve. The conditions name no family in the other 19, which include all thirteen calibrated instances.

\begin{table}[htbp]
\centering
\caption{Cost Bounds and Computed Gaps}\label{tab:numerics}
\fontsize{9}{13}\selectfont
\setlength{\tabcolsep}{4pt}
\begin{tabular}{@{}lrrrrrrr@{}}
\toprule
& &\multicolumn{4}{c}{Largest upper bound divided by $\mathcal L$}&\multicolumn{2}{c}{Gap to $C_{\rm DP}$ (\%)}\\
\cmidrule(lr){3-6}\cmidrule(lr){7-8}
Setting & Cases & $\overline C_\CBS^{\,\min}$ & $\overline C_\DI^{\,\min}$ & Smaller & $\widehat C$ & Mean & Largest\\
\midrule
Calibration &13&1.247&1.343&1.213&1.151&0.93&3.87\\
Test bed &6&1.465&1.390&1.390&1.180&0.97&1.99\\
Grid &120&1.266&1.484&1.222&1.190&0.50&3.18\\
\midrule
All &139&1.465&1.484&1.390&1.190&0.56&3.87\\
\bottomrule
\end{tabular}
\par\vspace{6pt}
\begin{minipage}{.97\linewidth}
\SingleSpaced\footnotesize\emph{Notes.} The four middle columns report maxima of the ratios of individual instances, rounded upward to three decimal places. The column headed Smaller takes the smaller bound on each instance before taking the maximum. The last two columns give the mean and the largest value of $100(\widehat C/C_{\rm DP}-1)$ across instances. Calculations use floating-point arithmetic.
\end{minipage}
\end{table}

In all 139 instances, each quantile heuristic policy alone costs at most $\rme/(\rme-1)$ times the pooled lower bound $\mathcal L$, and hence at most $1.582$ times the optimal cost (Table~\ref{tab:numerics}). The largest ratios to $\mathcal L$ are $1.465$ for the capped base-surge heuristic policy and $1.484$ for the bound on the dual-index heuristic policy. Taking the smaller bound on each instance lowers the largest ratio to $1.390$. Across the 139 instances, the lower of the two costs found by the searches, $\widehat C$, is at most $1.190$ times $\mathcal L$. Its gap to the dynamic programming benchmark $C_{\rm DP}$ averages $0.56\%$ and reaches $3.87\%$.

The calibrated instances illustrate why the smaller quantile bound is a poor guide to which policy will cost less after a parameter search. In twelve of the thirteen instances, $\overline C_\CBS^{\,\min}<\overline C_\DI^{\,\min}$, yet in all thirteen, $\widehat C_\DI$ is $0.2\%$ to $7.2\%$ below $\widehat C_\CBS$. The first quantile calculation gives the cost of a capped base-surge policy, whereas the second gives an upper bound on the cost of a dual-index policy. The firm uses these bounds to decide whether a policy is close enough to optimal to stop searching. To rank two candidate policies, it compares their costs directly.

The same numbers bound the value of access to the express supplier, by Corollary~\ref{cor:fee}. In the calibrated instances, the lowest cost found is $0.2\%$ to $4.6\%$ below the regular-only cost in the weekly configuration and $5.3\%$ to $16.0\%$ below it in the others, whose expediting cost ratios are lower. For the first product in the weekly configuration, geometric demand gives $C_\RO=32.100$, $\widehat C_\DI=31.409$, and $\mathcal L=30.542$ in holding-cost units per week, so the break-even fee is between $0.69$ and $1.56$ per week. With intermittent demand, the three costs are $77.117$, $76.945$, and $76.793$, so the break-even fee is at most $0.33$, although demand is more variable and the inventory cost is higher. At a weekly fee of $0.50$ in the same units, which lies between $0.33$ and $0.69$, the firm should, therefore, buy express access under geometric demand and decline it under intermittent demand.

\subsection{The Cost of Choosing a Family by the Expediting Cost Ratio}

Suppose the firm chooses the capped base-surge family if $\beta$ is at most a cutoff and the dual-index family otherwise. A cutoff of $2$ is natural because Theorem~\ref{thm:main} guarantees a factor of $11/7$ for the capped base-surge family whenever $\beta\le2$. We measure the cost of this rule by comparing the policy found in the selected family with the less costly of the two policies found. On the 120 grid instances, the capped base-surge policy costs less in 28 instances and the dual-index policy in 48, with 44 ties at the reported precision. The cutoff of $2$ selects the costlier policy in 36 instances, with a largest observed cost increase of $10.8\%$. At a cutoff of $1/2$, the corresponding figures are eight instances and $4.4\%$. An expanded search over the cap and the two levels lowers the cost of the capped base-surge policy in 28 instances and leaves every ranking and tie unchanged. The maximum cost increases for the two cutoffs fall to $10.7\%$ and $4.3\%$, respectively (Appendix~\ref{app:searches}).

Even at the same costs and lead times, changing the demand distribution reverses the ranking of the two policies found. At $\beta=1/2$, the grid has nine instances for each demand distribution, one for each pair of lead times and each backlog cost. The capped base-surge policy costs less in seven of the nine instances with Poisson demand but in only one with intermittent demand. In the other eight intermittent instances, the dual-index policy costs less in three and the two policies tie in five. For example, at $p=4$ and $(L_E,L_R)=(0,4)$, the searches over the capped base-surge and dual-index families give costs of $5.061$ and $5.145$, respectively, under Poisson demand but $18.275$ and $17.714$ under intermittent demand, so the ranking of the two policies reverses.

\FloatBarrier

\section{Concluding Remarks}\label{sec:conclusion}

We show that the infimum cost over the capped base-surge and dual-index families is at most $\rme/(\rme-1)\approx1.582$ times the optimal cost over all nonanticipative policies, for every pair of deterministic lead times, all positive costs, and every nonnegative i.i.d.\ demand with finite positive mean. The two families differ in what they record about the past. A dual-index policy tracks the regular orders in transit, whereas a capped base-surge policy tracks only the regular position and lets this position vary between two levels. The capped base-surge family alone has a tight factor of $2$, and the dual-index family alone has no performance guarantee of a constant factor. In our numerical study, changing only the demand distribution can reverse the ranking of the best policies found.

A firm that knows the distribution of lead-time demand can compute a lower bound on the optimal cost, which helps with two decisions. First, if the cost of a policy is close to the lower bound, the firm need not search for a better policy, because no policy costs less than this bound. Second, the lower bound limits the fee that the firm should pay for access to the express supplier. Without access, the firm orders only from the regular supplier, and, with access, its cost is at least the lower bound. The cost of ordering only from the regular supplier less the lower bound is, therefore, the most that access can save per period, and the firm should decline any higher fee.

The tightness of the performance guarantee $\rme/(\rme-1)$ for the better of the two families remains an open question. We have found no sequence of instances on which the ratio of the better family's cost to the optimal cost approaches this constant, so a smaller constant may hold for all instances.

\label{end:manuscript}\clearpage
\normalsize\raggedbottom
\predisplaypenalty=10000
\setcounter{page}{1}
\renewcommand\thepage{A\arabic{page}}
\renewcommand\thesection{\Alph{section}}
\renewcommand\thefigure{\Alph{section}.\arabic{figure}}\setcounter{figure}{0}
\renewcommand\thetable{\Alph{section}.\arabic{table}}\setcounter{table}{0}
\renewcommand\theequation{\Alph{section}.\arabic{equation}}
\renewcommand\thedefinition{\Alph{section}.\arabic{definition}}
\renewcommand\thelemma{\Alph{section}.\arabic{lemma}}
\renewcommand\theproposition{\Alph{section}.\arabic{proposition}}
\renewcommand\thetheorem{\Alph{section}.\arabic{theorem}}
\renewcommand\theremark{\Alph{section}.\arabic{remark}}
\makeatletter
\@addtoreset{figure}{section}\@addtoreset{table}{section}\@addtoreset{equation}{section}\@addtoreset{definition}{section}\@addtoreset{lemma}{section}\@addtoreset{proposition}{section}\@addtoreset{theorem}{section}\@addtoreset{remark}{section}
\makeatother
\setcounter{section}{0}\setcounter{equation}{0}\setcounter{definition}{0}\setcounter{lemma}{0}\setcounter{proposition}{0}\setcounter{theorem}{0}\setcounter{remark}{0}
\setlength{\jot}{2pt}
\begin{center}
{\bfseries\large Online Appendices to\\``An $\rme/(\rme-1)$ Guarantee for Capped Base-Surge or\\Dual-Index Policies in Periodic-Review Dual-Sourcing''\par}
\end{center}

\section{Construction of the Stationary Counterpart}\label{app:stationary}

\proof{Proof of Lemma~\ref{lem:stationary}.} We view the policy from a date drawn uniformly from the first $n$ periods and let $n$ grow. In four steps, we show that the distributions of the path seen from this date are tight, that their limits are stationary, that the balance equations and the independence of future demands hold in the limit, and that the limit costs at most the long-run average cost of the policy.

\hd{Step 1: Tightness.}Let $\pi$ be a policy with $C(\pi)<\infty$, and let $(J_t,q_t^R,q_t^E,D_t)_{t\ge1}$ be its positions, orders, and demands. Define the path for dates $t\le0$ by setting the positions and orders to zero and drawing independent demands distributed as $D_1$. For each $n$, draw a date uniformly from $\{1,\ldots,n\}$, independently of the path, and let $\Xi^n$ denote the path seen from this date, that is, shifted so that this date becomes date zero. Since $g_p(x)\ge\min\{1,p\}|x|$, the finite cost bounds the averages of $\E|I_t|$ and $\E q_t^E$ over $t\le n$, uniformly in $n$. The second identity in \eqref{eq:balance} gives $|J_t|\le|I_{t+L_E}|+\sum_{j=t}^{t+L_E}D_j$, so the averages of $\E|J_t|$ are bounded, and the first identity gives $q_{t-L}^R\le|J_t|+|J_{t-1}|+D_{t-1}$, so those of $\E q_t^R$ are bounded too. The same bounds hold when the averaging interval $\{1,\ldots,n\}$ is shifted by a fixed number $s$ of dates, because the shifted interval is contained in $\{1,\ldots,n+|s|\}$ apart from dates $t\le0$, where the positions and orders are zero. Each component of $\Xi^n$ at each fixed date $s$, therefore, has an absolute first moment that is bounded uniformly in $n$, so, by the Markov inequality, its distributions are tight, and so are those of the path $\Xi^n$, which has countably many components. By the Prokhorov theorem \citep[Section~5]{Billingsley1999}, they converge weakly along a subsequence, and we let $\Xi=(J_s,q_s^R,q_s^E,D_s)_{s\in\mathbb Z}$ denote a path with the limit distribution.

\hd{Step 2: Stationarity.}Let $\psi$ be a bounded continuous function of finitely many components of a path, and let $\Xi^n_{+1}$ denote the path $\Xi^n$ shifted by one more date. After averaging over the drawn date, $\E\psi(\Xi^n_{+1})-\E\psi(\Xi^n)$ equals $1/n$ times the difference between the expectations of $\psi$ for the paths seen from the dates $n+1$ and $1$, so it approaches zero as $n$ grows, because $\psi$ is bounded. Hence, $\Xi$ and its shift by one date give every such $\psi$ the same expectation, so $\Xi$ is stationary.

\hd{Step 3: Balance and independence.}The nonnegativity of orders and the two identities in \eqref{eq:balance} define closed sets of paths. At a fixed date $s$, the path $\Xi^n$ satisfies them whenever the drawn date exceeds $L-s$, so that the identities at date $s$ of the shifted path involve no order placed before period 1. The probability of this event approaches one, so the limit $\Xi$ satisfies them with probability one. Next, fix a date $s$, a bounded continuous function $\psi_1$ of finitely many demands from date $s$ onward, and a bounded continuous function $\psi_2$ of finitely many earlier demands and of orders and positions through date $s$. Given that the drawn date is $t$, the demands from date $t+s$ onward are i.i.d.\ and independent of the earlier demands and of the orders and positions through date $t+s$, since the policy does not anticipate demand, and their distribution does not depend on $t$. The same holds at the dates $t+s\le0$ by the construction in Step 1. Averaging over $t$ gives $\E[\psi_1\psi_2]=\E\psi_1\,\E\psi_2$ for $\Xi^n$, and this identity passes to the weak limit, so the demands of $\Xi$ from date $s$ on are i.i.d.\ copies of $D_1$ and independent of the earlier demands and of the orders and positions through date $s$.

\hd{Step 4: Cost and integrability.}The function $g_p(I_{s+L_E})+cq_s^E$, with $I_{s+L_E}=J_s-\sum_{j=s}^{s+L_E}D_j$, is nonnegative and continuous in finitely many components. Its expectation under $\Xi^n$ at $s=0$ equals $(1/n)\sum_{t=1}^n\E[g_p(I_{t+L_E})+cq_t^E]$, which is at most $(1/n)\,\E\sum_{t=1}^{n+L_E}[g_p(I_t)+cq_t^E]$, a bound whose limit superior is $C(\pi)$. Since expectations of nonnegative continuous functions are lower semicontinuous under weak convergence, the expected cost per period of $\Xi$ is at most $C(\pi)$. By Step 1, the same argument for the absolute values of the components shows that they are integrable.\Halmos
\endproof

We also use the following fact. If the order equations of a policy define a closed set of paths, as for a capped base-surge or a dual-index policy, its stationary counterpart satisfies the same equations, by the argument of Step 3. A closed constraint that holds after a transient period of almost surely finite length passes to the limit as well, because a uniformly drawn date lies in this period with a probability that approaches zero, even if the expected length of the period is infinite.

\section{The Two Quantile Heuristic Policies}\label{app:pool}

We first bound the mean stock that the overshoot of a dual-index policy leaves after a high demand, and then the cost and the express volume of a dual-index policy with the express level $z_E(\eta)$. Proposition~\ref{prop:bounds} uses the second bound at $\eta=\beta$, and Lemma~\ref{lem:curve} uses this bound at a general price.

\subsection{The Overshoot of a Dual-Index Policy}\label{app:di}

The next lemma compares a dual-index policy with the list of demands described in Section~\ref{sec:second}. The left side of \eqref{eq:listroom} is the long-run mean stock that remains when a demand $\hat D^{(\ell)}$, which is at least the express level $z_E$, meets the express position $z_E+O_t(\Delta)$. If $\hat D^{(\ell)}=z_E$, this stock is the overshoot, so the lemma bounds the long-run mean overshoot at a spread $\Delta$ by $\E[\Delta-D^{(L)}\mid D^{(L)}\le\Delta]$.

\begin{lemma}[{\sc A Bound on the Overshoot}]\label{lem:list}
Suppose a dual-index policy has the levels $z_E\le z_R$ and the spread $\Delta=z_R-z_E$. Let $\hat D^{(\ell)}\ge z_E$ be a random variable such that $D^{(L)}$ and $\hat D^{(\ell)}$ are independent of each other and of the policy's demands, and suppose $\Prb(D^{(L)}+\hat D^{(\ell)}\le z_R)>0$. Then,
\begin{equation}\label{eq:listroom}
 \limsup_{n\to\infty}\frac1n\sum_{t=1}^n\E\bigl(z_E+O_t(\Delta)-\hat D^{(\ell)}\bigr)^+
 \le\E[z_R-D^{(L)}-\hat D^{(\ell)}\mid D^{(L)}+\hat D^{(\ell)}\le z_R].
\end{equation}
\end{lemma}

\proof{Proof.} The proof has four steps. We show that the overshoot increases by at most as much as the spread, reduce the claim to a bound on the mean overshoot at a smaller spread, construct a feasible list of regular orders whose mean we know exactly, and combine the three steps to conclude.

\hd{Step 1: Monotonicity in the spread.}We show by induction over periods that, on every demand path, when the spread increases by $\varepsilon>0$, every regular order weakly increases and the increases of any $L$ consecutive orders sum to at most $\varepsilon$. Suppose that this holds through period $t-1$, and let $\iota\in[0,\varepsilon]$ denote the total increase of the $L-1$ orders that precede period $t$. By \eqref{eq:di-orders}, the order of period $t$ is the smaller of $D_{t-1}$ and a term that increases by $\varepsilon-\iota\ge0$, so this order increases by an amount between zero and $\varepsilon-\iota$, and the increases of the last $L$ orders sum to at most $\varepsilon$. Initially, all orders are zero at both spreads, so the claim holds in every period. Hence, the sum of the last $L$ orders, which is $\Delta-O_t(\Delta)$ by \eqref{eq:overshoot}, is nondecreasing in the spread $\Delta$ on every path of demands.

\hd{Step 2: Reduction to a smaller spread.}Let $\mathcal A:=\{D^{(L)}+\hat D^{(\ell)}\le z_R\}$. The probability $\Prb(D^{(L)}\le z_R-\hat D^{(\ell)}\mid \hat D^{(\ell)})$ is nonincreasing in $\hat D^{(\ell)}$, so conditioning on $\mathcal A$ makes $\hat D^{(\ell)}$ stochastically smaller. Since the positive part in \eqref{eq:listroom} is nonincreasing in $\hat D^{(\ell)}$ and $O_t(\Delta)$ is independent of $(D^{(L)},\hat D^{(\ell)})$, conditioning on $\mathcal A$ weakly raises the left side of \eqref{eq:listroom}. Given $\hat D^{(\ell)}$ and $\mathcal A$, let $\Delta':=z_R-\hat D^{(\ell)}$, so that $z_E-\hat D^{(\ell)}=\Delta'-\Delta$. Then, $0\le \Delta'\le \Delta$, because $D^{(L)}\ge0$ and $\hat D^{(\ell)}\ge z_E$. Since $\Delta-O_t(\Delta)\ge\Delta'-O_t(\Delta')$ by Step 1 and $O_t(\Delta')\ge0$, we have $(z_E+O_t(\Delta)-\hat D^{(\ell)})^+=(O_t(\Delta)-\Delta+\Delta')^+\le O_t(\Delta')$, and we now bound the long-run mean overshoot at the spread $\Delta'$ by $\Delta'-\E[D^{(L)}\mid D^{(L)}\le \Delta']$.

\hd{Step 3: A feasible list of orders.}The overshoot has no simple distribution, because the policy cuts each demand that would raise the sum of the last $L$ regular orders above the spread. We instead repeat an earlier order, which keeps the distribution of the last $L$ orders known. Fix $\Delta'$ with $\Prb(D^{(L)}\le \Delta')>0$, and initialize a list of $L$ independent demands conditioned on a sum of at most $\Delta'$. In each period $t\ge2$, remove the oldest entry, and append the demand $D_{t-1}$ if the list then sums to at most $\Delta'$ and the removed entry otherwise. We call the appended quantity the insertion of period $t$. Given the other $L-1$ entries, the removed entry has the distribution of a demand conditioned on fitting the room that they leave below $\Delta'$, and so does an accepted demand. The insertion, therefore, has this distribution too, and, since the joint distribution of the list does not depend on the order of its entries, each update preserves it. Each entry, and hence each insertion, has the mean $\E[D^{(L)}\mid D^{(L)}\le \Delta']/L$. An entry that is appended again fits the room, and the demand of that period does not, so each insertion is at most the preceding demand, and any $L$ consecutive insertions sum to at most $\Delta'$, because they are entries of one list. Hence, the insertions are regular orders that respect the spread $\Delta'$, and, by the induction that follows \eqref{list}, their sum through period $t$ is at most the cumulative regular order $q_{\le t}^R(\Delta')$ of the dual-index policy.

\hd{Step 4: Conclusion.}By \eqref{eq:overshoot}, $\Delta'-O_t(\Delta')$ is the sum of the last $L$ regular orders, and each order through period $n-L+1$ enters this sum in $L$ periods through period $n$. For $n>L$, $\sum_{t=1}^n\E[\Delta'-O_t(\Delta')]\ge L\,\E q_{\le n-L+1}^R(\Delta')\ge(n-L)\,\E[D^{(L)}\mid D^{(L)}\le \Delta']$, where the second inequality uses the mean of the insertions of periods $2,\ldots,n-L+1$ from Step 3. By Step 2, the average over $t\le n$ of the conditional mean of $(z_E+O_t(\Delta)-\hat D^{(\ell)})^+$ given $\hat D^{(\ell)}$ and $\mathcal A$ is at most $\Delta'-\E[D^{(L)}\mid D^{(L)}\le \Delta']+L\Delta/n$, as $\E[D^{(L)}\mid D^{(L)}\le \Delta']\le \Delta'\le \Delta$. Given $\hat D^{(\ell)}$ and $\mathcal A$, the sum $D^{(L)}$ is conditioned on $D^{(L)}\le \Delta'$, so averaging over $\hat D^{(\ell)}$ given $\mathcal A$ and letting $n$ grow gives the right side of \eqref{eq:listroom}.\Halmos
\endproof

\subsection{The Costs of the Two Quantile Heuristic Policies}

\begin{lemma}[{\sc Dual-Index at the Levels of the Relaxation}]\label{lem:di-general}
Suppose $0<\eta<p$ and $\Prb(\tilde D_\eta\le z)>0$. For the dual-index policy with levels $(z_E(\eta),z)$ and express volume $u_t$,
\begin{align}
 \limsup_{n\to\infty}\frac1n\sum_{t=L+1}^n\E\bigl[g_p(I_{t+L_E})+\eta u_t\bigr]&\le z-(L+\ell)\mu+(1+\eta)\bigl[\E \tilde D_\eta-\E(\tilde D_\eta\mid \tilde D_\eta\le z)\bigr],\label{eq:di-cost}\\
 \limsup_{n\to\infty}\frac1n\sum_{t=L+1}^n\E u_t&\le\E \tilde D_\eta-\E(\tilde D_\eta\mid \tilde D_\eta\le z).\label{eq:di-quantity}
\end{align}
\end{lemma}

\proof{Proof.} Since $\tilde D_\eta\ge z_E(\eta)$, the condition $\Prb(\tilde D_\eta\le z)>0$ implies $z\ge z_E(\eta)$, so the two levels define a dual-index policy. For $t>L$, summing $q_i^E=D_{i-1}-q_i^R$ from \eqref{eq:di-orders} over the last $L$ periods gives
\begin{equation}\label{eq:di-volume}
 u_t=\sum_{i=t-L+1}^tq_i^E=D_t^{(L)}-\sum_{i=t-L+1}^tq_i^R=D_t^{(L)}+z_E(\eta)-z+O_t ,
\end{equation}
where $O_t$ is the overshoot \eqref{eq:overshoot} at the spread $z-z_E(\eta)$. Neither $O_t$ nor $u_t$ is negative, so $u_t\ge(D_t^{(L)}+z_E(\eta)-z)^+$. The express position is $J_t=z_E(\eta)+O_t=z-D_t^{(L)}+u_t$, and $D_t^{(\ell)}$ is independent of $(D_t^{(L)},u_t)$. Lemma~\ref{lem:adjust}, therefore, gives
\[
 \E\bigl[g_p(I_{t+L_E})+\eta u_t\bigr]=z-(L+\ell)\mu+(1+\eta)\,\E\bigl[\max\{u_t,\,D_t^{(L)}+D_t^{(\ell)}-z\}\bigm|D_t^{(\ell)}>z_E(\eta)\bigr],
\]
where the maximum equals $D_t^{(L)}+D_t^{(\ell)}-z+(J_t-D_t^{(\ell)})^+$, because $u_t=D_t^{(L)}-z+J_t$. Given $D_t^{(\ell)}>z_E(\eta)$, the sum $D_t^{(L)}+D_t^{(\ell)}$ has the distribution of $\tilde D_\eta$. Since $J_t$ is independent of $D_t^{(\ell)}$, Lemma~\ref{lem:list}, with $\hat D^{(\ell)}$ distributed as $D^{(\ell)}$ given $D^{(\ell)}>z_E(\eta)$, bounds the long-run average of the conditional mean of $(J_t-D_t^{(\ell)})^+$ by $z-\E(\tilde D_\eta\mid \tilde D_\eta\le z)$. Substituting this bound gives \eqref{eq:di-cost}, as the terms $-z$ and $z$ cancel, and \eqref{eq:di-quantity}, as $u_t$ is at most the maximum and independent of $D_t^{(\ell)}$.\Halmos
\endproof

\proof{Proof of Proposition~\ref{prop:bounds}.} For part (i), start the capped base-surge policy at the common level. By Definition~\ref{def:cbs} with $\zl=\zu$, the policy replaces each demand $D$ by $\min\{D,r\}$ regular units and $(D-r)^+$ express units, so the regular position after ordering stays at the common level. After the first $L$ periods, the express position is this level less the last $L$ regular orders, so the net inventory equals the level less $Z_r$ in distribution. The level $F_{Z_r}^{-1}(p/(1+p))$ minimizes the expected inventory cost, which is then $\min_y\E g_p(y-Z_r)$, and the mean express order is $\E(D-r)^+$, which gives \eqref{eq:A}.

For part (ii), apply Lemma~\ref{lem:di-general} at $\eta=\beta$. Each express order $q_i^E$ with $i>L$ enters $u_t$ in exactly the $L$ periods $t=i,\ldots,i+L-1$, and $\beta L=c$, so $\sum_{i=L+1}^{n}cq_i^E\le\sum_{t=L+1}^{n+L-1}\beta u_t$. The first $L$ express orders have means of at most $\mu$, since $q_i^E\le D_{i-1}$, and the express position of the policy stays in $[z_E(\beta),z]$, so the costs of the first $L+L_E$ periods are finite and do not affect the average. Hence, the average cost of the policy is at most the right side of \eqref{eq:di-cost} at $\eta=\beta$, that is, $\overline C_\DI(z)$ in \eqref{eq:J}.\Halmos
\endproof

\section{A Capped Base-Surge Policy from a Stopping Test}\label{app:cbs}

This appendix proves Lemma~\ref{stop} of Section~\ref{sec:capcost}. We first show how clipping a random variable to a band changes its expected positive part. The resulting identity links one period of a capped base-surge policy to one observation of the test, and Appendix~\ref{app:volume} reuses it to clip a block's gain.

\begin{lemma}[{\sc Clipping to a Band}]\label{lem:clip}
Suppose $\tilde Z$ is integrable, $q_{\rm e},q_{\rm c}\ge0$ satisfy $\E\tilde Z=q_{\rm c}-q_{\rm e}$, and $l_0\le0\le u_0$ satisfy $\E(l_0-\tilde Z)^+\le q_{\rm e}$ and $\E(\tilde Z-u_0)^+\le q_{\rm c}$. Then, there are $l_0\le l\le0\le u\le u_0$ such that $Z:=\min\{u,\max\{l,\tilde Z\}\}$ has mean zero, $\E(l-\tilde Z)^+\le q_{\rm e}$, $\E(\tilde Z-u)^+\le q_{\rm c}$, and, for every $y$,
\begin{equation}\label{eq:clipstop}
 \E(y+Z)^+=\max\bigl\{y^+,\ \E(y+\tilde Z)^+-q_{\rm c}\bigr\}.
\end{equation}
\end{lemma}

\proof{Proof.} We choose the band and verify \eqref{eq:clipstop} in two cases. First, if $\E\tilde Z^+\le q_{\rm c}$, take $l=u=0$, so that $Z=0$. Then, $\E\tilde Z^-=\E\tilde Z^+-\E\tilde Z=\E\tilde Z^+-q_{\rm c}+q_{\rm e}\le q_{\rm e}$, and \eqref{eq:clipstop} holds because both sides equal $y^+$, as $\E(y+\tilde Z)^+\le y^++\E\tilde Z^+\le y^++q_{\rm c}$. Second, suppose $\E\tilde Z^+>q_{\rm c}$, so that $\E\tilde Z^-=\E\tilde Z^+-q_{\rm c}+q_{\rm e}>q_{\rm e}$. The expected cut $\E(\tilde Z-u)^+$ and the expected addition $\E(l-\tilde Z)^+$ are continuous in $u$ and $l$, so, by the hypotheses on $u_0$ and $l_0$, there are $u\in(0,u_0]$ and $l\in[l_0,0)$ with $\E(\tilde Z-u)^+=q_{\rm c}$ and $\E(l-\tilde Z)^+=q_{\rm e}$. Since $Z=\tilde Z+(l-\tilde Z)^+-(\tilde Z-u)^+$, we have $\E Z=q_{\rm c}-q_{\rm e}+q_{\rm e}-q_{\rm c}=0$.

In this second case, the left side of \eqref{eq:clipstop} is at least $y^+$ by the Jensen inequality, since $\E Z=0$, and it is at least $\E(y+\tilde Z)^+-q_{\rm c}$, since $Z\ge\tilde Z-(\tilde Z-u)^+$ and a cut lowers the positive part by at most the amount cut. For the reverse inequality, first let $y\ge-l$ or $y\le-u$. Then, $y+Z$ has one sign, because $l\le Z\le u$, so $\E(y+Z)^+=(y+\E Z)^+=y^+$. Next, let $-u<y<-l$. An addition occurs only where $\tilde Z<l<-y$, where $y+Z=y+l$ is negative, so additions leave the positive part at zero. A cut occurs only where $\tilde Z>u>-y$, where $y+Z=y+u$ is positive, so a cut lowers it by exactly the amount cut. Hence, $\E(y+Z)^+=\E(y+\tilde Z)^+-q_{\rm c}$, which completes the proof.\Halmos
\endproof

\proof{Proof of Lemma~\ref{stop}.} The proof has four steps. We attach prices to the three constraints of the test, solve the resulting unconstrained stopping problem, recover a band from its solution, and bound the cost of the capped base-surge policy with this band by the objective of that problem.

\hd{Step 1: Prices for the constraints.}For $x\in[0,1+p]$ and $c',L'\ge0$, let $\mathcal P(x,c',L')$ denote the supremum of the payoff in \eqref{eq:test} over tests with $\av\chi=x$, $\av{\chi\tau}\le c'$, and $\av{(1-\chi)\tau}\le L'$, so that $\mathcal P=\mathcal P(p,c,L)$. This supremum is finite, because stopping at once with a randomized decision is feasible and every payoff is at most $\av{|D^{(\ell)}-\ell\mu|}+\mu c'$, as $D_i\ge0$. Mixing two tests through an independent randomization shows that the supremum is concave in $(x,c',L')$. Since $(p,c,L)$ is an interior point of its domain, a supporting plane there gives numbers $a',q_{\rm e},q_{\rm c}$ with $\mathcal P(x,c',L')\le\mathcal P-a'(x-p)+q_{\rm e}(c'-c)+q_{\rm c}(L'-L)$, where $q_{\rm e},q_{\rm c}\ge0$ because the supremum is nondecreasing in the two time limits. The payoff of every test is at most the supremum at its own values of $\av\chi$, $\av{\chi\tau}$, and $\av{(1-\chi)\tau}$, so substituting these values for $(x,c',L')$ gives
\begin{equation}\label{eq:lagrange}
 \Bigl\langle\chi\Bigl(\ell\mu-D^{(\ell)}+\sum_{i\le\tau}(\mu-D_i)\Bigr)\Bigr\rangle+a'(\av\chi-p)+q_{\rm e}(c-\av{\chi\tau})+q_{\rm c}(L-\av{(1-\chi)\tau})\le\mathcal P .
\end{equation}
Conversely, for all $a'$ and $q_{\rm e},q_{\rm c}\ge0$, the left side of \eqref{eq:lagrange} is at least the payoff for every test that satisfies the constraints in \eqref{eq:test}. Hence, $\mathcal P$ is the minimum, over these three numbers, of the supremum of the left side of \eqref{eq:lagrange} over all tests, whether or not they are feasible.

To evaluate this supremum, collect the terms that multiply $\chi$. With $r:=\mu-q_{\rm e}+q_{\rm c}$ and $a:=a'+\ell\mu$, the left side of \eqref{eq:lagrange} equals
\[
 c q_{\rm e}+L q_{\rm c}-p(a-\ell\mu)+\Bigl\langle\chi\Bigl(a-D^{(\ell)}+\sum_{i\le\tau}(r-D_i)\Bigr)-q_{\rm c}\tau\Bigr\rangle ,
\]
where we use $\mu-D_i-q_{\rm e}+q_{\rm c}=r-D_i$ on the paths with $\chi=1$ and $\av{\chi\tau}+\av{(1-\chi)\tau}=\av\tau$. Each observed demand, therefore, adds $r-D_i$ to a sum that starts at $a-D^{(\ell)}$ and costs $q_{\rm c}$ whatever the decision, and the best decision at the stopping time collects the positive part of the sum. Hence,
\begin{equation}\label{dual}
 \mathcal P=\inf_{a\in\mathbb R,\ q_{\rm e},q_{\rm c}\ge0}
 \bigl\{c q_{\rm e}+L q_{\rm c}-p(a-\ell\mu)+\av{\phi(a-D^{(\ell)})}\bigr\},
\end{equation}
where $\phi(y)$ denotes the supremum of $\E[(y+\sum_{i\le\tau}(r-D_i))^+-q_{\rm c}\tau]$ over the bounded stopping times $\tau$ of the demands $D_1,D_2,\ldots$ and depends on $q_{\rm e}$ and $q_{\rm c}$ through $r$ and $q_{\rm c}$. It suffices to consider $r\ge0$ and $q_{\rm e},q_{\rm c}>0$ in \eqref{dual}, for the following reasons. If $r<0$, reducing $q_{\rm e}$ until $r=0$ lowers $c q_{\rm e}$ and leaves $\phi(y)=y^+$, since all increments remain nonpositive. Increasing both $q_{\rm e}$ and $q_{\rm c}$ by $\varepsilon>0$ leaves $r$ unchanged and weakly lowers $\phi$, so it adds at most $(c+L)\varepsilon$ to the objective.

\hd{Step 2: The stopping problem.}Fix $a$, $q_{\rm e}>0$, and $q_{\rm c}>0$ with $r\ge0$ and a finite objective in \eqref{dual}. The value $\phi$ is the increasing limit of the values of the stopping problem with at most $n$ observations. These values start from $y^+$ at $n=0$, and the value with $n+1$ observations is the larger of $y^+$, from stopping at once, and the expected value with $n$ observations from $y+r-D$ less $q_{\rm c}$, from taking one observation. Letting $n$ grow gives, by monotone convergence,
\begin{equation}\label{eq:bellman}
 \phi(y)=\max\bigl\{y^+,\ \E\phi(y+r-D)-q_{\rm c}\bigr\}.
\end{equation}
As a supremum of convex, nondecreasing functions of $y$ with slopes of at most one, $\phi$ has these three properties, and it is finite everywhere, because the objective is finite. We show that $\phi(y)=y^+$ outside a bounded interval. The gain $\phi(y)-y^+$ is nondecreasing on $(-\infty,0]$ and nonincreasing on $[0,\infty)$, and it lies between zero and $\phi(0)$, so it has a finite limit in each direction. Thus, $\phi(y+r-D)-\phi(y)$ approaches zero as $y\to-\infty$ and $r-D$ as $y\to\infty$, and its absolute value is at most $|r-D|$. By dominated convergence, $\E\phi(y+r-D)-q_{\rm c}-\phi(y)$ approaches $-q_{\rm c}$ as $y\to-\infty$ and $r-\mu-q_{\rm c}=-q_{\rm e}$ as $y\to\infty$. Both limits are negative, so the second argument of the maximum in \eqref{eq:bellman} is below $\phi(y)$ for large $|y|$, and $\phi(y)=y^+$ there, that is, the observer stops at once.

\hd{Step 3: The band.}We write $\phi(y)$ as $\E(y+Z)^+$ for a bounded random variable $Z$, whose range is the band. By convexity, the right derivative of $\phi$ is nondecreasing and right-continuous, and, by Step 2, it is zero far to the left and one far to the right. Let $-Z$ have this derivative as its distribution function. Then, $Z$ is bounded, $\E(y+Z)^+$ has the same right derivative $\Prb(-Z\le y)$ as $\phi$, and both are zero far to the left, so they are equal. Far to the right, $\phi(y)=y$, so $\E Z=0$.

Let $D$ be independent of $Z$ and $\tilde Z:=Z+r-D$, so that $\E\tilde Z=r-\mu=q_{\rm c}-q_{\rm e}$ and $\E(y+\tilde Z)^+=\E\phi(y+r-D)$. Since $\tilde Z$ is integrable and $q_{\rm e},q_{\rm c}>0$, some finite band satisfies the hypotheses of Lemma~\ref{lem:clip}. The lemma gives a band $[l,u]$ that contains zero and a clipped variable whose expected positive part \eqref{eq:clipstop} equals the right side of \eqref{eq:bellman}, that is, $\phi(y)=\E(y+Z)^+$, for every $y$. The expected positive parts for all $y$ determine a distribution, so the clipped variable has the distribution of $Z$. Hence, the distribution of $Z$ is invariant under the update that adds $r-D$ and clips the result to $[l,u]$, with a mean addition of at most $q_{\rm e}$ and a mean cut of at most $q_{\rm c}$ per update.

\hd{Step 4: The policy cost.}Consider the capped base-surge policy with cap $r$ and levels $\zl:=l+a+Lr$ and $\zu:=u+a+Lr$, and let $Z_t$ denote its regular position after ordering in period $t$, less $a+Lr$. By Definition~\ref{def:cbs} and the three ranges described after it, the policy moves $Z_{t-1}$ to $Z_{t-1}+r-D_{t-1}$ and clips the result to $[l,u]$. The addition at the lower level is the express order $q_t^E$, and the cut at the upper level is $r-q_t^R$. Start the policy with the invariant distribution of Step 3 before period $1-L_R$, and use independent past demands through period zero to generate the orders in transit at the start of period 1, so that $Z_t$ has the distribution of $Z$ in every period. Subtracting the last $L$ regular orders from the regular position gives the express position, and \eqref{eq:balance} then gives $I_{t+L_E}=a+Z_t-D_t^{(\ell)}+\sum_{j=t-L+1}^t(r-q_j^R)$. The cuts are nonnegative with means at most $q_{\rm c}$, so they add at most $L q_{\rm c}$ to the inventory cost, because the upper slope of $g_p$ is one. Since $Z_t$ is independent of $D_t^{(\ell)}$ and $\E Z_t=0$, $g_p(x)=(1+p)x^+-px$ gives $\E g_p(a+Z_t-D_t^{(\ell)})=\av{\phi(a-D^{(\ell)})}-p(a-\ell\mu)$. The express orders cost at most $c q_{\rm e}$ per period, so the policy costs at most $c q_{\rm e}+L q_{\rm c}+\E g_p(a+Z_t-D_t^{(\ell)})$, as in \eqref{eq:capcost}, and this bound equals the objective in \eqref{dual}. By Step 1, the infimum of this objective over $(a,q_{\rm e},q_{\rm c})$ with $r\ge0$ and positive $q_{\rm e}$ and $q_{\rm c}$ is $\mathcal P$. Hence, for every $\varepsilon>0$, some choice of these three numbers gives a capped base-surge policy $\pi$ with $C(\pi)\le\mathcal P+\varepsilon$, which proves that $C^\star_\CBS\le\mathcal P$.\Halmos
\endproof

\section{The Gains from Observing Demand}\label{app:volume}

We prove the second bound of Lemma~\ref{lem:volume} and derive the restriction on a stopping test that the proof of Lemma~\ref{lem:joint} uses in Appendix~\ref{app:price}. Section~\ref{app:pair} extends the block argument of Section~\ref{sec:capcost} to starts other than the offset $U$ and clips the gain of a block. Section~\ref{app:low} proves the second bound, and Section~\ref{app:products} derives the restriction. Throughout, fix $\beta<p$ and a stationary counterpart, and keep the notation of Section~\ref{sec:capcost}: the counterpart's net inventory $I$, the walk $S_i$ in \eqref{eq:walk}, its increment $X_i$ during block $i$, and the offset $U$. If $C_0=0$, then $B_\CBS\le C_\RO=0$ by \eqref{ro}, and both bounds hold, so we take $C_0>0$ from here on. All decimals in this and the next appendix are exact.

\subsection{Pairing Starting Dates and Clipping the Gains}\label{app:pair}

For a starting date $T\ge0$ that is independent of the test, set aside the first $T$ demands, start a block at each of the dates $T,T+L,T+2L,\ldots$ that precede $\tau$, and let $N_T$ count these blocks. We use starts $T$ that are stochastically larger than $U$. A later start weakly reduces the number of blocks on every path, so such a start, constructed jointly with $U$ so that $T\ge U$, has $N_T\le N_U$, and \eqref{eq:blockcount} gives $\av{\chi N_T}\le\beta$ and $\av{(1-\chi)N_T}\le1$. Let $X_i$ and $\E_i$ refer to the blocks of the start $T$, and define the net gain of these blocks and the slack of the walk after $i$ demands by
\[
 \RR(T):=\Bigl\langle\chi\sum_{i=1}^{N_T}(X_i-\E I^-)\Bigr\rangle\qquad\text{and}\qquad
 \zeta_i:=(1+p)\,\E I^+-\av{\chi S_i},\quad i\ge0 .
\]
By \eqref{eq:slackpos}, $\zeta_i\ge0$ for $i\le L$. The bound \eqref{eq:blockgain} holds for the blocks of every start, and summing it over the blocks gives $\RR(T)\le\E I^+\av{(1-\chi)N_T}\le\E I^+$. Substituting $S_\tau=S_T+\sum_{i=1}^{N_T}X_i$ into \eqref{eq:testgain} and using $\av{\chi N_T}\le\beta$ bounds the payoff of every test by $C_0-\E\zeta_T+\RR(T)+\E I^-\av{\chi N_T}\le C_0-\E\zeta_T+\RR(T)+\beta\,\E I^-$, where $\E\zeta_T$ is the mean slack over the start $T$, which is independent of the test.

The proofs of the second bound of Lemma~\ref{lem:volume} and of Lemma~\ref{lem:joint} are by contradiction. Fix $1/2\le\alpha<1$, write $\kappa:=(1-\alpha)/\alpha\le1$, and suppose that $B_\CBS>(1+\alpha)C_0$. Then, $C_\RO>(1+\alpha)C_0$, and some test has a payoff above $(1+\alpha)C_0$. We fix such a test. Step 1 derives the consequences for the counterpart and fixes the unit of quantity, Step 2 controls the slack at starts beyond $L$, Step 3 bounds the upper tail of the gain of a block, and Step 4 clips this gain by Lemma~\ref{lem:clip}.

\hd{Step 1: Consequences for the counterpart.}By \eqref{ro}, $C_\RO=\mathcal L(p)\le C_0+(p-\beta)\,\E u_t$, so $C_\RO>(1+\alpha)C_0$ gives $(p-\beta)\,\E u_t>\alpha C_0$ and $\E u_t>0$. By the bounds above on $\RR(T)$ and on a test's payoff, a payoff above $(1+\alpha)C_0$ requires, for $T=U$ and for every stochastically larger start $T$,
\begin{equation}\label{eq:required}
 \alpha C_0-\beta\,\E I^-+\E\zeta_T<\RR(T)\le\E I^+\av{(1-\chi)N_T}\le\E I^+ .
\end{equation}
We call $\alpha C_0-\beta\,\E I^-$ the \emph{required gain}, because the net gain of the blocks must exceed it. At $T=U$, where $\E\zeta_U\ge0$, \eqref{eq:required} gives $\alpha C_0-\beta\,\E I^-<\E I^+$. Since $C_0=\E I^++p\,\E I^-+\beta\,\E u_t$ by \eqref{eq:c0}, this inequality is $(p-\beta)\,\E I^-<(1-\alpha)C_0-\beta\,\E u_t$. Hence, $\beta\,\E u_t<(1-\alpha)C_0\le\alpha C_0<(p-\beta)\,\E u_t$, so $\beta<p-\beta$, and $\beta\,\E I^-\le(p-\beta)\,\E I^-<(1-\alpha)C_0-\beta\,\E u_t<\alpha C_0$. The required gain is, therefore, positive, and, from here on and in Appendix~\ref{app:price}, we choose the unit of quantity in which it equals one, that is, $\alpha C_0-\beta\,\E I^-=1$. A change of the unit multiplies all quantities and costs by the same factor, so it leaves the express share and every cost ratio unchanged. In this unit, the left side of \eqref{eq:required} is $1+\E\zeta_T$, so $\E I^+>1$, and we write
\begin{equation}\label{eq:ratios}
 \vartheta:=\E I^+-1\qquad\text{and}\qquad \delta:=\frac{\E g_p(I)}{\alpha C_0}-1
\end{equation}
for the relative amounts by which the mean surplus $\E I^+$ exceeds the required gain and the inventory cost $\E g_p(I)$ exceeds $\alpha C_0$. Thus, $\vartheta>0$ and $\E g_p(I)=\alpha(1+\delta)C_0$. The rest of the counterpart's cost is $\beta\,\E u_t=C_0-\E g_p(I)=\alpha(\kappa-\delta)C_0$, because $1-\alpha=\alpha\kappa$, and $0<\delta<\kappa$, because $0<\beta\,\E u_t<(1-\alpha)C_0=\alpha\kappa C_0$. Substituting $\alpha C_0=1+\beta\,\E I^-$ into the formulas for the two costs, the first of which is $1+\vartheta+p\,\E I^-=(1+\delta)(1+\beta\,\E I^-)$, gives
\begin{equation}\label{eq:normalized}
 (1+\beta\,\E I^-)\,\delta=\vartheta+(p-\beta)\,\E I^-\qquad\text{and}\qquad \beta\,\E u_t=(\kappa-\delta)(1+\beta\,\E I^-) .
\end{equation}
Adding the two identities gives
\begin{equation}\label{eq:costid}
 \beta\,\E u_t+(p-\beta)\,\E I^-=\kappa-\vartheta+\kappa\beta\,\E I^- .
\end{equation}
Since $(p-\beta)\,\E u_t>\alpha C_0$ and $\beta\,\E u_t=\alpha(\kappa-\delta)C_0$, we have $\beta<(\kappa-\delta)(p-\beta)$, so $\beta\,\E I^-\le(\kappa-\delta)(p-\beta)\,\E I^-$, and substituting the first identity of \eqref{eq:normalized} gives $\beta\,\E I^-[1-(\kappa-\delta)\delta]\le(\kappa-\delta)(\delta-\vartheta)$. Since $(\kappa-\delta)\delta\le\kappa^2/4<1$ and $\kappa-\delta>0$, this inequality requires $\vartheta\le\delta$. Hence, $0<\vartheta\le\delta<\kappa\le1$. Dividing by $1-(\kappa-\delta)\delta$ for the first bound and using $\kappa\le1$ for the others\footnote{The bound by $\kappa(\delta-\vartheta)$ holds because $\kappa[1-(\kappa-\delta)\delta]-(\kappa-\delta)=\delta[1-\kappa(\kappa-\delta)]\ge0$, and the bound by the ratio holds because $4(\kappa-\delta)(\delta-\vartheta)\le(\kappa-\vartheta)^2$ and $1-(\kappa-\delta)\delta\ge1-\kappa^2/4$. The bound on $\beta\,\E u_t$ holds because, by \eqref{eq:normalized}, $\beta\,\E u_t=\kappa-\delta+(\kappa-\delta)\beta\,\E I^-$ and $(\kappa-\delta)\beta\,\E I^-\le(\kappa-\delta)^2(\delta-\vartheta)/[1-(\kappa-\delta)\delta]\le \delta-\vartheta$, as $(\kappa-\delta)^2\le1-(\kappa-\delta)\delta$ means $\kappa(\kappa-\delta)\le1$.} gives
\begin{equation}\label{eq:phibound}
 \beta\,\E I^-\le\frac{(\kappa-\delta)(\delta-\vartheta)}{1-(\kappa-\delta)\delta}\le\min\left\{\kappa(\delta-\vartheta),\frac{(\kappa-\vartheta)^2}{4-\kappa^2}\right\},
 \qquad \beta\,\E u_t\le\kappa-\vartheta .
\end{equation}

\hd{Step 2: Two starting dates.}The slack $\zeta_i$ is known to be nonnegative only for $i\le L$, so we pair a date $2L-1-i$ beyond $L$ with the date $i$. For $0\le i<L$, the difference $S_i+S_{2L-1-i}-S_L$ is the position of the walk \eqref{eq:walk} when only the first $i$ demands and the demands $L+1,\ldots,2L-1-i$ count, that is, at most $L-1$ demands. If the observer simulates the omitted demands $i+1,\ldots,L$ independently, the first inequality in \eqref{eq:revM} bounds the expected positive part of this difference by $\E I^+$, so $\av{\chi(S_i+S_{2L-1-i}-S_L)}\le(1+p)\,\E I^+$, that is, by the definition of the slacks,
\begin{equation}\label{eq:mirror}
 \zeta_i+\zeta_{2L-1-i}\ge\zeta_L .
\end{equation}
The date $2L-1-U$ has the distribution of the start $L+U$, which is stochastically larger than $U$. Adding \eqref{eq:required} at the starts $U$ and $L+U$ and using \eqref{eq:mirror} gives
\begin{equation}\label{eq:joint-pair}
 \RR(U)+\RR(L+U)>2+\E[\zeta_U+\zeta_{2L-1-U}]\ge2+\zeta_L .
\end{equation}
The start $L+U$ omits only the first block of the start $U$, so $N_{L+U}=N_U-\ind_{\{N_U>0\}}$.

\hd{Step 3: Demands that a test leaves unused.}Choose a date $T_0$ in $\{0,\ldots,L\}$, fixed or random, independently of the test and of $U$, and let $w_0:=\av{(1-\chi)(\tau\wedge T_0)}/L$ and $w_1:=\av{\chi(\tau\wedge T_0)}/c$ denote the fractions of the two time allowances in \eqref{eq:test}, $L$ on shortage paths and $c$ on surplus paths, that the test uses before the date $T_0$. The subscript is the value of $\chi$ on the paths. By the two time constraints, $0\le w_0\le1$ and $0\le w_1\le1$, and, since $c=\beta L$, the test observes $\av{\tau\wedge T_0}=(w_0+\beta w_1)L$ demands before the date $T_0$ on average under $\av{\,\cdot\,}$. A test that observes fewer than $L$ demands before the date $T_0$ leaves room for further demands within the limit of $L$ real demands in \eqref{eq:revM}. Let $X'$ be the increment of an independent block, that is, of a walk over fresh demands with increments $\E q_t^R-D_j$ that stops, by its own rule, within $L$ demands. We show that
\begin{equation}\label{eq:joint-unused}
\begin{aligned}
 \E\zeta_{T_0}&\ge\Bigl\langle(1-\chi)\Bigl[S_{T_0}+\Bigl(1-\frac{\tau\wedge T_0}L\Bigr)X'\Bigr]^+\Bigr\rangle\\
 &\ge\E\bigl[(1-w_0)X'+\E\zeta_{T_0}-(1+p)\,\E I^--(w_0+\beta w_1)\,\E u_t\bigr]^+ .
\end{aligned}
\end{equation}
For the first inequality, consider the following stopping rule. Observe the first $\tau\wedge T_0$ demands of the test, and then simulate the rest of the test with independent demands to learn the decision $\chi$. On a surplus path, stop. On a shortage path, run the fresh block, but select a uniformly random subset of $L-(\tau\wedge T_0)$ of its $L$ potential dates, observe real demands at the selected dates, and simulate the others. The rule observes at most $L$ real demands, so the first inequality in \eqref{eq:revM} bounds the expected positive part of $\E J_t-D^{(\ell)}$ plus the real increments by $\E I^+$. On a surplus path, this position is $S_{T_0}$. On a shortage path, the position is $S_{T_0}$ plus the increments of the fresh block at the selected dates, whose conditional mean, given the test and the path of the fresh block, is $(1-(\tau\wedge T_0)/L)X'$, because each date is selected with probability $1-(\tau\wedge T_0)/L$. By the Jensen inequality over the selected subset, $(1+p)\,\E I^+$ is, therefore, at least $\av{\chi S_{T_0}^+}$ plus the middle expression in \eqref{eq:joint-unused}, where the brackets also average over $T_0$. Subtracting $\av{\chi S_{T_0}}\le\av{\chi S_{T_0}^+}$ gives the first inequality, because $(1+p)\,\E I^+-\av{\chi S_{T_0}}=\E\zeta_{T_0}$ by the definition of the slacks.

For the second inequality, we use $\av{1-\chi}=1+p-p=1$, so $\av{(1-\chi)\,\cdot\,}$ is the expectation under a probability measure, under which $X'$ is independent of the test. The Jensen inequality under this measure, conditional on $X'$, replaces $S_{T_0}$ and $1-(\tau\wedge T_0)/L$ by their means $\av{(1-\chi)S_{T_0}}$ and $1-w_0$. The walk starts with the mean $\E J_t-\ell\mu=\E I$ and has the mean increment $\E q_t^R-\mu=-\E q_t^E$ per demand before stopping, and $\tau\wedge T_0$ is a bounded stopping time, so $\av{S_{T_0}}=(1+p)\,\E I-\E q_t^E\av{\tau\wedge T_0}=(1+p)\,\E I-(w_0+\beta w_1)\,\E u_t$, because $\E u_t=L\,\E q_t^E$, and $\av{\chi S_{T_0}}=(1+p)\,\E I^+-\E\zeta_{T_0}$ by the definition of the slacks. Subtracting and using $\E I-\E I^+=-\E I^-$ gives $\av{(1-\chi)S_{T_0}}=\E\zeta_{T_0}-(1+p)\,\E I^--(w_0+\beta w_1)\,\E u_t$, which proves the second inequality. The bound \eqref{eq:joint-unused} holds for every such block, including a block of the test conditional on the history at its start, to which Step 4 applies it.

\hd{Step 4: Clipping the gain of a block.}The gain of a block may have an infinite second moment, because demand has only a finite mean, so we clip this gain to a band within $[-\Gamma_-,\Gamma_+]$, where
\begin{equation}\label{eq:limits}
 \Gamma_-:=(1-w_0)\,\E I^+-\E\zeta_{T_0}\qquad\text{and}\qquad \Gamma_+:=(p+w_0)\,\E I^-+(w_0+\beta w_1)\,\E u_t ,
\end{equation}
and we suppose $\Gamma_->0$, which we verify in each application. Let $\tilde V:=(1-w_0)(X'-\E I^-)+\E\zeta_{T_0}$ denote the gain of the independent block after scaling and a shift. We show that clipping $\tilde V$ to a band gives a random variable $V$ with
\begin{equation}\label{eq:clipV}
 -\Gamma_-\le V\le\Gamma_+,\qquad \E V=0,\qquad \E(\tilde V-V)^+\le\E\zeta_{T_0},\qquad \E V^2\le\Gamma_-\Gamma_+ .
\end{equation}
Since $\tilde V+\Gamma_-=(1-w_0)(\E I+X')$, the second inequality in \eqref{eq:revM} gives $\E(\tilde V+\Gamma_-)^+\le(1-w_0)\,\E I^+=\Gamma_-+\E\zeta_{T_0}$, that is, $\E(-\Gamma_--\tilde V)^+\le\E\zeta_{T_0}-\E \tilde V$. Since $\tilde V-\Gamma_+$ is the expression in the last brackets of \eqref{eq:joint-unused}, that bound gives $\E(\tilde V-\Gamma_+)^+\le\E\zeta_{T_0}$. Hence, $\tilde V$ satisfies the hypotheses of Lemma~\ref{lem:clip} with the limits $-\Gamma_-$ and $\Gamma_+$ and the allowances $q_{\rm c}=\E\zeta_{T_0}$ and $q_{\rm e}=\E\zeta_{T_0}-\E \tilde V$. The lemma gives a band within $[-\Gamma_-,\Gamma_+]$ that contains zero such that $V$, the variable $\tilde V$ clipped to this band, has mean zero and $\E(\tilde V-V)^+\le\E\zeta_{T_0}$. These are the first three properties in \eqref{eq:clipV}, and the fourth follows by taking expectations in $(V+\Gamma_-)(\Gamma_+-V)\ge0$ and using $\E V=0$. The four properties remain valid when a larger number replaces $\Gamma_+$, because $\E(\tilde V-\Gamma_+)^+\le\E\zeta_{T_0}$ then still holds.

Apply this construction to each block of the test, conditionally on the history at its start, with $\tilde V_i:=(1-w_0)(X_i-\E I^-)+\E\zeta_{T_0}$ in place of $\tilde V$. The endpoints of the band are measurable in the starting history if we take the first solutions of the continuous equations in the proof of Lemma~\ref{lem:clip}, moving out from zero. We obtain a clipped gain $V_i$ with $-\Gamma_-\le V_i\le\Gamma_+$, $\E_iV_i=0$, $\E_iV_i^2\le\Gamma_-\Gamma_+$, and $\E_i(\tilde V_i-V_i)^+\le\E\zeta_{T_0}$. Since $\chi(\tilde V_i-V_i)\le(\tilde V_i-V_i)^+$ and $\chi \tilde V_i=(1-w_0)\chi(X_i-\E I^-)+\chi\,\E\zeta_{T_0}$,
\begin{equation}\label{eq:joint-gain}
 (1-w_0)\,\E_i[\chi(X_i-\E I^-)]\le\E\zeta_{T_0}\,\E_i(1-\chi)+\E_i[\chi V_i].
\end{equation}

\subsection{A Second-Moment Proof of Both Cost Conditions}\label{app:low}

We prove the second bound of Lemma~\ref{lem:volume}. Suppose, for contradiction, that $B_\CBS>(1+\alpha)C_0$ with $\alpha=4/7$, for which $\kappa=3/4$ and $1+\alpha=11/7$, and keep the test, the unit of quantity, and the notation of Section~\ref{app:pair}. The proof has four steps. Step 1 derives an inequality between the required gain and the second moment of the clipped gains, Step 2 shows that this inequality weakens as the premium grows, and Steps 3 and 4 show that it fails under each cost condition.

\hd{Step 1: A second-moment inequality.}A large payoff requires a decision that favors paths with large gains, and the Cauchy--Schwarz inequality limits this dependence through the second moment of the gains. Take $T_0=L$ in Step 3 of Section~\ref{app:pair}, and use the blocks of the offset $U$. By \eqref{eq:blocks}, $w_0=\av{(1-\chi)\min\{\tau,L\}}/L$ and $\beta w_1=\av{\chi\min\{\tau,L\}}/L$ are then the shortage mass and the surplus mass of the event $\{N_U>0\}$ under $\av{\,\cdot\,}$, where the brackets also average over $U$, and the mean slack is $\E\zeta_{T_0}=\zeta_L\ge0$. Since $N_{L+U}=N_U-\ind_{\{N_U>0\}}$, we have $\av{(1-\chi)N_{L+U}}\le1-w_0$, so $\RR(L+U)\le(1-w_0)(1+\vartheta)$ by \eqref{eq:required}. Since $\RR(U)\le1+\vartheta$, \eqref{eq:joint-pair} gives $\RR(L+U)>1-\vartheta+\zeta_L$. Hence, $(1-w_0)(1+\vartheta)>1-\vartheta+\zeta_L$, that is,
\begin{equation}\label{eq:thetaA}
 \Gamma_-=(1-w_0)(1+\vartheta)-\zeta_L>1-\vartheta\qquad\text{and}\qquad w_0<\frac{2\vartheta}{1+\vartheta} ,
\end{equation}
where the second inequality uses $\zeta_L\ge0$. In particular, $\Gamma_->0$, so the clipped gains $V_i$ of Step 4 of Section~\ref{app:pair} exist. Moreover, $w_0+\beta w_1>0$, because $\RR(U)>1$ requires $\Prb(N_U>0)>0$.

Count the first block of the offset $U$ once and each later block twice, and let $V_\Sigma:=V_1+2\sum_{i=2}^{N_U}V_i$ denote the corresponding sum of clipped gains, with $V_\Sigma:=0$ if $N_U=0$. The same weights turn the net gains of the blocks into $\RR(U)+\RR(L+U)$ and the number of blocks into $N_U+N_{L+U}$. Summing \eqref{eq:joint-gain} with these weights and using $\av{(1-\chi)(N_U+N_{L+U})}\le2-w_0$ and \eqref{eq:joint-pair} gives
\[
 \av{\chi V_\Sigma}\ge(1-w_0)[\RR(U)+\RR(L+U)]-(2-w_0)\zeta_L>2(1-w_0)-\zeta_L=\Gamma_-+(1-w_0)(1-\vartheta) .
\]
Each clipped gain has conditional mean zero at the start of its block, so $\av{V_\Sigma}=0$, the cross terms of $V_\Sigma^2$ have mean zero, and
\[
 \av{V_\Sigma^2}\le\Gamma_-\Gamma_+\,\av{\ind_{\{N_U>0\}}+4(N_U-\ind_{\{N_U>0\}})}\le[4+4\beta-3(w_0+\beta w_1)]\,\Gamma_-\Gamma_+ ,
\]
where the last inequality uses $\av{\ind_{\{N_U>0\}}}=w_0+\beta w_1$ and $\av{N_U}=\av\tau/L\le(c+L)/L=1+\beta$, by \eqref{eq:blocks} and the two time constraints. Since $V_\Sigma$ has mean zero and is zero off $\{N_U>0\}$, we may subtract the constant $\beta w_1/(w_0+\beta w_1)$ from $\chi$ on this event without changing $\av{\chi V_\Sigma}$. After this subtraction, the second moment of $\chi$ on the event is $\beta w_0w_1/(w_0+\beta w_1)$, because $\chi=1$ on a mass $\beta w_1$ of the event and $\chi=0$ on a mass $w_0$. The Cauchy--Schwarz inequality, therefore, gives
\[
 [\Gamma_-+(1-w_0)(1-\vartheta)]^2<\frac{\beta w_0w_1}{w_0+\beta w_1}\,[4+4\beta-3(w_0+\beta w_1)]\,\Gamma_-\Gamma_+ .
\]
The ratio $[\Gamma_-+(1-w_0)(1-\vartheta)]^2/\Gamma_-$ is nondecreasing in $\Gamma_-$ for $\Gamma_-\ge(1-w_0)(1-\vartheta)$, so, by \eqref{eq:thetaA}, it is at least its value $(2-w_0)^2(1-\vartheta)$ at $\Gamma_-=1-\vartheta$. Dividing by four and substituting $\Gamma_+$ from \eqref{eq:limits} gives
\begin{equation}\label{eq:joint-var}
 (1-\vartheta)\Bigl(1-\frac{w_0}2\Bigr)^2<\Bigl[1+\beta-\frac34(w_0+\beta w_1)\Bigr]\,w_0\Bigl[w_1\,\beta\,\E u_t+p\,\E I^--\frac{w_0}{w_0+\beta w_1}\,(p-\beta w_1)\,\E I^-\Bigr] ,
\end{equation}
where the last bracket uses $\beta w_1(p+w_0)/(w_0+\beta w_1)=p-w_0(p-\beta w_1)/(w_0+\beta w_1)$.

\hd{Step 2: The role of the premium.}For a number $b\ge\beta$, consider the right side of \eqref{eq:joint-var} with $b$ in place of $\beta$ except in the costs $\beta\,\E u_t$ and $(p-\beta w_1)\,\E I^-$, that is,
\begin{equation}\label{eq:jvright}
 \Bigl[1+b-\frac34(w_0+bw_1)\Bigr]\,w_0\Bigl[w_1\,\beta\,\E u_t+p\,\E I^--\frac{w_0}{w_0+bw_1}\,(p-\beta w_1)\,\E I^-\Bigr] .
\end{equation}
Both factors of this expression are nonnegative and nondecreasing in $b$, because the first equals $1-3w_0/4+(1-3w_1/4)\,b$, where $w_1\le1$, and, in the second, the ratio $w_0/(w_0+bw_1)$ is at most one, is nonincreasing in $b$, and multiplies the nonnegative term $(p-\beta w_1)\,\E I^-$, which the bracket subtracts. Hence, \eqref{eq:joint-var} remains valid when \eqref{eq:jvright} with any $b\ge\beta$ replaces its right side.

\hd{Step 3: Low premiums.}Suppose $\beta\le2$. By Step 2, \eqref{eq:joint-var} holds with \eqref{eq:jvright} at $b=2$ as its right side, where the first factor equals $(3/4)(4-w_0-2w_1)$, and the second bracket equals $w_1\,\beta\,\E u_t+[2w_1/(w_0+2w_1)]\,[(p-\beta)\,\E I^-+(1+w_0/2)\,\beta\,\E I^-]$, because $p-w_0(p-\beta w_1)/(w_0+2w_1)=2w_1(p+\beta w_0/2)/(w_0+2w_1)$. The coefficients of $\beta\,\E u_t$ and of the last bracket are, therefore,
\[
 \frac34w_0w_1(4-w_0-2w_1)\le\frac32w_0\Bigl(1-\frac{w_0}4\Bigr)^2\qquad\text{and}\qquad \frac{3w_0w_1(4-w_0-2w_1)}{2(w_0+2w_1)}\le3w_0\Bigl(1-\frac{\sqrt{w_0}}2\Bigr)^2 ,
\]
where the first bound uses $2w_1(4-w_0-2w_1)\le(4-w_0)^2/4$ and the second uses $(w_0+2w_1)+4w_0/(w_0+2w_1)\ge4\sqrt{w_0}$, both by the inequality between the arithmetic and geometric means. Both bounds are at most $8\sqrt{w_0}/9$ for $0\le w_0\le1$, because $(3/2)\sqrt{w_0}(1-w_0/4)^2$ is largest at $w_0=4/5$, where it equals $(24/25)\sqrt{4/5}<8/9$, and $3\sqrt{w_0}(1-\sqrt{w_0}/2)^2$ is largest at $w_0=4/9$, where it equals $8/9$. Since $8\sqrt{w_0}/9\le.4+w_0/2$, again by the inequality between the two means, \eqref{eq:joint-var} gives
\[
 (1-\vartheta)\Bigl(1-\frac{w_0}2\Bigr)^2<\Bigl(.4+\frac{w_0}2\Bigr)\Bigl[\beta\,\E u_t+(p-\beta)\,\E I^-+\Bigl(1+\frac{w_0}2\Bigr)\beta\,\E I^-\Bigr].
\]
By \eqref{eq:costid}, the last bracket equals $\kappa-\vartheta+(1+\kappa+w_0/2)\,\beta\,\E I^-$. By \eqref{eq:thetaA}, $w_0/2<\vartheta/(1+\vartheta)$, so the left side exceeds $(1-\vartheta)/(1+\vartheta)^2$, and the right side is below $[.4+\vartheta/(1+\vartheta)]\,[\kappa-\vartheta+(1+\kappa+\vartheta/(1+\vartheta))\,\beta\,\E I^-]$. Multiplying by $(1+\vartheta)^2/(1-\vartheta)$ and using $(1+\vartheta)[.4+\vartheta/(1+\vartheta)]=.4+1.4\vartheta$ gives
\begin{equation}\label{eq:cap-second}
 1<(1+\vartheta)(.4+1.4\vartheta)\,\frac{\kappa-\vartheta+[1+\kappa+\vartheta/(1+\vartheta)]\,\beta\,\E I^-}{1-\vartheta}.
\end{equation}
Since $\vartheta/(1+\vartheta)<1/2$ and $\kappa=3/4$, we have $[1+\kappa+\vartheta/(1+\vartheta)]/(4-\kappa^2)<(9/4)(16/55)<2/3$, so \eqref{eq:phibound} gives $[1+\kappa+\vartheta/(1+\vartheta)]\,\beta\,\E I^-\le(2/3)(3/4-\vartheta)^2$. Hence, the right side of \eqref{eq:cap-second} is at most
\[
  (1+\vartheta)\Bigl[1+\frac23\Bigl(\frac34-\vartheta\Bigr)\Bigr]\cdot(.4+1.4\vartheta)\frac{3/4-\vartheta}{1-\vartheta}
 \le \frac{169}{96}\bigl(2.15-\sqrt{2.52}\bigr)<1 ,
\]
where the first factor equals $(2/3)(1+\vartheta)(9/4-\vartheta)\le(2/3)(13/8)^2$, the second equals $2.15-[1.4(1-\vartheta)+.45/(1-\vartheta)]\le2.15-2\sqrt{.63}$, both by the inequality between the two means, and the product is below one because $\sqrt{2.52}>1.587$ and $(169/96)(.563)<.992$. This bound contradicts \eqref{eq:cap-second}, so $B_\CBS\le(11/7)C_0$ if $\beta\le2$, which is the first of the two cost conditions of the lemma.

\hd{Step 4: Moderate backlog costs.}Suppose $2<\beta<p\le2(1+\beta)$. Since $(p-\beta)\,\E u_t>\alpha C_0$, we have $\kappa-\delta=\beta\,\E u_t/(\alpha C_0)>\beta/(p-\beta)\ge\beta/(\beta+2)>1/2$, so $\vartheta\le \delta<1/4$ and $\kappa-\delta\le3/4-\vartheta$. Solving $\kappa-\delta>\beta/(\beta+2)$ for $\beta$ gives $1+\beta<(1+\kappa-\delta)/(1-\kappa+\delta)\le(7/4-\vartheta)/(1/4+\vartheta)$, and $(1+\vartheta)(7/4-\vartheta)\le121/64<2$, so $(1+\beta)(1+\vartheta)<2/(1/4+\vartheta)$. In \eqref{eq:jvright} at $b=\beta$, $w_0+\beta w_1\ge\beta w_1$ and $\beta>2$ give $3(w_0+\beta w_1)\ge2(1+\beta)w_1$, so the first factor times $w_1$ is at most $(1+\beta)w_1(1-w_1/2)\le(1+\beta)/2$, and the first factor is at most $1+\beta$. Dropping the term that the second bracket subtracts, the right side of \eqref{eq:joint-var} is, therefore, at most $(1+\beta)w_0[\beta\,\E u_t/2+p\,\E I^-]$. By \eqref{eq:costid} and \eqref{eq:normalized}, $\beta\,\E u_t/2+p\,\E I^-=\kappa-\vartheta+(1+\kappa)\,\beta\,\E I^--(\kappa-\delta)(1+\beta\,\E I^-)/2$, and \eqref{eq:phibound} gives $\beta\,\E I^-\le\kappa(\delta-\vartheta)<(3/4)(1/4-\vartheta)$, so $\beta\,\E u_t/2+p\,\E I^-<3/4-\vartheta+(3/2)(1/4-\vartheta)-1/4=7/8-5\vartheta/2$, where we used $(7/4)(3/4)<3/2$ and $\kappa-\delta>1/2$. By \eqref{eq:thetaA}, the left side of \eqref{eq:joint-var} is more than $(1-\vartheta)/(1+\vartheta)^2$, and its right side is less than $2(1+\beta)\vartheta(7/8-5\vartheta/2)/(1+\vartheta)$. Multiplying by $(1+\vartheta)^2$ and using the bound on $(1+\beta)(1+\vartheta)$ gives $(1-\vartheta)(1/4+\vartheta)<4\vartheta(7/8-5\vartheta/2)$, that is, $1-11\vartheta+36\vartheta^2<0$, which is impossible, because the discriminant $121-144$ is negative. This proves the second bound of Lemma~\ref{lem:volume}.\Halmos

\subsection{A Single Decision for Consecutive Blocks}\label{app:products}

We derive a restriction on tests that run through many blocks. Keep the setting and notation of Section~\ref{app:pair}, with any $1/2\le\alpha<1$ and a test whose payoff exceeds $(1+\alpha)C_0$. The decision $\chi$ is the same for all blocks of a path, so a test that gains on its surplus paths needs favorable outcomes on their consecutive blocks. We measure how long such outcomes persist by multiplying bounded scores of consecutive blocks. Five steps lead to the bound \eqref{eq:joint-sum}, which Appendix~\ref{app:price} uses.

\hd{Step 1: A symmetric start.}Let $T_0$ be uniform on $\{0,\ldots,L\}$, independent of the test and of $U$, and start the blocks at $T:=T_0+U$. The date $T_0$ makes the start symmetric, so that \eqref{eq:mirror} applies, and it limits the shortage mass of the paths that start a block, which Step 4 uses. With this $T_0$, keep the fractions $w_0$ and $w_1$, the limits in \eqref{eq:limits}, and the clipped gains of Steps 3 and 4 of Section~\ref{app:pair}. Since $T_0$ is stochastically larger than $U$, \eqref{eq:required} with the start $T_0$ gives $\E\zeta_{T_0}<\vartheta$. The start $T$ is also stochastically larger than $U$, and it has the distribution of $2L-1-T$, because $T_0$ and $L-T_0$ have the same distribution, as do $U$ and $L-1-U$. Hence, \eqref{eq:mirror} gives $\E\zeta_T=\E[\zeta_T+\zeta_{2L-1-T}]/2\ge\zeta_L/2\ge0$, and \eqref{eq:required} gives $1<\RR(T)\le(1+\vartheta)\av{(1-\chi)N_T}$. We write $\varepsilon:=(1+\vartheta)\av{(1-\chi)N_T}-1>0$ for the excess of this bound over the required gain. The counting argument for \eqref{eq:blocks} gives $\E[N_T\mid T_0,\text{test path}]=(\tau-T_0)^+/L=[\tau-(\tau\wedge T_0)]/L$. Averaging and using the two time constraints in \eqref{eq:test} gives $\av{N_T}=\av\tau/L-(w_0+\beta w_1)\le1+\beta-(w_0+\beta w_1)$ and $\av{(1-\chi)N_T}=\av{(1-\chi)\tau}/L-w_0\le1-w_0$. The second bound means that $1+\varepsilon\le(1+\vartheta)(1-w_0)$, that is, $(1+\vartheta)w_0\le\vartheta-\varepsilon$.

\hd{Step 2: Scores.}In this section, we clip the gains at the upper limit $(1+p)\,\E I^-+(w_0+\beta w_1)\,\E u_t$ in place of $\Gamma_+$, which Step 4 of Section~\ref{app:pair} allows because this limit is at least $\Gamma_+$, as $w_0\le1$. This limit is positive, because $\E u_t>0$ and $w_0+\beta w_1>0$, as the test observes at least one demand with positive probability. We write this limit as $(1-\vartheta)/\gamma$, that is, $\gamma:=(1-\vartheta)/[(1+p)\,\E I^-+(w_0+\beta w_1)\,\E u_t]$. The bounds $\E\zeta_{T_0}<\vartheta$ and $(1+\vartheta)(1-w_0)\ge1+\varepsilon$ from Step 1 give $\Gamma_-=(1-w_0)(1+\vartheta)-\E\zeta_{T_0}>(1-w_0)(1+\vartheta)-\vartheta\ge1-\vartheta+\varepsilon$. Hence, $\Gamma_->0$, as Step 4 of Section~\ref{app:pair} requires, and
\begin{equation}\label{eq:thetalam}
 \frac{1-w_0}{\Gamma_-}<\frac{1-w_0}{(1-w_0)(1+\vartheta)-\vartheta}\le\frac{1+\varepsilon}{(1+\vartheta)(1-\vartheta+\varepsilon)} ,
\end{equation}
where the last inequality holds because the middle ratio decreases in $1-w_0$, which is at least $(1+\varepsilon)/(1+\vartheta)$. We assign to block $i$ the score
\begin{equation}\label{eq:score}
 \psi_i:=1-(1-\bar\psi)\Bigl(1+\frac{V_i}{\Gamma_-}\Bigr),\qquad\text{where}\qquad
 \bar\psi:=\frac{1-\vartheta}{(1-\vartheta)(1+\gamma)+\gamma\varepsilon} .
\end{equation}
A block with a large clipped gain has a low score, and each score has the conditional mean $\bar\psi$ at the start of its block, because $\E_iV_i=0$. Since $-\Gamma_-\le V_i\le(1-\vartheta)/\gamma$, each score is at most one and at least $1-(1-\bar\psi)[1+(1-\vartheta)/(\gamma\Gamma_-)]$, which is nonnegative because $(1-\bar\psi)(1-\vartheta)/(\gamma\bar\psi)=1-\vartheta+\varepsilon<\Gamma_-$. Set $\psi_i:=\bar\psi$ for $i>N_T$. We write $\omega:=1-\bar\psi(1+\gamma)=\gamma\varepsilon/[(1-\vartheta)(1+\gamma)+\gamma\varepsilon]\ge0$ for the shortfall of $\bar\psi(1+\gamma)$ from one, which vanishes if $\varepsilon=0$. By \eqref{eq:score}, $1-\bar\psi=\gamma(1-\vartheta+\varepsilon)/[(1-\vartheta)(1+\gamma)+\gamma\varepsilon]$, so
\begin{equation}\label{eq:psiomega}
 (1-\bar\psi)\,\varepsilon=(1-\vartheta+\varepsilon)\,\omega .
\end{equation}

\hd{Step 3: Scores on shortage paths.}We show that the scores are close to one on shortage paths, in the sense that
\begin{equation}\label{eq:joint-loss}
 \Bigl\langle(1-\chi)\sum_{i=1}^{N_T}(1-\psi_i)\Bigr\rangle
 \le\frac{(1-\bar\psi)(1-w_0)}{\Gamma_-}\bigl[1+\varepsilon-\RR(T)\bigr]<\frac{(1+\varepsilon)\,\omega}{1+\vartheta} .
\end{equation}
By \eqref{eq:score}, $1-\psi_i=(1-\bar\psi)(1+V_i/\Gamma_-)$, and $\av{(1-\chi)\sum_iV_i}=-\av{\chi\sum_iV_i}$, because each $V_i$ has conditional mean zero. Summing \eqref{eq:joint-gain} over the blocks gives $\av{\chi\sum_iV_i}\ge(1-w_0)\RR(T)-\E\zeta_{T_0}\av{(1-\chi)N_T}$. The left side of \eqref{eq:joint-loss} is, therefore, at most $(1-\bar\psi)[(\Gamma_-+\E\zeta_{T_0})\av{(1-\chi)N_T}-(1-w_0)\RR(T)]/\Gamma_-$, which equals the middle expression, since $\Gamma_-+\E\zeta_{T_0}=(1-w_0)(1+\vartheta)$ and $(1+\vartheta)\av{(1-\chi)N_T}=1+\varepsilon$. The last inequality in \eqref{eq:joint-loss} holds because $\RR(T)>1$, so the middle expression is less than $(1-\bar\psi)\,\varepsilon\,(1-w_0)/\Gamma_-$, which is less than $(1+\varepsilon)\,\omega/(1+\vartheta)$ by \eqref{eq:thetalam} and \eqref{eq:psiomega}.

\hd{Step 4: Products of consecutive scores.}Fix an integer $j\ge1$, and, for each block $i\le N_T$, form the product $\psi_i\psi_{i+1}\cdots\psi_{i+j-1}$ of $j$ consecutive scores. Whether $i\le N_T$ is known at the start of block $i$, and each score has the conditional mean $\bar\psi$ at the start of its block, or equals $\bar\psi$ after stopping, so repeated conditioning gives $\av{\sum_{i=1}^{N_T}\prod_{k=i}^{i+j-1}\psi_k}=\bar\psi^{\,j}\av{N_T}$.
For a lower bound, keep only the shortage paths. A product of numbers in $[0,1]$ is at least one minus the sum of their shortfalls from one. The shortfall $1-\psi_k$ of a block $k\le N_T$ enters at most $j$ products. A product that contains $i'\ge1$ scores of blocks after stopping has the factor $\bar\psi^{\,i'}$, which lowers the product by at most $1-\bar\psi^{\,i'}$, and, for each $i'=1,\ldots,j-1$, at most one product on a path contains exactly $i'$ such scores. On every path, the sum of the products is, therefore, at least $N_T-j\sum_{i\le N_T}(1-\psi_i)-\ind_{\{N_T>0\}}\sum_{i=1}^{j-1}(1-\bar\psi^{\,i})$. The shortage mass of $\{N_T>0\}$ satisfies $\av{(1-\chi)\ind_{\{N_T>0\}}}\le\av{(1-\chi)\min\{\tau,L\}}/L\le2w_0\le2(\vartheta-\varepsilon)/(1+\vartheta)$, where the first inequality averages over $U$ as in \eqref{eq:blocks}, the second holds because $\tau\wedge T_0\ge(T_0/L)\min\{\tau,L\}$ and $\E T_0=L/2$, and the third is the last bound of Step 1. Averaging over the shortage paths, multiplying by $1+\vartheta$, and using $(1+\vartheta)\av{(1-\chi)N_T}=1+\varepsilon$ and \eqref{eq:joint-loss}, we obtain
\begin{equation}\label{eq:prodlower}
 (1+\vartheta)\,\bar\psi^{\,j}\av{N_T}>(1+\varepsilon)(1-j\omega)-2(\vartheta-\varepsilon)\sum_{i=1}^{j-1}(1-\bar\psi^{\,i}) .
\end{equation}

\hd{Step 5: The number of blocks.}We show that, if $2(j-1)\vartheta\le1$, and $\vartheta\le3/7$ for $j=2$,
\begin{equation}\label{eq:joint-products}
 (1+\vartheta)\av{N_T}>[1-2(j-1)\vartheta](1+\gamma)^j+2\vartheta\sum_{i=1}^{j-1}(1+\gamma)^i .
\end{equation}
Multiplied by $\bar\psi^{\,j}$, the right side is what \eqref{eq:prodlower} gives at $\varepsilon=0$, where $\omega=0$ and $\bar\psi(1+\gamma)=1$, and we verify that a positive $\varepsilon$ does not weaken it. The first coefficient is nonnegative by the condition on $j$, and $\bar\psi(1+\gamma)=1-\omega$ lies in $(0,1]$, so multiplying the right side of \eqref{eq:joint-products} by $\bar\psi^{\,j}$ gives
\[
 [1-2(j-1)\vartheta](1-\omega)^j+2\vartheta\sum_{i=1}^{j-1}\bar\psi^{\,j-i}(1-\omega)^i
 \le[1-2(j-1)\vartheta](1-\omega)^j+2\vartheta\Bigl[j-1-\sum_{i=1}^{j-1}(1-\bar\psi^{\,i})\Bigr].
\]
It suffices that the right side of this display is at most that of \eqref{eq:prodlower}, that is, collecting terms,
\begin{equation}\label{eq:suff}
 [1-2(j-1)\vartheta]\bigl[1-(1-\omega)^j\bigr]+\varepsilon\Bigl[1+2\sum_{i=1}^{j-1}(1-\bar\psi^{\,i})\Bigr]\ge j(1+\varepsilon)\,\omega .
\end{equation}
By $1-\bar\psi^{\,i}\ge1-\bar\psi$ and \eqref{eq:psiomega},
\[
 \varepsilon\Bigl[1+2\sum_{i=1}^{j-1}(1-\bar\psi^{\,i})\Bigr]\ge[1+2(j-1)(1-\bar\psi)]\,\varepsilon\ge(2j-1)(1-\bar\psi)\,\varepsilon=(2j-1)(1-\vartheta+\varepsilon)\,\omega .
\]
If $j=1$, the left side of \eqref{eq:suff} is $\omega+\varepsilon\ge(1+\varepsilon)\,\omega$, because $\omega\le1$. If $j\ge2$ and $\vartheta\le1/4$, which holds for every $j\ge3$ by the condition on $j$, the first term of \eqref{eq:suff} is nonnegative, and $(2j-1)(1-\vartheta+\varepsilon)-j(1+\varepsilon)=(j-1)(1+\varepsilon)-(2j-1)\vartheta\ge(2j-3)/4>0$, so \eqref{eq:suff} holds. If $j=2$ and $1/4<\vartheta\le3/7$, then $(1-2\vartheta)\,\omega\le\varepsilon$, because $\omega\le\varepsilon/(1-\vartheta+\varepsilon)$ by \eqref{eq:psiomega} and $1-2\vartheta\le1-\vartheta+\varepsilon$, so the first term of \eqref{eq:suff} is $(1-2\vartheta)\,\omega(2-\omega)\ge[2(1-2\vartheta)-\varepsilon]\,\omega$, and the left side of \eqref{eq:suff} less $2(1+\varepsilon)\,\omega$ is at least $[2(1-2\vartheta)-\varepsilon+3(1-\vartheta+\varepsilon)-2(1+\varepsilon)]\,\omega=(3-7\vartheta)\,\omega\ge0$. This proves \eqref{eq:suff}, and hence \eqref{eq:joint-products}. The right side of \eqref{eq:joint-products} equals $1+\gamma\sum_{i=0}^{j-1}(1-2i\vartheta)(1+\gamma)^i$, because both equal $1+\gamma$ at $j=1$ and increase by $(1-2j\vartheta)\,\gamma(1+\gamma)^j$ from $j$ to $j+1$. With the bound on $\av{N_T}$ in Step 1, \eqref{eq:joint-products} gives
\begin{equation}\label{eq:joint-sum}
 (1+\vartheta)\,[\beta-(w_0+\beta w_1)]>\gamma\sum_{i=0}^{j-1}(1-2i\vartheta)(1+\gamma)^i-\vartheta
\end{equation}
for every integer $j\ge1$ that satisfies the two conditions stated at the start of this step.

\section{The Joint Guarantee at a Large Express Share}\label{app:price}

Section~\ref{app:original} verifies the condition for the dual-index family in Theorem~\ref{thm:main}. To prove Lemma~\ref{lem:joint}, Section~\ref{app:endpoint} bounds from below the express volume that \eqref{eq:envelope} requires, and Section~\ref{app:blocktime} uses the restriction in Appendix~\ref{app:volume} to show that a test does not have the time that such a volume requires.

\subsection{The Dual-Index Bound at the Original Price}\label{app:original}

We show that $G_p(\beta)\ge1-1/\rme$ if $p\le\beta\sqrt{1+\beta}$. By \eqref{eq:weight}, $1-G_p(\beta)=A_p[\beta/(1+\beta)]^\beta=(1-\beta/p)[(\beta+\beta/p)/(\beta+1)]^\beta$, so
\[
 -\log[1-G_p(\beta)]=-\log\Bigl(1-\frac\beta p\Bigr)+\int_{\beta/p}^1\frac{\beta}{\beta+s}\,ds
 \ge1+\frac{\beta^2}{2p^2}-\frac{1-\beta^2/p^2}{2\beta}=1+\frac{(1+\beta)\beta^2/p^2-1}{2\beta},
\]
where the first equality holds because the integral equals $\beta\log[(\beta+1)/(\beta+\beta/p)]$, and the inequality uses $-\log(1-a)\ge a+a^2/2$ at $a=\beta/p$ and $\beta/(\beta+s)\ge1-s/\beta$, by which the integral is at least $1-\beta/p-(1-\beta^2/p^2)/(2\beta)$, so the terms $\beta/p$ cancel. If $p\le\beta\sqrt{1+\beta}$, then $(1+\beta)\beta^2/p^2\ge1$, so the right side is at least one, that is, $G_p(\beta)\ge1-1/\rme$, as the proof of Theorem~\ref{thm:main} requires.

When $p/\beta$ is large, the trial price $\beta$ is not enough, because, as $p/\beta$ grows, $G_p(\beta)$ decreases to $1-(1+1/\beta)^{-\beta}$, which is below $1-1/\rme$ and increases to this value as $\beta$ grows.\footnote{The derivative of $\log(1-\beta/p)+\beta\log(1+1/p)$ with respect to $p$ is $(\beta/p^2)[1/(1-\beta/p)-1/(1+1/p)]>0$, so $1-G_p(\beta)$ increases in $p$. As $p$ grows, it approaches $(1+1/\beta)^{-\beta}$, which decreases to $1/\rme$ as $\beta$ grows.} A higher trial price then helps only if the express share is small. For example, at $\beta=6$ and $p=50$, raising the trial price from $6$ to $10$ reduces the ratio in \eqref{eq:envelope} from $1.647$ to $1.543$ if this share is $.20$, whereas the ratio stays above $\rme/(\rme-1)$ at every price between $\beta$ and $p$ if the share is $.30$, the case of Lemma~\ref{lem:joint}.

\subsection{The Express Volume Required by the Price Comparison}\label{app:endpoint}

\proof{Proof of Lemma~\ref{lem:joint}.} Suppose, for contradiction, that the minimum in \eqref{eq:envelope} exceeds $\rme/(\rme-1)$ and that $B_\CBS>[\rme/(\rme-1)]C_0$. We use Appendix~\ref{app:volume} with $\alpha:=1/(\rme-1)$, which lies in $[1/2,1)$, satisfies $1+\alpha=\rme/(\rme-1)$, and gives $\kappa=\rme-2\in(.718,.72)$, together with the test, the unit of quantity, and the quantities $\vartheta$ and $\delta$ fixed there. The proof has eight steps, four of them in Section~\ref{app:blocktime}.

\hd{Step 1: The most restrictive price.}By assumption, the ratio in \eqref{eq:envelope} exceeds $1+\alpha$ at every price $\eta$ between $\beta$ and $p$, that is, $1+(\eta-\beta)\,\E u_t/C_0>(1+\alpha)\,G_p(\eta)$. Multiply both sides by $\beta/\eta$. Since $\beta\,\E u_t/C_0=1-\E g_p(I)/C_0=1-\alpha(1+\delta)$ by \eqref{eq:c0} and \eqref{eq:ratios}, the left side becomes $\beta/\eta+(1-\beta/\eta)[1-\alpha(1+\delta)]=1-\alpha(1+\delta)(1-\beta/\eta)$, and, by \eqref{eq:weight}, the right side becomes $(1+\alpha)\{1-A_p[\eta/(1+\eta)]^\beta\}$. Rearranging, dividing by $\alpha[\eta/(1+\eta)]^\beta$, and using $(1+\alpha)/\alpha=\rme$ gives
\begin{equation}\label{eq:transformed}
 \rme A_p>\Bigl(1+\frac1\eta\Bigr)^{\beta}\Bigl[2+\delta-\frac{\beta(1+\delta)}{\eta}\Bigr].
\end{equation}
The derivative of the right side with respect to $1/\eta$ is $\beta(1+1/\eta)^{\beta-1}[1-(1+\beta)(1+\delta)/\eta]$, which changes from positive to negative as $1/\eta$ increases, so the right side is largest at the price $\eta=(1+\beta)(1+\delta)$, at which the derivative is zero, and \eqref{eq:transformed} is most restrictive there.

\hd{Step 2: The restriction at this price.}We first verify that $\beta<(1+\beta)(1+\delta)<p$. By Step 1 of Section~\ref{app:pair}, $\beta/(p-\beta)<\kappa-\delta<\kappa<1$ and $\delta>0$, so $(1+\beta)(1+\delta)>\beta$. Moreover, $\beta/p<1/2$ and $(\beta/p)\,\delta<(\kappa-\delta)\delta\le\kappa^2/4<1/6$, so $(\beta/p)(1+\delta)<2/3<\beta/(1+\beta)$ for $\beta>2$, that is, $(1+\beta)(1+\delta)<p$. At $\eta=(1+\beta)(1+\delta)$, we have $\beta(1+\delta)/\eta=\beta/(1+\beta)=1-1/(1+\beta)$, so the bracket in \eqref{eq:transformed} equals $1+\delta+1/(1+\beta)=(1+\delta)(1+1/\eta)$, and the inequality becomes $(1+\delta)(1+1/\eta)^{1+\beta}<\rme A_p$. Take logarithms, and use $\log A_p=\log(1-\beta/p)+\beta\log(1+1/p)\le\log(1-\beta/p)+\beta/p\le-\beta^2/(2p^2)$ and $\log(1+1/\eta)\ge1/(\eta+1/2)$. These two bounds give $\log(1+\delta)+1/[1+\delta+1/(2+2\beta)]<1-\beta^2/(2p^2)$. Multiplying by $1+\delta$, subtracting $\delta$, and multiplying by $2(1+\delta)$ gives the second inequality in
\begin{equation}\label{eq:joint-trial}
 \frac{(1+\delta)\delta^2}{1+\delta/3}\le2(1+\delta)\bigl[(1+\delta)\log(1+\delta)-\delta\bigr]<\frac{1}{1+\beta+1/[2(1+\delta)]}-\frac{(1+\delta)^2\beta^2}{p^2} ,
\end{equation}
where the first inequality is the Jensen inequality applied to $(1+\delta)\log(1+\delta)-\delta=\int_0^\delta(\delta-s)/(1+s)\,ds$, as the weight $\delta-s$ has the mass $\delta^2/2$ and the mean $\delta/3$, and $1/(1+s)$ is convex.

\hd{Step 3: A lower bound on the express volume.}The left side of \eqref{eq:joint-trial} increases in $\delta$ and equals $9/28>4/13$ at $\delta=1/2$, whereas the right side is below $1/(3+1/4)=4/13$, because $\beta>2$ and $\delta<1$. Hence, $\delta<1/2$, so $1/[2(1+\delta)]>1/3$ and $1+\beta+1/[2(1+\delta)]>\beta+4/3$. Then, \eqref{eq:joint-trial} gives
\[
 \Bigl(\beta+\frac43\Bigr)\Bigl[\frac{(1+\delta)\delta^2}{1+\delta/3}+\frac{(1+\delta)^2\beta^2}{p^2}\Bigr]<1 ,
 \qquad\text{so}\qquad
 \beta\Bigl[\frac{(1+\delta)\delta^2}{1+\delta/3}+\frac{(1+\delta)^2\beta^2}{p^2}\Bigr]<1-\frac{4(1+\delta)\delta^2}{3(1+\delta/3)} ,
\]
where the second inequality drops the nonnegative term $(4/3)(1+\delta)^2\beta^2/p^2$ from the left side. The right side of the second inequality is positive, because its left side is. Dividing by $\beta$ times this right side, multiplying the numerator and the denominator by $1+\delta/3$, multiplying by $\kappa-\delta$, and using $(\kappa-\delta)/\beta=\E u_t/(1+\beta\,\E I^-)$ from \eqref{eq:normalized} gives
\begin{equation}\label{eq:zetalow}
 \frac{\E u_t}{1+\beta\,\E I^-}>\frac{(\kappa-\delta)(1+\delta)^2}{1+\delta/3-4(1+\delta)\delta^2/3}\Bigl[\frac{\delta^2}{1+\delta}+\Bigl(1+\frac \delta3\Bigr)\frac{\beta^2}{p^2}\Bigr]
 \ge\kappa\Bigl(\frac{\delta^2}{1+\delta}+\frac{\beta^2}{p^2}\Bigr),
\end{equation}
where the last inequality uses $(\kappa-\delta)(1+\delta)^2\ge\kappa[1+\delta/3-4(1+\delta)\delta^2/3]$ for $0\le \delta\le1/2$.\footnote{The difference of the two sides is $\delta[(5\kappa/3-1)-(2-7\kappa/3)\delta-(1-4\kappa/3)\delta^2]$. Since $\kappa<3/4$, the bracket decreases in $\delta$, and it equals $19\kappa/6-9/4$ at $\delta=1/2$, which is positive, because $\kappa>.718$.}

\hd{Step 4: The volume and the mean backlog.}Multiply \eqref{eq:zetalow} by $1+\beta\,\E I^-$. By \eqref{eq:normalized}, $(1+\beta\,\E I^-)\delta=\vartheta+(p-\beta)\,\E I^-$, and $\delta/(1+\delta)\ge\vartheta/(1+\vartheta)$, because $\delta\ge\vartheta$. Hence, $(1+\beta\,\E I^-)\delta^2/(1+\delta)\ge\vartheta^2/(1+\vartheta)+(p-\beta)\,\E I^-\,\delta/(1+\delta)$, and
\[
 \E u_t-\frac{\kappa\vartheta^2}{1+\vartheta}>\kappa\Bigl[\frac{(p-\beta)\,\E I^-\,\delta}{1+\delta}+(1+\beta\,\E I^-)\frac{\beta^2}{p^2}\Bigr]
 \ge\frac{2\kappa(p-\beta)\,\E I^-\,\beta/p}{\sqrt{1+\delta}}\ge\frac{2\kappa\beta\,\E I^-}{1+\kappa}\ge\frac38\Bigl(1+\frac\beta\alpha\Bigr)\E I^- ,
\]
where the second inequality is the inequality between the arithmetic and geometric means together with $(1+\beta\,\E I^-)\delta\ge(p-\beta)\,\E I^-$, the third holds because $p/(p-\beta)=1+\beta/(p-\beta)<1+\kappa-\delta$ and $\sqrt{1+\delta}\,(1+\kappa-\delta)\le(1+\delta/2)(1+\kappa-\delta)\le1+\kappa$, and the last uses $1+\beta/\alpha=(1/\beta+1+\kappa)\beta\le(1+\kappa+1/2)\beta\le2.22\beta$, which holds because $\beta>2$ and $\kappa<.72$, and $2\kappa/(1+\kappa)>.835>(3/8)(2.22)$. We write $\rho:=(1+\beta/\alpha)\,\E I^-/\E I^+$ for this multiple of the ratio of mean backlog to mean surplus, so that $(1+\beta/\alpha)\,\E I^-=(1+\vartheta)\rho$. Adding $(1+\beta)\,\E I^-$ to \eqref{eq:costid} and using $1+\beta+\kappa\beta=1+\beta/\alpha$ gives the identity in \eqref{eq:joint-strip}. With \eqref{eq:phibound}, $1+\beta/\alpha\le2.22\beta$, and $2.22/(4-.72^2)<.64$, we obtain
\begin{equation}\label{eq:joint-strip}
\begin{aligned}
 &\beta\,\E u_t+(1+p)\,\E I^-=\kappa-\vartheta+(1+\vartheta)\rho,\qquad 0\le(1+\vartheta)\rho\le.64(\kappa-\vartheta)^2,\\
 &\frac{\kappa\vartheta^2}{1+\vartheta}+\frac{3(1+\vartheta)\rho}8<\E u_t\le\frac{\kappa-\vartheta}{2},
\end{aligned}
\end{equation}
where the last bound on $\E u_t$ holds because $\beta\,\E u_t\le\kappa-\vartheta$ by \eqref{eq:phibound} and $\beta>2$.

\subsection{The Time Required by the Stopping Test}\label{app:blocktime}

We continue with the date $T_0$, the fractions $w_0$ and $w_1$, and the ratio $\gamma$ of Section~\ref{app:products}. By the definition of $\gamma$, $(1+p)\,\E I^-=(1-\vartheta)/\gamma-(w_0+\beta w_1)\,\E u_t$, so the left side of the identity in \eqref{eq:joint-strip} is
\begin{equation}\label{eq:Dscore}
 \beta\,\E u_t+(1+p)\,\E I^-=\frac{1-\vartheta}{\gamma}+[\beta-(w_0+\beta w_1)]\,\E u_t .
\end{equation}
The first term on the right side is large if $\gamma$ is small, and the second is large if $\gamma$ is large, because \eqref{eq:joint-sum} then requires a large $\beta-(w_0+\beta w_1)$. We show that their sum exceeds the value $\kappa-\vartheta+(1+\vartheta)\rho$ in \eqref{eq:joint-strip} at every $\gamma$. The comparison reduces to bounds that $\kappa=\rme-2$ satisfies.

\hd{Step 5: One block.}By \eqref{eq:joint-sum} with $j=1$, $(1+\vartheta)[\beta-(w_0+\beta w_1)]>\gamma-\vartheta$. Since $\E u_t>0$, \eqref{eq:Dscore} and the identity in \eqref{eq:joint-strip} give
\begin{equation}\label{eq:oneblock}
 \kappa-\vartheta+(1+\vartheta)\rho>\frac{1-\vartheta}{\gamma}+\frac{(\gamma-\vartheta)\,\E u_t}{1+\vartheta}.
\end{equation}
We first show that $\gamma>1$. For $\gamma\le1$, the right side of \eqref{eq:oneblock} decreases in $\gamma$, because its derivative $-(1-\vartheta)/\gamma^2+\E u_t/(1+\vartheta)$ is negative, as $\E u_t\le(\kappa-\vartheta)/2<1-\vartheta$. The right side is then at least its value at $\gamma=1$, which is $(1-\vartheta)[1+\E u_t/(1+\vartheta)]\ge1-\vartheta+3(1-\vartheta)\rho/8$, by $\E u_t>3(1+\vartheta)\rho/8$. Comparing with the left side of \eqref{eq:oneblock} gives $1-\kappa<(5+11\vartheta)\rho/8$. This inequality is impossible, because $1-\kappa>.28$, whereas \eqref{eq:joint-strip}, $5+11\vartheta\le(5+6\vartheta)(1+\vartheta)$, and $(5+6\vartheta)(\kappa-\vartheta)\le5\kappa$ give $(5+11\vartheta)\rho/8\le.08(5+6\vartheta)(\kappa-\vartheta)^2\le.4\kappa^2<.21$. Hence, $\gamma>1$, which Steps 7 and 8 use.

We next show that $\vartheta<3/7$. Suppose $\vartheta\ge3/7$, and note that $\vartheta\le \delta<1/2$. Since $\E u_t>\kappa\vartheta^2/(1+\vartheta)$ by \eqref{eq:joint-strip}, \eqref{eq:oneblock} and the inequality between the two means give
\[
 \kappa-\vartheta+(1+\vartheta)\rho>\frac{1-\vartheta}\gamma+\frac{\kappa\vartheta^2(\gamma-\vartheta)}{(1+\vartheta)^2}\ge\frac{2\vartheta\sqrt{\kappa(1-\vartheta)}}{1+\vartheta}-\frac{\kappa\vartheta^3}{(1+\vartheta)^2} ,
\]
that is, $\kappa+(1+\vartheta)\rho>2\vartheta\sqrt{\kappa(1-\vartheta)}/(1+\vartheta)+[1-\kappa\vartheta^2/(1+\vartheta)^2]\,\vartheta$. The ratio $\vartheta\sqrt{1-\vartheta}/(1+\vartheta)$ increases on $[3/7,1/2]$, because its logarithmic derivative $1/[\vartheta(1+\vartheta)]-1/[2(1-\vartheta)]$ is at least $1/3$, and $\vartheta/(1+\vartheta)<1/3$, so the right side is at least $(6/5)\sqrt{\kappa/7}+(3/7)(1-\kappa/9)>.778$. Since $(1+\vartheta)\rho\le.64(\kappa-3/7)^2<.055$, we get $\kappa>.723$. This contradiction with $\kappa<.72$ proves $\vartheta<3/7$, so, in the next step, \eqref{eq:joint-sum} holds for $j=2$ as well, because its second condition on $j$ is met.

\hd{Step 6: Consecutive blocks.}Let $\mathcal S(\vartheta):=\gamma\sum_{i\ge0}(1-2i\vartheta)^+(1+\gamma)^i-\vartheta$. Apply \eqref{eq:joint-sum} with the largest $j$ such that $2(j-1)\vartheta\le1$, which Step 5 of Section~\ref{app:products} allows, because $\vartheta<3/7$. The terms with $i\le j-1$ are then the positive terms of the sum in $\mathcal S(\vartheta)$, so $(1+\vartheta)[\beta-(w_0+\beta w_1)]>\mathcal S(\vartheta)$, and $\mathcal S(\vartheta)\ge \gamma-\vartheta>0$. Substituting this bound into \eqref{eq:Dscore}, and using \eqref{eq:joint-strip} for the left side of \eqref{eq:Dscore} and to bound $\E u_t/(1+\vartheta)$ from below, gives
\begin{equation}\label{eq:joint-quad}
 \kappa-\vartheta+(1+\vartheta)\rho>\frac{1-\vartheta}{\gamma}+\Bigl[\frac{\kappa\vartheta^2}{(1+\vartheta)^2}+\frac{3\rho}8\Bigr]\mathcal S(\vartheta) .
\end{equation}
We show that \eqref{eq:joint-quad} cannot hold. Fix $\gamma>1$, $\rho\ge0$, and an integer $j\ge1$, and regard both sides of \eqref{eq:joint-quad} as functions of $\vartheta$ for $1/(2j+2)\le\vartheta\le1/(2j)$. On this interval, the positive terms of $\mathcal S$ are those with $i\le j$, so $\mathcal S$ is affine in $\vartheta$, with the constant term $\gamma\sum_{i=0}^j(1+\gamma)^i$ and the slope $-[1+2\gamma\sum_{i=0}^ji(1+\gamma)^i]$. The weights $(1+\gamma)^i$ increase in $i$, so their mean index is at least $j/2$, and the slope is at most $-j$ times the constant term. Differentiating twice, therefore, gives
\begin{align*}
 \frac{(1+\vartheta)^4}2\,\Bigl[\frac{\vartheta^2\mathcal S(\vartheta)}{(1+\vartheta)^2}\Bigr]''
 &=(1-2\vartheta)\,\gamma\sum_{i=0}^j(1+\gamma)^i-3\vartheta\Bigl[1+2\gamma\sum_{i=0}^ji(1+\gamma)^i\Bigr]\\
 &\le\bigl[1-(3j+2)\vartheta\bigr]\,\gamma\sum_{i=0}^j(1+\gamma)^i<0 ,
\end{align*}
where the last inequality holds because $\vartheta\ge1/(2j+2)>1/(3j+2)$. Hence, the right side of \eqref{eq:joint-quad} is concave in $\vartheta$, as its other terms are affine, the left side is affine, and their difference is convex, so, if \eqref{eq:joint-quad} holds at a point of the interval, it holds, with the same $\gamma$ and $\rho$, at one of the two endpoints. By Step 5, $\vartheta<3/7$, so the interval of $j=1$ ends at $3/7$. It remains to show that \eqref{eq:joint-quad} fails at the endpoints $1/(2j)$ with $j\ge3$ for all $\gamma>1$ and $\rho\ge0$, and at $1/4$ and $3/7$ for all $\gamma>1$ and $0\le\rho<.18$. The bound $\rho<.18$ suffices, because $1/4$ and $3/7$ are endpoints only of the intervals $[1/6,1/4]$ and $[1/4,3/7]$, and $\vartheta\ge1/6$ gives $\rho\le.64(.72-1/6)^2/(1+1/6)<.18$ by \eqref{eq:joint-strip}.

\hd{Step 7: The endpoints $1/(2j)$ with $j\ge3$.}Since $\vartheta\le1/6$ and $\gamma>1$, the terms with $i\le2$ give $\mathcal S(\vartheta)\ge1+2(1-2\vartheta)+4(1-4\vartheta)-\vartheta=7-21\vartheta\ge3(1+\vartheta)$. Then, $(3\rho/8)\,\mathcal S(\vartheta)\ge(1+\vartheta)\rho$, so \eqref{eq:joint-quad} gives $\kappa-\vartheta>(1-\vartheta)/\gamma+\kappa\vartheta^2\,\mathcal S(\vartheta)/(1+\vartheta)^2$. At $\vartheta=1/(2j)$, summing the series gives $j\,\mathcal S(\vartheta)+1/2=[(1+\gamma)^{j+1}-1-(j+1)\gamma]/\gamma$. The binomial expansion of the right side has only positive terms, including $\binom{j+1}2\gamma$, $\binom{j+1}3\gamma^2$, and $\binom{j+1}4\gamma^3$. By the inequality between the two means, the first and last of these three sum to at least $2\bigl[\binom{j+1}2\binom{j+1}4\bigr]^{1/2}\gamma^2$. Dividing by $j^3\gamma^2$ and using $1/2\le j^3\gamma^2/54$ gives
\[
 \frac{\mathcal S(\vartheta)}{j^2\gamma^2}\ge\frac16\Bigl(1-\frac1{j^2}\Bigr)+\sqrt{\frac1{12}\Bigl(1-\frac1{j^2}\Bigr)\Bigl(1-\frac1j-\frac2{j^2}\Bigr)}-\frac1{54}>.31 ,
\]
where the last inequality holds because the middle expression increases in $j$ and exceeds $.311$ at $j=3$. Since $j\vartheta=1/2$, substituting this bound into the lower bound on $\kappa-\vartheta$ and using the inequality between the arithmetic and geometric means of three terms gives
\[
 \kappa-\vartheta>\frac{1-\vartheta}{2\gamma}+\frac{1-\vartheta}{2\gamma}+\frac{.31\,\kappa\,\gamma^2}{4(1+\vartheta)^2}
 \ge\Bigl[.523\,\kappa\Bigl(\frac{1-\vartheta}{1+\vartheta}\Bigr)^2\Bigr]^{1/3}.
\]
This inequality is impossible, because the product $(\kappa-\vartheta)^3[(1+\vartheta)/(1-\vartheta)]^2$ decreases in $\vartheta$ on $[0,1/6]$,\footnote{Its logarithmic derivative $-3/(\kappa-\vartheta)+4/(1-\vartheta^2)$ is negative, because $4(\kappa-\vartheta)<3(1-\vartheta^2)$, as $4\kappa<3$ and $4\vartheta\ge3\vartheta^2$.} and it equals $\kappa^3<.523\,\kappa$ at $\vartheta=0$. Hence, \eqref{eq:joint-quad} fails at every one of these endpoints.

\hd{Step 8: The endpoints $1/4$ and $3/7$.}For $1/4\le\vartheta<1/2$, only the terms with $i\le1$ of $\mathcal S$ are positive, so $\mathcal S(\vartheta)=2(1-\vartheta)\gamma+(1-2\vartheta)\gamma^2-\vartheta\ge(6-10\vartheta)\gamma-4+7\vartheta$, by $\gamma^2\ge4\gamma-4$. Substituting this bound into \eqref{eq:joint-quad}, moving the terms without $\gamma$ to the left side, and applying the inequality between the two means to the two remaining terms on the right side gives
\begin{equation}\label{eq:endq}
 \Bigl[\kappa-\vartheta+(1+\vartheta)\rho+(4-7\vartheta)\Bigl(\frac{\kappa\vartheta^2}{(1+\vartheta)^2}+\frac{3\rho}8\Bigr)\Bigr]^2
 >4(1-\vartheta)(6-10\vartheta)\Bigl(\frac{\kappa\vartheta^2}{(1+\vartheta)^2}+\frac{3\rho}8\Bigr).
\end{equation}
The left side is convex in $\rho$, and the right side is affine, so it suffices to show that \eqref{eq:endq} fails at $\rho=0$ and $\rho=.18$. At $\vartheta=1/4$, where $\vartheta/(1+\vartheta)=1/5$, the left side is $(1.09\kappa-1/4+67\rho/32)^2$, which is at most $.29$ at $\rho=0$ and $.84$ at $\rho=.18$, whereas the right side is $.42\kappa+63\rho/16$, which is at least $.30$ and $1.01$, respectively. At $\vartheta=3/7$, where $\vartheta/(1+\vartheta)=3/10$, the left side is $(1.09\kappa-3/7+101\rho/56)^2$, which is at most $.13$ and $.47$, whereas the right side is $(192/49)(.09\kappa+3\rho/8)$, which is at least $.25$ and $.51$. Thus, \eqref{eq:joint-quad} fails at every endpoint, which contradicts Step 6 and proves Lemma~\ref{lem:joint}.\Halmos
\endproof

\section{Individual Families}\label{app:tight}

Section~\ref{app:two} proves parts (i) and (ii) of Theorem~\ref{thm:single} and shows that tailored base-surge and regular-only policies have no performance guarantee of a constant factor. Section~\ref{app:none} proves part (iii).

\subsection{Tightness of the Factor 2 for Capped Base-Surge Policies}\label{app:two}

For Theorem~\ref{thm:single}(ii), we construct instances in which most demands are equal, a few are missing, and a rare spike uses the room that the missing demands leave among the regular orders. The integer $n\ge2$ indexes these instances, and $o(1)$ denotes a quantity that approaches zero as $n$ grows.

\proof{Proof of Theorem~\ref{thm:single}(i) and (ii).} If $\beta\ge p$, a regular-only base-stock policy is optimal by Theorem~\ref{thm:main}, so $C^\star_\CBS=C^\star_\DI=\OPT$. Otherwise, Lemmas~\ref{stop} and~\ref{lem:volume} give $C^\star_\CBS\le B_\CBS\le(2-\beta/p)C_0$ for the stationary counterpart of every policy with finite cost, and $C_0$ is at most the cost of that policy by Lemma~\ref{lem:stationary}. Taking the infimum over policies proves the bound for the capped base-surge family. For the dual-index family, Lemma~\ref{lem:curve} at $\eta=\beta$ and Proposition~\ref{prop:pool} give $C^\star_\DI\le\mathcal L/G_p(\beta)\le\OPT/G_p(\beta)$, where $G_p(\beta)=1-A_p(1+1/\beta)^{-\beta}\ge1-(1+1/\beta)^{-\beta}$ by \eqref{eq:weight}, as $0<A_p<1$. This proves part (i).

For part (ii), let $L_E=0$, $L:=n\lceil\exp(8n^3)\rceil$, $h=1$, $c=L^2$, $p=L^{3/2}$, and $\varepsilon:=1/n^2$, and suppose demand is zero, $\varepsilon$, or $1+\varepsilon$ with probabilities $n^2/L$, $1-n^2/L-1/L^2$, and $1/L^2$. We call these three demands missing, ordinary, and a spike. A window of $L$ periods holds about $n^2$ missing demands, which leave room for $n^2\varepsilon=1$ unit, the amount that a spike requires beyond an ordinary demand. A policy that does not use this room pays about one more per period, whether it carries another unit of stock or expedites one unit after each spike, since $c/L^2=1$. The backlog cost $p$ makes a backlog of one period negligible but a backlog that lasts through the gap prohibitive, because $p/L^2$ is small and $Lp/L^2$ is large. We show that
\begin{equation}\label{eq:spike-family}
 C^\star_\CBS\ge2-o(1)\qquad\text{and}\qquad C^\star_\DI\le1+o(1).
\end{equation}
With part (i), these bounds give $1-o(1)\le C^\star_\CBS/2\le\OPT\le C^\star_\DI\le1+o(1)$, so $\OPT>0$ for large $n$, and $C^\star_\CBS/\OPT$ and $C^\star_\DI/\OPT$ approach $2$ and $1$, respectively. The proof of \eqref{eq:spike-family} has four steps. Step 1 records two calculations. Step 2 shows that a dual-index policy costs at most $1+o(1)$, because the missing demands leave room for almost all of an isolated spike. Steps 3 and 4 show that every capped base-surge policy costs at least $2-o(1)$, because its regular orders nearly cover the ordinary demand, so a spike requires another unit of stock or of express orders.

\hd{Step 1: Two calculations.}Since $\varepsilon n^2=1$, the mean demand is $\mu=\varepsilon(1-n^2/L)+1/L^2=\varepsilon-1/L+1/L^2$. We use the mean demand and the probability of $nL$ consecutive ordinary demands through
\begin{equation}\label{eq:tight-mean}
 L(\varepsilon-\mu)=1-\frac1L,\qquad \Prb(D=\varepsilon)^{nL}\ge\exp(-4n^3)\ge L^{-1/2},
\end{equation}
where the first bound uses $\log(1-a)\ge-2a$ for $0\le a\le1/2$ at $a=n^2/L+1/L^2$, which gives $nL\log\Prb(D=\varepsilon)\ge-2n^3-2n/L\ge-4n^3$, and the second bound holds because $L\ge\exp(8n^3)$.

\hd{Step 2: A dual-index policy.}Consider the dual-index policy with the levels $(z_E,z_R)=(\varepsilon,(L+1)\varepsilon)$, whose spread is $L\varepsilon$. By the induction that follows \eqref{list}, its cumulative regular orders are at least those of any allocation of demands that respects this spread, even one that uses future demands. We allocate $\varepsilon$ to each ordinary demand and to each spike, and, to a spike in period $i$, an additional $\min\{1,\varepsilon M_i\}$ if no other spike occurs within $L-1$ periods of period $i$, where $M_i$ denotes the smallest number of missing demands in a window of $L$ consecutive periods that contains period $i$. For windows that start before the first period, we use independent demands for the earlier periods. The allocation respects the spread, because, in every window of $L$ consecutive periods, the quantities $\varepsilon$ sum to $L\varepsilon$ less $\varepsilon$ times its number of missing demands, at most one spike receives an additional quantity, and this quantity is at most $\varepsilon$ times the number of missing demands in the window.

Only a spike can have an unallocated part, which is at most one if another spike occurs within $L-1$ periods and at most $(1-\varepsilon M_i)^+$ otherwise. Given a spike in period $i$, another spike occurs within $L-1$ periods with probability at most $2/L$. To bound $M_i$, let $N^-_j$ and $N^+_j$ denote the numbers of missing demands among the $j$ periods just before and just after period $i$. A window of $L$ periods that contains period $i$ has $j$ periods before and $L-1-j$ periods after period $i$, for some $0\le j\le L-1$, and it contains $N^-_j+N^+_{L-1-j}$ missing demands. Given the spike, the other demands keep their distribution and their independence, so $N^-_j-jn^2/L$ and $N^+_j-jn^2/L$ are martingales in $j$ whose variances at $j=L-1$ are at most $n^2$. By the Doob maximal inequality \citep[Theorem~4.4.4]{Durrett2019}, the second moment of the largest absolute value of a martingale over $0\le j\le L-1$ is at most four times its variance at $j=L-1$, so the mean of this value is at most $2n$ for each martingale. Since every window contains at least $(L-1)n^2/L$ missing demands less the two largest absolute values, and $\varepsilon n^2=1$, the conditional mean of $(1-\varepsilon M_i)^+$ given a spike in period $i$ is at most $1-(L-1)/L+4n\varepsilon=1/L+4/n$. A spike has probability $1/L^2=1/c$. The express orders equal the demands less the regular orders, so the long-run mean express order is at most the mean unallocated demand per period, which is at most $(1/c)(2/L+1/L+4/n)=(1/c)(3/L+4/n)$.

It remains to bound the cost. The express position is at least $\varepsilon$, so a backlog occurs only in a period with a spike and is at most one, which bounds the mean backlog by $1/L^2$. The express position is the regular level less the last $L$ regular orders, each regular order enters this sum in $L$ periods, and the long-run mean regular order is $\mu$ less the long-run mean express order, so, up to boundary terms that do not affect the average, the mean express position is $(L+1)\varepsilon-L\mu$ plus $L$ times the long-run mean express order, and the mean net inventory is $(L+1)(\varepsilon-\mu)$ plus the same term. Since $g_p(x)=x+(1+p)x^-$ and each express unit costs $c$, the second bound in \eqref{eq:spike-family} holds, because the policy costs at most
\[
 (L+1)(\varepsilon-\mu)+\frac{L+c}c\Bigl(\frac3L+\frac4n\Bigr)+\frac{1+p}{L^2}\le1+\frac1L+2\Bigl(\frac3L+\frac4n\Bigr)+\frac{2}{\sqrt L}=1+o(1),
\]
where the inequality uses $(L+1)(\varepsilon-\mu)\le(L+1)/L$ by \eqref{eq:tight-mean}, $L\le c$, and $1+p\le2L^{3/2}$.

\hd{Step 3: A capped base-surge policy nearly covers the ordinary demand.}If no capped base-surge policy costs at most $3$, the first bound in \eqref{eq:spike-family} holds. Otherwise, consider such a policy with cap $r$ and its stationary counterpart, which satisfies the order rules of Definition~\ref{def:cbs} by the fact at the end of Appendix~\ref{app:stationary}. Since $L_E=0$, its net inventory is $I_t=J_t-D_t$, and, by stationarity, the means $\E I_t$ and $\E q_t^E$ do not depend on the period $t$. The counterpart costs at most $3$, so $\E I_t^+\le3$, $\E I_t^-\le3/p$, and $\E q_t^E\le3/c$. Let $\varepsilon_r:=(\varepsilon-r)^+$ denote the amount by which the cap falls short of an ordinary demand, which is zero for $r=\infty$. By \eqref{eq:balance}, $I_t=I_{t-1}+q_{t-L}^R+q_t^E-D_t$. On the event that the demands of periods $1,\ldots,nL$ are all ordinary, the regular orders that arrive in these periods sum to at most $nLr$ and the demands sum to $nL\varepsilon$, so $nL\varepsilon_r\le I_0^++\sum_{t=1}^{nL}q_t^E+I_{nL}^-$.
The net inventory $I_0$ is determined before period one and is independent of the event, and the conditional mean of each of the other two terms is at most its unconditional mean divided by the probability of the event, which is $\Prb(D=\varepsilon)^{nL}\ge L^{-1/2}$ by \eqref{eq:tight-mean}. Taking expectations given the event gives $nL\varepsilon_r\le3[1+(nL/c+1/p)\sqrt L]=3(1+n/\sqrt L+1/L)$. Thus, $L\varepsilon_r=o(1)$, uniformly over these policies.

\hd{Step 4: A spike requires another unit.}Let $\mathcal A$ denote the event that the demands of periods $1,\ldots,L$ are one spike and $L-1$ ordinary demands, whose probability is $\Prb(D=\varepsilon)^{L-1}/L$. We first show that
\begin{equation}\label{eq:tight-express}
 \E\Bigl[\sum_{t=1}^L q_t^E\ \Bigm|\ \mathcal A\Bigr]\le\E q_1^E+c\,\E q_1^E+2L\varepsilon_r .
\end{equation}
For $r=\infty$, the policy places no express orders, and \eqref{eq:tight-express} holds. For finite $r$, let $Z_t$ denote the regular position after ordering in period $t$ less the lower level $\zl$. This position enters the band $[\zl,\zu]$ after a transient period of almost surely finite length and then remains there, as noted after Definition~\ref{def:cbs}, so $0\le Z_t\le\zu-\zl$ in the stationary counterpart, again by the fact in Appendix~\ref{app:stationary}. Definition~\ref{def:cbs} then gives $Z_{t+1}=\min\{\zu-\zl,\,(Z_t+r-D_t)^+\}$ and $q_{t+1}^E=(D_t-r-Z_t)^+$. An ordinary demand, therefore, lowers $Z_t$ by at most $\varepsilon_r$ and is followed by an express order of at most $\varepsilon_r$. On the event $\mathcal A$, the express order that follows the spike is, therefore, at most $(1+\varepsilon-r-Z_1)^++L\varepsilon_r$, and the express orders that follow the ordinary demands sum to at most $L\varepsilon_r$. The position $Z_1$ and the order $q_1^E$ are determined before the demand of period one, so they are independent of $\mathcal A$. The conditional mean of $q_1^E$ given $\mathcal A$ is, therefore, $\E q_1^E$, and that of $(1+\varepsilon-r-Z_1)^+$ is at most $c\,\E q_1^E$, because a spike occurs in period one with probability $1/c$, independently of $Z_1$, and is then followed by $q_2^E=(1+\varepsilon-r-Z_1)^+$, so $\E q_1^E=\E q_2^E\ge\E(1+\varepsilon-r-Z_1)^+/c$. Adding these bounds proves \eqref{eq:tight-express}.

The net inventory $I_0$ and the regular orders that arrive in periods $1,\ldots,L$ were determined before period one, so they are independent of $\mathcal A$, with the means $\E I_0$ and, in total, $L(\mu-\E q_1^E)$, and the demands of these periods sum to $L\varepsilon+1$ on $\mathcal A$. Summing the balance $I_t=I_{t-1}+q_{t-L}^R+q_t^E-D_t$ over these periods and using \eqref{eq:tight-express}, therefore, gives
\[
 -\frac{3}{p\,\Prb(\mathcal A)}\le\E[I_L\mid\mathcal A]
 \le\E I_0+L(\mu-\E q_1^E)+\E q_1^E+c\,\E q_1^E+2L\varepsilon_r-L\varepsilon-1 ,
\]
where the first inequality holds because $\E[I_L^-\mid\mathcal A]\le\E I_L^-/\Prb(\mathcal A)$ and $\E I_L^-\le3/p$. Rearranging and using \eqref{eq:tight-mean} and $(L-1)\E q_1^E\ge0$ gives $\E I_0+c\,\E q_1^E\ge2-1/L-2L\varepsilon_r-3/[p\,\Prb(\mathcal A)]=2-o(1)$, where the equality uses $L\varepsilon_r=o(1)$ from Step 3 and $p\,\Prb(\mathcal A)=\sqrt L\,\Prb(D=\varepsilon)^{L-1}\ge\sqrt L\exp(-4n^2)$, which grows without bound because $\sqrt L\ge\exp(4n^3)$. The policy costs at least as much as its counterpart, which costs at least $\E I_0+c\,\E q_1^E$, because $g_p(x)\ge x$. This proves the first bound in \eqref{eq:spike-family}.\Halmos
\endproof

Tailored base-surge policies, with $\zu=\infty$, and regular-only policies, with $r=\infty$, belong to the capped base-surge family. The next proposition shows that these policies alone have no performance guarantee of a constant factor, because, with $L_E$ and $c/p$ fixed, the ratio in the proposition grows without limit in $L_R$. Hence, such a guarantee requires both a cap and an upper level.

\begin{proposition}[{\sc Tailored Base-Surge and Regular-Only Policies}]\label{prop:pair}
Suppose $\beta<p$. For fixed lead times and costs, along a sequence of demand distributions, every tailored base-surge policy costs more than the best regular-only policy, and $C_\RO/\OPT\ge(L_R+1)/(L_E+1+c/p)-o(1)$.
\end{proposition}

\proof{Proof.} Let demand be two, zero, and one with probabilities $n^{-3}$, $n^{-4}$, and $1-n^{-3}-n^{-4}$, where $n\ge2$ grows, so the mean $\mu=1+n^{-3}-n^{-4}$ exceeds one. Recall that $\ell=L_E+1$ and $L+\ell=L_R+1$. After a demand of two, a regular-only policy backlogs one unit for $L_R+1$ periods, which costs $p(L_R+1)$, whereas a capped base-surge policy expedites the unit and backlogs it for $L_E+1$ periods, which costs $c+p(L_E+1)$. Step 1 shows that $C_\RO/\OPT$ is at least the ratio of these costs in the limit. After a demand of zero, a tailored base-surge policy holds a spare unit for many periods or, with a small regular order, expedites often, and Step 2 shows that both costs exceed $C_\RO$.

\hd{Step 1: The cost ratio.}By Proposition~\ref{prop:bounds}(i), a capped base-surge policy with cap one costs $\min_y\E g_p(y-Z_1)+c\,\E{(D-1)^+}$, where $Z_1=D^{(\ell)}+\sum_{i=1}^L\min\{D_i,1\}$. At the level $L+\ell$, the net inventory $L+\ell-Z_1$ equals the number of zeros among $L+\ell$ demands less the number of twos among the $\ell$ demands in $D^{(\ell)}$. The best regular-only policy costs $C_\RO=\min_y\E g_p(y-D^{(L+\ell)})$ by \eqref{eq:ro}, and its level is $L+\ell$ for large $n$, because $D^{(L+\ell)}$ equals $L+\ell$ with a probability that approaches one. Therefore, for large $n$, $\OPT\le(L+\ell)n^{-4}+(p\ell+c)n^{-3}$ and $C_\RO\ge p\,\E[D^{(L+\ell)}-(L+\ell)]=p(L+\ell)(n^{-3}-n^{-4})$, where the first bound uses $\E(D-1)^+=n^{-3}$ and the level $L+\ell$, at which each zero costs at most one and each two at most $p$, and the second uses $g_p(x)\ge-px$. Hence, $C_\RO/\OPT$ is at least $(L+\ell)(1-1/n)/[\ell+c/p+(L+\ell)/(pn)]$, which approaches $(L+\ell)/(\ell+c/p)$, as claimed.

\hd{Step 2: Tailored base-surge policies.}Consider a tailored base-surge policy with finite cost, regular order $r$, and level $\zl$. As in Step 3 above, its stationary counterpart from Lemma~\ref{lem:stationary} costs no more and satisfies the same order rules. By \eqref{eq:c0}, the counterpart's mean express order is $\mu-r$. If $r<1-1/(2n^2)$, this mean exceeds $1/(2n^2)$, because $\mu>1$, and the policy costs at least $c/(2n^2)$.

Now, suppose $r\ge1-1/(2n^2)$. As in Step 4 above, let $Z_t\ge0$ denote the regular position after ordering in period $t$ less $\zl$, so $Z_{t+1}=(Z_t+r-D_t)^+$, because $\zu=\infty$. The last $L$ regular orders sum to $Lr$, so the express position is $J_t=\zl+Z_t-Lr$. We compare two histories with the same $Z_1$, in the first of which the demands of periods $1,\ldots,n^2$ are all one, and in the second of which exactly one of them is zero instead. The zero raises $Z_t$ in the second history above its value in the first by $\min\{Z_t+r,1\}\ge1-1/(2n^2)$, and each of the at most $n^2-1$ later demands reduces this difference by at most $(1-r)^+\le1/(2n^2)$.\footnote{For $x'\ge x\ge0$, we have $(x'+r-1)^+-(x+r-1)^+\ge x'+r-1-[x+(r-1)^+]=x'-x-(1-r)^+$.} Hence, the two values of $Z_{n^2+1}$ differ by at least $1-n^2/(2n^2)=1/2$. If the next $\ell$ demands are all one, the two values of $I_{n^2+\ell}=J_{n^2+1}-\ell$ differ by at least $1/2$ too, so their costs sum to at least $\min\{1,p\}/2$, by the triangle inequality and $g_p(x)\ge\min\{1,p\}|x|$.

The demands are independent of $Z_1$. The first history, followed by $\ell$ demands of one, has probability $\Prb(D=1)^{n^2+\ell}$, and each of the $n^2$ histories of the second kind, one for each period of the zero, has at least $n^{-4}$ times this probability. Since $n^2\cdot n^{-4}\le1$, we can pair each of them with a separate part of the first history that has $n^{-4}$ times its probability. Adding the costs of all pairs gives
\[
 \E g_p(I_{n^2+\ell})\ge n^2\cdot n^{-4}\,\Prb(D=1)^{n^2+\ell}\,\frac{\min\{1,p\}}2\ge\bigl[1-(n^2+\ell)(n^{-3}+n^{-4})\bigr]\frac{\min\{1,p\}}{2n^2}.
\]
For large $n$, the policy costs at least a positive constant times $n^{-2}$ in both cases, and the constant does not depend on $r$ or $\zl$. In contrast, $C_\RO\le(1+p)(L+\ell)(n^{-3}+n^{-4})$, because $g_p(x)\le(1+p)|x|$ and, at the level $L+\ell$, the absolute net inventory is at most the number of zeros and twos among $L+\ell$ demands. Every tailored base-surge policy, therefore, costs more than $C_\RO$ for large $n$.\Halmos
\endproof

\subsection{No Performance Guarantee of a Constant Factor for Dual-Index Policies}\label{app:none}

In the instances for Theorem~\ref{thm:single}(iii), demand occasionally falls short of its largest value by one of $m$ amounts, which we call drops. For every group of $L$ consecutive demands, the corresponding express orders of a dual-index policy total at least the group's demand less the spread. After observing the demands, we choose disjoint groups of $L$ consecutive periods that avoid the largest drops. The avoided drops form a path through random points in the plane, and, by the next lemma, the weight of this path grows faster than the standard deviation of demand, which is at most $\sqrt m$.

For weights $0<w_1<\cdots<w_m$, consider $m$ independent Poisson processes in the plane, where the points of process $s$ have the weight $w_s$ and the intensity $w_s^{-2}$. We call a set of points a \emph{chain} if both coordinates increase from each point to the next. For $y\ge0$, let $\Theta_s(y)$ denote the mean of the largest total weight of a chain, which is known as a last-passage time \citep{GangulyEtAl2024}, for the points of the first $s$ processes in a rectangle of area $y^2$ with sides parallel to the axes. All such rectangles have the same mean, because shifting the plane, or stretching one coordinate and compressing the other by the same factor, maps chains to chains and preserves the distributions.

\begin{lemma}[{\sc Chains of Weighted Points}]\label{lem:chain}
For every integer $m\ge1$ and every $x_0>0$, there are weights $0<w_1<\cdots<w_m$ such that $\Theta_m(x)\ge(3/10)\,m^{3/4}\,x$ for all $x\ge x_0$.
\end{lemma}

\proof{Proof of Lemma~\ref{lem:chain}.} We show by induction over $s$ that there are weights $w_1<\cdots<w_m$ and constants $A_0,\ldots,A_m\ge0$ such that
\begin{equation}\label{eq:chain-sizes}
 \Theta_s(y)\ge(1/3)\,s^{3/4}\,y-A_s\qquad\text{for all }y\ge0\text{ and }s=0,\ldots,m .
\end{equation}
For $s=0$, there are no points, so \eqref{eq:chain-sizes} holds with $A_0=0$. Step 1 adds a weight and builds a chain in a square, Step 2 repeats this square along a diagonal, and Step 3 derives the lemma.

\hd{Step 1: A chain through a point of a new weight.}Suppose that $0\le s<m$ and that weights $w_1<\cdots<w_s$ and constants $A_0,\ldots,A_s$ satisfy \eqref{eq:chain-sizes}. Let $u:=(3/2)\max\{s,1\}^{1/4}$ and $\theta:=(3/8)\max\{s,1\}^{-1/4}$, so that $\theta\le u/4$, and add a weight $w$ that exceeds $20A_s$ and, if $s\ge1$, also $w_s$. In the square $[0,wu]^2$, consider the points of weight $w$ with the coordinates $w(\sigma+\delta)$ and $w(\sigma-\delta)$ for some $u/4\le \sigma\le3u/4$ and $|\delta|\le\theta$. A region of area one in the coordinates $(\sigma,\delta)$ has the area $2w^2$ in the original coordinates, where these points have the intensity $w^{-2}$, so their number is Poisson with the mean $2(u/2)(2\theta)=9/8$. If there is such a point, we select the one with the smallest $\sigma$, whose $\delta$ is uniform on $[-\theta,\theta]$, and we form a chain from this point and two chains of the largest total weight among the points of the first $s$ processes, one in the rectangle between the origin and this point and one in the rectangle between this point and $(wu,wu)$. The two rectangles have the areas $w^2(\sigma^2-\delta^2)$ and $w^2[(u-\sigma)^2-\delta^2]$, and the first $s$ processes are independent of the points of weight $w$. Given $\sigma$ and $\delta$, the mean weight of the chain is, therefore,
\[
 w+\Theta_s\bigl(w\sqrt{\sigma^2-\delta^2}\bigr)+\Theta_s\bigl(w\sqrt{(u-\sigma)^2-\delta^2}\bigr)\ge w+(1/3)\,s^{3/4}\,w\,\bigl[u-16\delta^2/(3u)\bigr]-2A_s ,
\]
where the inequality uses \eqref{eq:chain-sizes} for $s$, the bound $\sqrt{b^2-\delta^2}\ge b-\delta^2/b$ for $b\ge|\delta|$, which holds because $\sqrt{1-a}\ge1-a$ for $0\le a\le1$, and $1/\sigma+1/(u-\sigma)=u/[\sigma(u-\sigma)]\le16/(3u)$. Since $\E\delta^2=\theta^2/3$ and $s^{3/4}\theta^2/u\le3/32$, the mean of the right side over $\delta$ is at least $(1/3)s^{3/4}wu+17w/18-2A_s$. If there is no such point, we take a chain of the largest total weight of the first $s$ processes in the square, whose mean weight is $\Theta_s(wu)\ge(1/3)s^{3/4}wu-A_s$. There is such a point with the probability $1-\exp(-9/8)\ge2/3$, so
\begin{equation}\label{eq:chain-gain}
 \Theta_{s+1}(wu)\ge(1/3)\,s^{3/4}\,wu-2A_s+(2/3)(17/18)\,w\ge(1/3)\,s^{3/4}\,wu+w/2 ,
\end{equation}
where the last inequality holds because $2A_s\le w/10$ and $17/27-1/10>1/2$.

\hd{Step 2: Copies of the square along the diagonal.}The square $[0,jwu]^2$ contains the squares $[(i-1)wu,iwu]^2$ with $i=1,\ldots,j$, and chains in these squares form a chain together, so $\Theta_{s+1}(jwu)\ge j\,\Theta_{s+1}(wu)$. Since $\Theta_{s+1}$ is nondecreasing, taking $j$ as the integer part of $y/(wu)$ gives, for $y\ge0$,
\[
 \Theta_{s+1}(y)\ge\Bigl(\frac{y}{wu}-1\Bigr)\Theta_{s+1}(wu)\ge\Bigl[(1/3)\,s^{3/4}+\frac1{2u}\Bigr]y-\Theta_{s+1}(wu)\ge(1/3)\,(s+1)^{3/4}\,y-\Theta_{s+1}(wu),
\]
where the second inequality is \eqref{eq:chain-gain}, and the last holds because $1/(2u)=(1/3)\max\{s,1\}^{-1/4}$ and $(s+1)^{3/4}\le s^{3/4}+\max\{s,1\}^{-1/4}$, as the function $s^{3/4}$ is concave with the derivative $(3/4)s^{-1/4}$. Hence, \eqref{eq:chain-sizes} holds for $s+1$ with $w_{s+1}:=w$ and $A_{s+1}:=\Theta_{s+1}(wu)$, which is at most the mean total weight of the points in the square and, therefore, finite. This completes the induction over $s$.

\hd{Step 3: The weights of the lemma.}Choose $y_1>0$ with $y_1\ge30A_m$. For $y\ge y_1$, \eqref{eq:chain-sizes} gives $\Theta_m(y)\ge(1/3)m^{3/4}y-A_m\ge(3/10)m^{3/4}y$, because $A_m\le y/30\le m^{3/4}y/30$. Multiplying both coordinates of every point and every weight by $x_0/y_1$ turns a rectangle of area $y^2$ into one of area $(x_0y/y_1)^2$, multiplies the weight of every chain by $x_0/y_1$, and turns the points of weight $w_s$ into Poisson points of weight $(x_0/y_1)w_s$ with the intensity $w_s^{-2}(y_1/x_0)^2=[(x_0/y_1)w_s]^{-2}$. The weights $(x_0/y_1)w_1<\cdots<(x_0/y_1)w_m$, therefore, satisfy the lemma, as every $x\ge x_0$ is $x_0y/y_1$ for some $y\ge y_1$.\Halmos
\endproof

\proof{Proof of Theorem~\ref{thm:single}(iii).} Fix $c>0$, $p>0$, $L_E\ge0$, and an integer $m\ge1$, and let $w_1<\cdots<w_m$ satisfy Lemma~\ref{lem:chain} with $x_0=\sqrt{c/2}$. The proof has five steps: the instances, an upper bound for the capped base-surge family, two lower bounds for a dual-index policy, through its spread and through the drops that the groups avoid, and a lower bound on these drops by a chain.

\hd{Step 1: The instances.}Let $n$ be a large integer and the lead-time gap be $L:=\lfloor cn\rfloor$. Divide the rectangle $[0,L/n]\times[0,1]$ into $nL$ square cells of side $1/n$, in $L$ columns and $n$ rows, and let the drop of a cell be $n$ times the largest weight of a point of the $m$ processes in the cell, or zero for an empty cell. The cells are disjoint and have the same area, so their drops are i.i.d. Let demand be $D_{\max}:=nw_m$ less a drop with this distribution, so it takes the values $D_{\max}$ and $D_{\max}-nw_s$ for $s\le m$. The drop is $nw_s$ only if the cell contains a point of process $s$, which has probability $1-\exp(-1/(nw_s)^2)\le1/(nw_s)^2$, so the mean drop $D_{\max}-\mu$ is at most $\sum_{s\le m}1/(nw_s)$, which approaches zero as $n$ grows, and the second moment of the drop, and hence the variance of demand, is at most $m$. A cell is empty, and demand is $D_{\max}$, with probability $\pi_{\max}:=\exp(-\sum_{s\le m}1/(nw_s)^2)$.

\hd{Step 2: The capped base-surge family.}We show that $C^\star_\CBS\le\sqrt{2cm}+\ell\,(D_{\max}-\mu)$ for large $n$. For large $n$, the constant $\sqrt{m/(2c)}$ is below the mean demand $\mu$, which is at least $nw_m-\sum_{s\le m}1/(nw_s)$ by Step 1, and we consider the tailored base-surge policy with the regular order $r:=\mu-\sqrt{m/(2c)}$ and the lower level $\zl:=\ell D_{\max}+Lr$. As in the proof of Proposition~\ref{prop:pair}, let $Z_t\ge0$ denote the regular position after ordering in period $t$ less $\zl$, and start the policy with $Z_1=0$. Then, $Z_{t+1}$ and the express order $q_{t+1}^E$ are the positive and the negative part of $Z_t+r-D_t$, and, from period $L$ on, the express position is $J_t=\zl+Z_t-Lr=\ell D_{\max}+Z_t$. Because $D_t^{(\ell)}\le\ell D_{\max}$, the net inventory $I_{t+L_E}=J_t-D_t^{(\ell)}$ is nonnegative, with the mean $\ell(D_{\max}-\mu)+\E Z_t$. Since $Z_{t+1}-q_{t+1}^E=Z_t+r-D_t$ and $Z_{t+1}q_{t+1}^E=0$, we have $Z_{t+1}^2+(q_{t+1}^E)^2=(Z_t+r-D_t)^2$, and $(q_{t+1}^E)^2\ge2(\mu-r) q_{t+1}^E-(\mu-r)^2$. The demand $D_t$ is independent of $Z_t$, the mean of $r-D_t$ is $r-\mu$, and the variance of $D_t$ is at most $m$, so $\E q_{t+1}^E=\mu-r+\E Z_{t+1}-\E Z_t$ and
\[
 \E Z_{t+1}^2+2(\mu-r)\,\E q_{t+1}^E-(\mu-r)^2\le\E(Z_t+r-D_t)^2\le\E Z_t^2-2(\mu-r)\,\E Z_t+(\mu-r)^2+m .
\]
Substituting the mean of $q_{t+1}^E$ gives $\E Z_{t+1}^2+2(\mu-r)\,\E Z_{t+1}\le\E Z_t^2+m$, and summing over the first $t$ periods, in which the second moments telescope, gives $\E Z_{t+1}^2+2(\mu-r)\sum_{i=2}^{t+1}\E Z_i\le tm$, as $Z_1=0$. The long-run average of $\E Z_t$ is, therefore, at most $m/[2(\mu-r)]$. Moreover, $\E Z_{t+1}/t$ approaches zero, because $\E Z_{t+1}\le(\E Z_{t+1}^2)^{1/2}\le\sqrt{tm}$, so the average of $\E q_{i+1}^E=\mu-r+\E Z_{i+1}-\E Z_i$ over $i\le t$, which is $\mu-r+\E Z_{t+1}/t$, approaches $\mu-r$. Hence, the long-run average cost of the policy is at most $c(\mu-r)+m/[2(\mu-r)]+\ell(D_{\max}-\mu)$. The sum of the first two terms is $\sqrt{2cm}$, as claimed at the start of Step 2, because $\mu-r=\sqrt{m/(2c)}$ gives $c(\mu-r)=m/[2(\mu-r)]=\sqrt{cm/2}$.

\hd{Step 3: A dual-index policy and its spread.}Consider a dual-index policy with finite cost. By \eqref{eq:di-orders}, no regular order exceeds the preceding demand, and hence $D_{\max}$, so a spread above $LD_{\max}$ never limits an order, and we may assume that $\Delta\le LD_{\max}$, so that $z_E$ is finite. By the fact at the end of Appendix~\ref{app:stationary}, the stationary counterpart of the policy, with the cost $C_0$, satisfies the order equations \eqref{eq:di-orders} in every period, and its regular position after ordering is $z_R$. Its overshoot $O_t=J_t-z_E=\Delta-\sum_{j=t-L+1}^tq_j^R$ is nonnegative and has the mean $\Delta-L(\mu-\E q_t^E)$ by \eqref{eq:c0}. We show that
\begin{equation}\label{eq:none-spread}
 C_0\ge\ell\,(D_{\max}-\mu)+\Delta-L\mu+(L+c)\,\E q_t^E\qquad\text{if }(1+p)\,\pi_{\max}^{L+\ell}\ge1 .
\end{equation}

We first verify that $O_t=0$ if the $L$ demands before period $t$ all equal $D_{\max}$. Each of the last $L$ regular orders is then $D_{\max}$ or the second term of the minimum in \eqref{eq:di-orders}. If all of them equal $D_{\max}$, then $O_t=\Delta-LD_{\max}\le0$, so $O_t=0$. Otherwise, the order of some period $j$ equals the second term, so $O_j=0$. In period $j+1$, the second term is $O_j+q_{j-L+1}^R=q_{j-L+1}^R$, which is at most $D_{\max}$, so the order of period $j+1$ equals the second term too, and $O_{j+1}=0$. By repetition, $O_t=0$.

With probability $\pi_{\max}^{L+\ell}$, the $L$ demands before period $t$ and the $\ell$ demands in $D_t^{(\ell)}$ all equal $D_{\max}$, and then $O_t=0$ and $I_{t+L_E}=z_E+O_t-D_t^{(\ell)}=z_E-\ell D_{\max}$. Since $g_p(x)=x+(1+p)x^-$ and $\E I_{t+L_E}=z_E+\Delta-L(\mu-\E q_t^E)-\ell\mu$, the counterpart's inventory cost satisfies
\[
 \E g_p(I_{t+L_E})\ge\E I_{t+L_E}+(1+p)\,\pi_{\max}^{L+\ell}\,(\ell D_{\max}-z_E)^+\ge\ell\,(D_{\max}-\mu)+\Delta-L(\mu-\E q_t^E),
\]
where the last inequality uses the formula for $\E I_{t+L_E}$ and the condition in \eqref{eq:none-spread}, by which the second term is at least $\ell D_{\max}-z_E$. Adding the express cost $c\,\E q_t^E$ of the counterpart gives \eqref{eq:none-spread}.

\hd{Step 4: Groups of periods that avoid the drops.}Choose nonnegative integers $k_1,\ldots,k_n$ with the sum $L$, which may depend on all the demands. Starting with period $1$, skip $k_1$ periods and call the next $L$ periods group $1$, then skip $k_2$ periods and call the next $L$ group $2$, and so on through group $n$, which ends with period $(n+1)L$. By \eqref{eq:di-orders}, the express order that responds to a demand equals this demand less the regular order that responds to it. The $L$ regular orders that respond to the demands of a group are consecutive, so they sum to at most $\Delta$, and the express orders that respond to the skipped demands are nonnegative. The skipped demands sum to $LD_{\max}$ less their drops. Let $T$ denote the largest total drop of the skipped periods over all choices of $k_1,\ldots,k_n$. With a choice that attains $T$, the express orders that respond to the demands of the periods $1,\ldots,(n+1)L$, therefore, sum to at least these demands less $LD_{\max}-T$ and less $n\Delta$. Taking expectations, which equal $(n+1)L\,\E q_t^E$ and $(n+1)L\mu$ by stationarity, and dividing by $n$ gives
\[
 (L+c)\,\E q_t^E\ge\frac{(n+1)L}{n}\,\E q_t^E\ge L\mu-\Delta-\frac Ln\,(D_{\max}-\mu)+\frac{\E T}{n}\ge L\mu-\Delta-c\,(D_{\max}-\mu)+\frac{\E T}{n},
\]
where the first and the last inequality hold because $L\le cn$. Substituting this bound into \eqref{eq:none-spread} cancels the spread and, after we drop the nonnegative term $\ell(D_{\max}-\mu)$, gives $C_0\ge\E T/n-c\,(D_{\max}-\mu)$. The policy costs at least $C_0$ by Lemma~\ref{lem:stationary}, and it is an arbitrary dual-index policy with finite cost, so we obtain the bound $C^\star_\DI\ge\E T/n-c\,(D_{\max}-\mu)$ if $(1+p)\,\pi_{\max}^{L+\ell}\ge1$.

\hd{Step 5: The drops and the weight of a chain.}The drops of the periods $1,\ldots,nL$ have the joint distribution of the drops of the $nL$ cells of Step 1, so we identify the period $(j-1)L+i$, for $1\le j\le n$ and $1\le i\le L$, with the cell in row $j$ and column $i$ of the rectangle $[0,L/n]\times[0,1]$. The periods skipped just before group $j$ are then the cells of row $j$ in the columns $k_1+\cdots+k_{j-1}+1,\ldots,k_1+\cdots+k_j$. The skipped periods, therefore, form a set of cells with one cell in each column whose rows do not decrease from left to right, and every such set arises from a choice of $k_1,\ldots,k_n$. Consider a chain of the largest total weight among the points of the $m$ processes in the rectangle, whose mean weight is $\Theta_m(\sqrt{L/n})$. If no two points of the rectangle lie in the same column, the cells of the points of the chain lie in different columns, with rows that do not decrease from left to right, because both coordinates increase along a chain. These cells, therefore, extend to a set with one cell in each column whose rows do not decrease, so some choice skips their periods, and the drop of each cell is at least $n$ times the weight of its point of the chain, so $T/n$ is at least the weight of the chain. This weight is at most the total weight $W$ of the points in the larger rectangle $[0,c]\times[0,1]$. Hence, $\E T/n\ge\Theta_m(\sqrt{L/n})-\E[W\ind_{\mathcal B_n}]$, where $\mathcal B_n$ denotes the event that the first coordinates of two of these points differ by less than $1/n$. The larger rectangle contains finitely many points, whose first coordinates differ with probability one, and $\E W=c\sum_{s\le m}1/w_s$ is finite, so $\E[W\ind_{\mathcal B_n}]$ approaches zero by dominated convergence. Moreover, $L/n$ approaches $c$, so $\sqrt{L/n}\ge\sqrt{c/2}$ for large $n$, and Lemma~\ref{lem:chain} then gives $\Theta_m(\sqrt{L/n})\ge(3/10)m^{3/4}\sqrt{L/n}$. Hence, $\liminf_{n\to\infty}\E T/n\ge(3/10)m^{3/4}\sqrt c$.

As $n$ grows, $D_{\max}-\mu$ approaches zero, and $\pi_{\max}^{L+\ell}$ approaches one, because $L\le cn$, so $(1+p)\,\pi_{\max}^{L+\ell}\ge1$ for large $n$. Steps 4 and 5 then give $\liminf C^\star_\DI\ge(3/10)m^{3/4}\sqrt c$, and Step 2 gives $\limsup C^\star_\CBS\le\sqrt{2cm}$. Since $(3/10)m^{3/4}\sqrt c=[3/(10\sqrt2)]\,m^{1/4}\sqrt{2cm}$ and $3/(10\sqrt2)>1/5$, we obtain $C^\star_\DI\ge(1/5)m^{1/4}C^\star_\CBS$ for large $n$. Finally, $C^\star_\CBS>0$, because $J_t$ is independent of $D_t^{(\ell)}$ in a stationary counterpart, so every policy costs at least $\min_y\E g_p(y-D^{(\ell)})>0$, as demand is not constant.\Halmos
\endproof

\section{Numerical Methods}\label{app:computation}

\subsection{Policy Searches and the Reference Value}\label{app:searches}

We search over the cap and the band width (the difference between the levels). The cap ranges from zero to $\min\{D_{\max},\lfloor3\mu\rfloor+1\}$ in steps of $1/4$. We first consider widths up to $3D_{\max}$ in steps of $\max\{1,\lfloor D_{\max}/4\rfloor\}/4$, then in steps of $1/4$ near the best pair. We also include the best regular-only level. The excess of the regular position over the lower level follows a finite reflected random walk. We solve its stationary balance equations and propagate the joint distribution of the excess and the accumulated cuts over $L$ transitions. This distribution determines the best location of the band as a newsvendor quantile. The lowest cost found, $\widehat C_\CBS$, is an upper bound on $C^\star_\CBS$.

To check the rankings on the 120 grid instances, we add cap and width pairs on grids of step $16/m$ for intermittent demand ($1\le m\le15$) and $1/m$ for Poisson demand ($1\le m\le8$). The replication package gives the search ranges. We count costs within $10^{-6}$ as tied. The maximum losses for cutoffs $2$ and $1/2$ fall from $10.814\%$ and $4.357\%$ to $10.746\%$ and $4.331\%$, respectively.

We show that, when the demands are integers, integer levels suffice for the dual-index family. Let the spread and the regular level exceed two integers by $\theta_1$ and $\theta_2$, respectively, with $0\le\theta_1,\theta_2\le1$. An induction over the periods, by \eqref{eq:di-orders}, shows that the sum of the last $L$ regular orders is, on every demand path, an integer plus either zero or $\theta_1$, so the net inventory is an integer plus either $\theta_2$ or $\theta_2-\theta_1$. It does not change sign on either of the triangles $\theta_1\le\theta_2$ and $\theta_1\ge\theta_2$, so the average cost is affine on each triangle and lowest at a vertex.\footnote{The induction shows that each regular order is affine in the spread between adjacent integer spreads, with slope zero or one and integer values at the two integer spreads, and that at most one of any $L$ consecutive orders has slope one. The first order is zero. If the claim holds through period $t-1$, the room that the $L-1$ orders before period $t$ leave under the spread is constant or has slope one, with integer values at the two integer spreads, so it does not cross the integer $D_{t-1}$ between them. The order of period $t$, which is the smaller of $D_{t-1}$ and this room, then has the same property, with slope one only if these $L-1$ orders are constant. At a vertex, the last $L$ orders form a Markov chain on finitely many integer states, so the averages through period $n$ converge there and, since they are affine, on the whole triangle.} We search the integer spreads from zero to $LD_{\max}$, beyond which the policy orders only from the regular supplier. We iterate the distribution of the preceding $L-1$ regular orders from zero and obtain the distribution of the overshoot and the mean express order from one further transition. We then minimize the expected inventory cost over the regular level, which is a quantile. In all the cases studied, a run of periods without demand leaves no regular order in transit with positive probability, which gives convergence. The program stops when the state probabilities change by at most $10^{-13}$ in total between two successive iterations.

The reference calculation uses relative value iteration with the express position before ordering and the last $L-1$ regular orders as the state. We charge the expected inventory cost of period $t+L_E$ together with the express order of period $t$. Regular orders are bounded by $D_{\max}$, and express positions are restricted to $[-4D_{\max},(L_R+4)D_{\max}]$, with transitions clipped at the endpoints. The stopping criterion is a span of successive differences below $10^{-9}$. In sensitivity checks, widening the state range and raising the order bound (eight checks, including two calibrations) and a discretization in half units (nine checks, including all six published test cases) left the result unchanged to six decimals. The lower bound $\mathcal L$ in Table~\ref{tab:numerics} follows from \eqref{eq:lower} at $\eta=\beta$ and uses no dynamic program. Other easily computed lower bounds are scarce \citep[see][]{SheopuriEtAl2010,MoradiEtAl2026}.

\begin{table}[htbp]
\centering
\caption{Costs and Dual-Index Levels in the Calibration}\label{tab:calibrated}
\setlength{\tabcolsep}{4.1pt}\fontsize{8}{10}\selectfont
\setlength{\aboverulesep}{1.5pt}\setlength{\belowrulesep}{2pt}
\begin{tabular}{@{}llrrrrrrr@{}}
\toprule
Setting & Demand & $(z_E,z_R)$ & Express & $\mathcal L$ & $C_\RO$ & $\widehat C_\CBS$ (grid) & $\widehat C_\DI$ & $C_{\rm DP}$\\
\midrule
Weekly 1 & Poisson & $(8,34)$ & 0.26\% & 12.143 & 12.620 & 12.620 & 12.487 & 12.449\\
 & Geometric & $(7,49)$ & 0.72\% & 30.542 & 32.100 & 31.948 & 31.409 & 31.235\\
 & Intermittent & $(0,96)$ & 0.17\% & 76.793 & 77.117 & 77.117 & 76.945 & 76.933\\
\midrule
Weekly 2 & Poisson & $(9,34)$ & 0.45\% & 11.801 & 12.620 & 12.482 & 12.245 & 12.187\\
 & Geometric & $(10,48)$ & 1.45\% & 29.637 & 32.100 & 31.144 & 30.636 & 30.394\\
 & Intermittent & $(0,96)$ & 0.17\% & 70.854 & 77.117 & 77.117 & 76.822 & 76.771\\
\midrule
Biweekly 1 & Poisson & $(9,52)$ & 0.57\% & 14.130 & 16.130 & 15.422 & 15.114 & 14.961\\
 & Neg. bin. & $(11,68)$ & 1.80\% & 34.759 & 40.051 & 37.519 & 36.759 & 36.343\\
 & Intermittent & $(16,48)$ & 14.32\% & 39.589 & 48.086 & 46.471 & 45.551 & 43.853\\
\midrule
Biweekly 2 & Poisson & $(11,51)$ & 1.54\% & 13.285 & 16.130 & 14.610 & 14.385 & 14.174\\
 & Neg. bin. & $(14,65)$ & 3.64\% & 32.893 & 40.051 & 35.402 & 34.928 & 34.422\\
 & Intermittent & $(16,48)$ & 14.32\% & 36.708 & 48.086 & 43.520 & 40.388 & 40.227\\
\midrule
Game & Gamma & $(30,66)$ & 4.36\% & 56.979 & 64.578 & 58.046 & 57.711 & 57.471\\
\bottomrule
\end{tabular}
\par\vspace{4pt}
\begin{minipage}{.97\linewidth}
\SingleSpaced\fontsize{8}{10}\selectfont\emph{Notes.} Express is the share of demand expedited under the listed dual-index policy. Costs are in holding-cost units per period and exclude the common purchase cost. Demand labels refer to the distributions before truncation or discretization. The column of $\widehat C_\CBS$ includes regular-only replenishment. For Weekly 2 with intermittent demand, a cap of $16$ and width of $32$ outside the original grid lower the cost of the capped base-surge policy from $77.117$ to $76.959$, still above the dual-index cost of $76.822$.
\end{minipage}
\par\vspace{4pt}
\end{table}

\subsection{The Calibrated Policies}

Table~\ref{tab:calibrated} gives the parameters and costs of the calibrated instances, from which the bounds \eqref{eq:fee} on the break-even fee follow. Each distribution is normalized after truncation. In the biweekly configuration, the demand of a period combines two weeks and has a Poisson distribution with mean $8$ truncated at $20$, a negative binomial distribution with mean $8$ truncated at $40$, or the distribution of the sum of two intermittent weekly demands. In the last case, a lot is twice the weekly lot, so the demands $0$, $16$, and $32$ have probabilities $49/64$, $14/64$, and $1/64$. In the game, an order from Mexico costs \$8,000 per unit and arrives one period later, and an order from China costs \$7,000 per unit and arrives four periods later. \citet{AllonVanMieghem2010b} derive a holding cost of \$70 per unit per period from an interest rate of $1\%$ per period, so the premium of \$1,000 equals the cost of holding a unit for $14.3$ periods, and $\beta=14.3/3=4.8$. A backlogged unit costs \$20,000, which we charge in every period in which the unit is backlogged, so $p=20{,}000/70\approx286$. The game does not assign a calendar length to a period. Demand in units has a gamma distribution with shape $4/9$ and scale $22.5$, and a lot is $2.5$ units. We split each gamma demand between the two nearest multiples of the lot preserving its mean, and we truncate the demand at $250$ units, so the probability of $j$ lots before normalization is $\E(1-|D/2.5-j|)^+$ for $0\le j\le100$. With lots of $5$ units, the cost ratios change by less than $0.001$. All computations use unrounded cost ratios.

\renewcommand\refname{References for the Online Appendices}


\begin{thebibliography}{}

\bibitem[{Allon and Van Mieghem(2010a)}]{AllonVanMieghem2010} Allon, G., J. A. Van Mieghem. 2010a. Global dual sourcing: Tailored base-surge allocation to near- and offshore production. \emph{Management Sci.} 56(1) 110--124.

\bibitem[{Allon and Van Mieghem(2010b)}]{AllonVanMieghem2010b} Allon, G., J. A. Van Mieghem. 2010b. The Mexico-China sourcing game: Teaching global dual sourcing. \emph{INFORMS Trans. Ed.} 10(3) 105--112.

\bibitem[{Boute and Van Mieghem(2015)}]{BouteVanMieghem2015} Boute, R. N., J. A. Van Mieghem. 2015. Global dual sourcing and order smoothing: The impact of capacity and lead times. \emph{Management Sci.} 61(9) 2080--2099.

\bibitem[{Chen et~al.(2026)}]{ChenLiXie2026} Chen, X., S. Li, W. Xie. 2026. Optimality gap of tailored base-surge policies decays exponentially in regular-source lead times for dual-sourcing models. Working paper, SSRN 6784258.

\bibitem[{Devalkar et~al.(2023)}]{DevalkarEtAl2023} Devalkar, S. K., G. Janakiraman, S. Seshadri. 2023. Dual sourcing systems: An asymptotic result for the cost of optimal tailored base-surge (TBS) policy. \emph{Oper. Res. Lett.} 51(3) 338--345.

\bibitem[{Fukuda(1964)}]{Fukuda1964} Fukuda, Y. 1964. Optimal policies for the inventory problem with negotiable leadtime. \emph{Management Sci.} 10(4) 690--708.

\bibitem[{Gijsbrechts et~al.(2022)}]{GijsbrechtsEtAl2022} Gijsbrechts, J., R. N. Boute, J. A. Van Mieghem, D. J. Zhang. 2022. Can deep reinforcement learning improve inventory management? Performance on lost sales, dual-sourcing, and multi-echelon problems. \emph{Manufacturing Service Oper. Management} 24(3) 1349--1368.

\bibitem[{Hu(2026)}]{Hu2026} Hu, M. 2026. A tight $\sqrt2$ guarantee for base stock and a 1.6 guarantee for $(r,Q)$ policies in continuous-review lost-sales inventory systems. Working paper, arXiv:2610.34576.

\bibitem[{Hua et~al.(2015)}]{HuaEtAl2015} Hua, Z., Y. Yu, W. Zhang, X. Xu. 2015. Structural properties of the optimal policy for dual-sourcing systems with general lead times. \emph{IIE Trans.} 47(8) 841--850.

\bibitem[{Janakiraman et~al.(2015)}]{JanakiramanEtAl2015} Janakiraman, G., S. Seshadri, A. Sheopuri. 2015. Analysis of tailored base-surge policies in dual sourcing inventory systems. \emph{Management Sci.} 61(7) 1547--1561.

\bibitem[{Klosterhalfen et~al.(2011)}]{KlosterhalfenEtAl2011} Klosterhalfen, S., G. Kiesm\"uller, S. Minner. 2011. A comparison of the constant-order and dual-index policy for dual sourcing. \emph{Int. J. Production Econom.} 133(1) 302--311.

\bibitem[{Levi et~al.(2008)}]{LeviEtAl2008} Levi, R., G. Janakiraman, M. Nagarajan. 2008. A 2-approximation algorithm for stochastic inventory control models with lost sales. \emph{Math. Oper. Res.} 33(2) 351--374.

\bibitem[{Moradi et~al.(2026)}]{MoradiEtAl2026} Moradi, P., M. Drent, J. Arts, C. Drent. 2026. Asymptotic optimality of inventory projection in dual-sourcing systems. Working paper, arXiv:2207.12182, version 2.

\bibitem[{Rosenshine and Obee(1976)}]{RosenshineObee1976} Rosenshine, M., D. Obee. 1976. Analysis of a standing order inventory system with emergency orders. \emph{Oper. Res.} 24(6) 1143--1155.

\bibitem[{Scheller-Wolf et~al.(2007)}]{SchellerWolfEtAl2007} Scheller-Wolf, A., S. Veeraraghavan, G.-J. van Houtum. 2007. Effective dual sourcing with a single index policy. Working paper, Carnegie Mellon University, Pittsburgh.

\bibitem[{Sheopuri et~al.(2010)}]{SheopuriEtAl2010} Sheopuri, A., G. Janakiraman, S. Seshadri. 2010. New policies for the stochastic inventory control problem with two supply sources. \emph{Oper. Res.} 58(3) 734--745.

\bibitem[{Sun and Van Mieghem(2019)}]{SunVanMieghem2019} Sun, J., J. A. Van Mieghem. 2019. Robust dual sourcing inventory management: Optimality of capped dual index policies and smoothing. \emph{Manufacturing Service Oper. Management} 21(4) 912--931.

\bibitem[{Svoboda et~al.(2021)}]{SvobodaEtAl2021} Svoboda, J., S. Minner, M. Yao. 2021. Typology and literature review on multiple supplier inventory control models. \emph{European J. Oper. Res.} 293(1) 1--23.

\bibitem[{Tagaras and Vlachos(2001)}]{TagarasVlachos2001} Tagaras, G., D. Vlachos. 2001. A periodic review inventory system with emergency replenishments. \emph{Management Sci.} 47(3) 415--429.

\bibitem[{Teunter and Vlachos(2001)}]{TeunterVlachos2001} Teunter, R., D. Vlachos. 2001. An inventory system with periodic regular review and flexible emergency review. \emph{IIE Trans.} 33(8) 625--635.

\bibitem[{Tong and Xu(2026)}]{TongXu2026} Tong, W., Y. Xu. 2026. Improved asymptotic approximation guarantees for continuous-review lost-sales and dual-sourcing inventory models. Working paper, arXiv:2611.24889.

\bibitem[{Veeraraghavan and Scheller-Wolf(2008)}]{VeeraraghavanSchellerWolf2008} Veeraraghavan, S., A. Scheller-Wolf. 2008. Now or later: A simple policy for effective dual sourcing in capacitated systems. \emph{Oper. Res.} 56(4) 850--864.

\bibitem[{Whittemore and Saunders(1977)}]{WhittemoreSaunders1977} Whittemore, A. S., S. C. Saunders. 1977. Optimal inventory under stochastic demand with two supply options. \emph{SIAM J. Appl. Math.} 32(2) 293--305.

\bibitem[{Xin and Goldberg(2018)}]{XinGoldberg2018} Xin, L., D. A. Goldberg. 2018. Asymptotic optimality of tailored base-surge policies in dual-sourcing inventory systems. \emph{Management Sci.} 64(1) 437--452.

\bibitem[{Xin(2022)}]{Xin2022} Xin, L. 2022. 1.79-approximation algorithms for continuous review single-sourcing lost-sales and dual-sourcing inventory models. \emph{Oper. Res.} 70(1) 111--128.

\bibitem[{Xin(2026)}]{Xin2026} Xin, L. 2026. Capped base-stock policies: A 2.33-approximation. Working paper, SSRN 7134538.

\end{thebibliography}

\begin{thebibliography}{}

\bibitem[{Billingsley(1999)}]{Billingsley1999} Billingsley, P. 1999. \emph{Convergence of Probability Measures}, 2nd ed. John Wiley \& Sons, New York.

\bibitem[{Durrett(2019)}]{Durrett2019} Durrett, R. 2019. \emph{Probability: Theory and Examples}, 5th ed. Cambridge University Press, Cambridge, UK.

\bibitem[{Ganguly et~al.(2024)}]{GangulyEtAl2024} Ganguly, S., V. Ginsburg, K. Nam. 2024. Last passage percolation in hierarchical environments. Working paper, arXiv:2411.08018.

\end{thebibliography}
\end{document}